\documentclass[11pt]{article}
\usepackage[english]{babel}
\usepackage{titlesec}
\usepackage{geometry}
\usepackage{enumitem}
\usepackage[utf8]{inputenc}
\usepackage{amsmath}
\usepackage{amssymb}
\usepackage{amsthm}
\usepackage[mathcal]{euscript}
\usepackage{color}
\usepackage{tikz-cd}
\usepackage{mathabx}
\usepackage{physics}
\usepackage{MnSymbol}
\usepackage{csquotes}
\usepackage{url}
\usepackage{caption}
\usepackage{hyperref}
\usepackage{physics}
\usepackage[OT1]{fontenc}

\usepackage{xparse}
\let\realItem\item % save a copy of the original item
\makeatletter
\NewDocumentCommand\myItem{ o }{%
   \IfNoValueTF{#1}%
      {\realItem}% add an item
      {\realItem[#1]\def\@currentlabel{#1}}% add an item and update label
}
\makeatother

\usepackage{enumitem}    
\setlist[enumerate]{
    before=\let\item\myItem,       % use \myItem in enumerate
    label=\textnormal{(\arabic*)}, % format the label
}

\numberwithin{equation}{section}

\allowdisplaybreaks

\title{Spectral gap bounds for parallel tempering derived from the partition function}

\author{Peter Rudzis\thanks{The Department of Mathematical Sciences, Chalmers University of Technology \& University of Gothenburg. Email: rudzis@chalmers.se}}

\newtheorem{theorem}{Theorem}[section]
\newtheorem{lemma}[theorem]{Lemma}
\newtheorem{corollary}[theorem]{Corollary}
\newtheorem{proposition}[theorem]{Proposition}
\newtheorem{remark}[theorem]{Remark}

\newtheorem{manualtheoreminner}{Claim}
\newenvironment{claim}[1]{%
  \renewcommand\themanualtheoreminner{#1}%
  \manualtheoreminner
}{\endmanualtheoreminner}

\newcommand{\clD}{\mathcal{D}}

\newcommand{\EE}{\mathbb{E}}
\newcommand{\eps}{\varepsilon}

\newcommand{\clE}{\mathcal{E}}

\newcommand{\PP}{\mathbb{P}}

\newcommand{\half}{[0,\infty)}

\newcommand{\RR}{\mathbb{R}}
\newcommand{\NN}{\mathbb{N}}

\newcommand{\ohalf}{(0,\infty)}

\newcommand{\Var}{\textnormal{Var}}

\newcommand{\Ad}[1]{A_{\text{d},#1}}

\newcommand{\Bd}[1]{B_{\text{d},#1}}

\newcommand{\Cd}[1]{C_{\text{d},#1}}

\newcommand{\rc}{r_{\text{c}}}
\newcommand{\rd}[1]{r_{\text{d},#1}}

\newcommand{\tri}[1]{\mathbf{t}_{#1}}
\newcommand{\bk}{\mathbf{k}}
\newcommand{\bp}{\mathbf{p}}

\newcommand{\Sw}{\mathcal{R}}

\DeclareMathOperator{\bt}{\beta_{tar}}
\DeclareMathOperator{\Bt}{\textit{B}_{tar}}

\DeclareMathOperator{\sgLDb}{\lambda_\beta^{LD}}
\DeclareMathOperator{\sgMRWb}{\lambda_\beta^{MRW}}
\DeclareMathOperator{\MLD}{\textit{M}_{LD}}
\DeclareMathOperator{\MMRW}{\textit{M}_{MRW}}
\DeclareMathOperator{\kapLD}{\kappa_{LD}}
\DeclareMathOperator{\kapMRW}{\kappa_{MRW}}
\DeclareMathOperator{\sgPT}{\lambda_{PT}}

\DeclareMathOperator{\sgGl}{\lambda_\beta^{Glb}}
\DeclareMathOperator{\MGl}{\textit{M}_{Glb}}
\DeclareMathOperator{\kapGl}{\kappa_{Glb}}
\DeclareMathOperator{\clEPT}{\mathcal{E}_{PT}}

\newcommand{\hi}{\hspace{0.5in}}

\newcommand{\hide}[1]{}

\begin{document}

\maketitle

\begin{abstract}
We give a new lower bound on the spectral gap of parallel tempering (or replica exchange) that applies to a broad range of discrete and continuous sampling distributions. Key features of the bound are captured in properties of the partition function of the associated temperature-indexed family of Gibbs distributions. An important observation is that for any given sampling distribution, there is some flexibility in how this Gibbs family is chosen. Using the new bound, we show that parallel tempering on the mean-field $q$-state Potts model, with a well-chosen Gibbs family, has a relaxation time that is polynomial in the number of sites, even inside the critical temperature window where both Glauber and Swendsen--Wang dynamics are known to mix slowly. We also show that parallel tempering on a class of Gaussian mixtures, again with a well-chosen Gibbs family, has a relaxation time that is polynomial in the dimension.
\end{abstract}

\section{Introduction} \label{sec:intro}

Parallel tempering (also known as replica exchange) is a sampling method well-suited for approximating multimodal distributions where traditional Markov chain Monte Carlo (MCMC) methods converge slowly. 
The method involves simulating the target distribution at multiple temperatures simultaneously through a collection of Markov chains that evolve independently except at random times when pairs of chains attempt to swap  states. 

The mixing behavior of parallel tempering has been studied through spectral gap bounds. Initially the papers \cite{MZ2002SwapAlg} and \cite{Zheng2003SwapSim} established lower bounds on the spectral gap for the parallel tempering and related simulated tempering algorithms on some bimodal examples. These results were subsequently extended to a more general framework for bounding the spectral gap of parallel tempering in \cite{W2007dissertation, WSH2009rapidPTST}. The approach involves constructing a partition of the state space into locally fast-mixing regions. Using this framework, the authors establish rapid mixing for parallel tempering on a mixture of two isotropic Gaussians with equal variances, as well as on the mean-field Ising model. An improvement of this bound 
%vis-\'{a}-vis its dependence on the number of modes and other model parameters 
was obtained in the paper \cite{LS2023improved}. Following a different approach based on Lyapunov functions, the paper \cite{DT2022RELD} establishes spectral gap bounds for parallel tempering with Langevin components on mixture distributions.

Parallel tempering may exhibit torpid mixing on some sampling distributions. Exponentially slow mixing was shown to hold on the subcritical mean-field 3-state Potts model in \cite{BR2004torpid}. More general conditions for torpid mixing, covering the subcritical mean-field $q$-state Potts model for $q \geq 3$ as well as mixtures of isotropic Gaussians with unequal variances, were established in \cite{WSH2009torpidPTST}. Factors such as transitivity of random walks in higher dimensions and the existence of discontinuous phase transitions can play a role in torpid mixing. See \S\ref{sec:examples} for further discussion of these obstructions.

This paper describes a new, flexible framework for parallel tempering in which rapid mixing can be achieved, even for the mean-field Potts model and a class of Gaussian mixture distributions with unequal variances. To apply parallel tempering to sample from a target distribution $\pi$ on a state space $S$, four pieces of data must be specified: 
\begin{enumerate}
    \item a family of Gibbs distributions $\{\pi_\beta, \beta > 0\}$ such that for some $\bt > 0$, $\pi_{\bt} = \pi$;
    \item a family of Markov transition kernels $\{P_\beta, \beta > 0\}$ such that for each $\beta > 0$, $P_\beta$ is reversible with respect to $\pi_\beta$; 
    \item an inverse temperature schedule $0 < \beta_1 < \beta_2 < \cdots < \beta_K = \bt$, for some $K \geq 2$; and
    \item a swapping rate $a \in (0,\infty)$.
\end{enumerate}
The (discrete-time) parallel tempering process is a Markov chain on the product space $S^K$. On each step, the chain performs one of the following two moves, with complementary probabilities $\frac{1}{1+a}$ and $\frac{a}{1+a}$, respectively:
\begin{enumerate}
    \item[T1.] Choose $i \in \{1,\dots,K\}$ uniformly at random, and advance the $i$'th coordinate according to the transition kernel $P_{\beta_i}$. 
    \item[T2.] Choose $i \in \{1,\dots,K-1\}$ uniformly at random, and with probability 
    \[
    1 \wedge \exp((\beta_{i+1} - \beta_i)(V(x_{i+1}) - V(x_i)) )
    \]
    swap the $i$'th and $i+1$'st coordinates. Here $V$ is the Gibbs energy function (see \eqref{eq:Gibbs}). With complementary probability, the chain stays put.
\end{enumerate}
The resulting chain is reversible with respect to the product measure $\Pi = \bigotimes_{i = 1}^K \pi_{\beta_i}$, and it can be used to sample from the last factor $\pi_{\beta_K} = \pi_{\bt} = \pi$ in the usual manner of MCMC. The benefit of parallel tempering is that the high temperature (i.e.\ small $\beta$) chains $P_{\beta}$ easily escape the local minima of $V$, and assuming swaps occur with sufficient frequency, the whole chain is thereby permitted to explore the full state space.

Perhaps under-emphasized  in prior literature is the considerable freedom available in how one chooses the family $\{\pi_\beta\}$. The only constraint is that $\pi_{\bt} = \pi$ for some fixed $\bt$. The torpid mixing results noted above involve particular choices of $\{\pi_\beta\}$, but we will see that other choices can lead to rapid mixing on the same sampling distributions.

Our main results (see  \S\ref{ssec:main}) establish a new lower bound on the spectral gap of parallel tempering  expressed in terms of properties of the Gibbs partition function associated with the family $\{\pi_\beta\}$. The bound applies to both continuous and discrete sampling distributions and has both continuous- and discrete-time versions. It is sufficiently explicit to allow for optimization over the parameters $\beta_i$ and $K$. 

We highlight two consequences of this bound:

\begin{itemize}
\item \textit{Polynomial-time sampling from a \textbf{mixture of two isotropic Gaussians in $\RR^d$}} (see Proposition \ref{prop:gmixPT}): Letting $\pi^{\text{GM}}$ denote the Gaussian mixture distribution and assuming that the difference in depths of the potential wells of the associated energy function $H = -\log \pi^{\text{GM}}$ is $O(1)$ as $d \to \infty$, we show that there is an explicit 4-tuple $(\{\pi_{\beta}\}, \{P_{\beta}\},\{\beta_{j}\}_{1 \leq j \leq K}, a)$ such that parallel tempering converges to $\pi^{\text{GM}}$ with a relaxation time that is polynomial in the dimension.
\item \textit{Polynomial-time sampling from the \textbf{mean-field $q$-state Potts model}} (see Proposition \ref{prop:PTPotts-sgbd}): Letting $\pi^{\text{Potts}}_{\bt}$ denote the distribution of the mean-field $q$-state Potts model with inverse temperature $\bt > 0$, we show that there is an explicit 4-tuple $(\{\pi_{\beta}\}, \{P_{\beta}\},\{\beta_{j}\}_{1 \leq j \leq K},a)$ such that parallel tempering converges to $\pi^{\text{Potts}}_{\bt}$ with a relaxation time that is polynomial in the number of sites.
\end{itemize}

The result for the Potts model is surprising. For $q \geq 3$, the mean-field Potts model is known to exhibit a discontinuous phase transition at a critical inverse temperature $\beta_c$, a feature that has motivated extensive study of the model and its generalizations \cite{Wu1982potts, BC2003meanfield, DuminilCopin2016potts}. To our knowledge, Proposition \ref{prop:PTPotts-sgbd} provides the only example in the literature of a general-purpose MCMC scheme that, from arbitrary initialization, samples in polynomial time from the mean-field Potts model with $q \geq 3$ inside the critical window. By comparison, the paper \cite{CDLLPS2012glauber} characterizes the mixing of Glauber dynamics on the mean-field Potts model, identifying a critical parameter $\beta_s < \beta_c$ such that polynomial mixing occurs for $\beta \leq \beta_s$ and exponential mixing occurs for $\beta > \beta_s$. The authors of \cite{BGRZ2026potts} obtain polynomial mixing in the critical window for Glauber dynamics started from a high-entropy initialization. Extending the work of \cite{GSV2015swendsenwang}, the paper \cite{GLP2020swendsenwang} finds that Swendsen--Wang dynamics mix polynomially outside a window containing $\beta_c$ and exponentially inside the window.

\subsection{Informal description of results} \label{ssec:sginformal}

Our main results (see  \S\ref{ssec:main}) give lower bounds on the spectral gap of parallel tempering, and these in turn imply upper bounds on the relaxation time. The bounds hold for a general class of Gibbs measures and component chains, and 
%unlike previous bounds on the spectral gap, 
they do not require model-specific geometric constructions or the analysis of Lyapunov functions to evaluate. The essential features of the bounds are captured in properties of the partition function $Z(\beta)$ associated with the Gibbs family $\{\pi_\beta\}$.

To describe these features in a bit more detail, let $(S,\mathcal{S},\mu)$ be a measure space, let $V$ be a real function on $S$ that is bounded below, and suppose the family of Gibbs measures  is given by 
\begin{equation} \label{eq:Gibbs}
\pi_\beta(dx) = \frac{e^{-\beta V(x)}\mu(dx)}{Z(\beta)}, \quad\quad Z(\beta) := \int_{S} e^{-\beta V(x)}\mu(dx), \quad\quad \beta > 0.
\end{equation}
%The key step to obtaining a spectral gap bound is to first establish a bound of the following form. 
Assume without loss of generality that $\min V = 0$, and suppose we can find $D \in \ohalf$ such that 
\begin{equation} \label{eq:internalenergy}
\frac{\beta^2 Z''(\beta)}{Z(\beta)} = \int_S \beta^2 V(x)^2 \pi_\beta(dx) \leq D^2, \quad \text{ for all } \beta \in (0,\bt].
\end{equation}
Assume also that we have some mild control on the spectral gaps of the component chains (more precisely, see \eqref{eq:singlechain-sgbd}). The results of \S\ref{ssec:main} show that parallel tempering, with appropriately tuned parameters, has a relaxation time that is polynomial in $\bt$ and the complexity parameters of the model, where the degree of the polynomial bound is proportional to $D$. (Here `complexity parameter' means the dimension or some other measure of the size of the model.) 

Often the quantity $D$ can be chosen to be independent of $\bt$, yielding a bound on the relaxation time that is truly polynomial in $\bt$. Since $\pi_\beta$ concentrates on the set $\{x : V(x) = 0\}$ as $\beta \to \infty$, the integral quantity in \eqref{eq:internalenergy} can be bounded uniformly on $0 < \beta < \infty$ whenever, roughly speaking, $V$ does not grow too slowly at infinity and its global minima are not too `spiky'. See Remark \ref{rem:sublevel}. 

A naive application of parallel tempering may not allow for choosing $D$ independent of the complexity parameters, in which case the resulting bound on the relaxation time could be exponentially large or worse. 
To overcome this, we flesh out our previous observation that to sample from $\pi_{\bt}$ there is some flexibility in how one chooses the family of Gibbs measures. Suppose $w : S \to \RR$ is a function such that $w \leq \bt V$. Consider the modified energy function and tilted base measure,
\[
\widetilde{V}(x) = V(x) - \frac{1}{\bt} w(x), \quad\quad \tilde{\mu}(dx) = e^{-w(x)}\mu(dx),
\]
and for $\beta > 0$, consider the modified Gibbs probability measure 
\[
\tilde{\pi}_{\beta}(dx) = \frac{e^{-\beta \widetilde{V}(x)} \tilde{\mu}(dx)}{\widetilde{Z}(\beta)},
\]
where $\widetilde{Z}(\beta)$ is the usual normalization constant. Then $\tilde{\pi}_{\bt} = \pi_{\bt}$. We can therefore apply parallel tempering to the family $\{\tilde{\pi}_{\beta}\}$ rather than $\{\pi_{\beta}\}$. A well-chosen $w$ can lead to a bound of the form \eqref{eq:internalenergy} such that $D$ is independent of the complexity parameters, implying polynomial convergence. For example, in our results on Gaussian mixtures, we choose $w$ to be a quadratic form that is degenerate in the affine subspace containing the means of the two Gaussians. In our results for the Potts model, we choose $w$ to be given by the Gibbs--Shannon entropy function. We discuss the motivation for these choices further in \S\ref{sec:examples}.

Our bound is sufficiently explicit to allow optimization over the parameters $\beta_i$ and $K$. Consilient with prior work, the bound is optimized by a geometric temperature schedule. Early on, numerical studies and heuristic calculations suggested that one should choose the $\beta_i$'s so that swaps between pairs of adjacent chains are equally likely over time and that this is often best achieved by a geometric sequence \cite{SKO2000REempirical,PPC2004betalaw}. On the other hand, in the fast mixing examples of \cite{WSH2009rapidPTST}, both linear and geometric sequences are used. The optimal choice of temperatures may in general be model-dependent. The papers \cite{AR2010optscaling,RR2014difflim} focus on choosing the temperature sequence to maximize the so-called expected squared jump distance. Here the asymptotically optimal temperature sequence as the dimension tends to infinity optimizes a certain functional determined by the target distribution, and in some of their examples the optimizer is a geometric sequence.

Also of interest is the question of how to choose the swap rate $a$. Some applied researchers have argued for choosing $a$ to be as large as possible \cite{SER2010proper}. An analysis of parallel tempering in which the performance is quantified in terms of an associated large deviations rate function supports the claim that $a$ should be large \cite{DLPD2012infinite, DDN2017PTLD}, as well as the claim that a geometric sequence of $\beta_i$'s is optimal \cite{pt_lowtemp}. 
% Considering an infinite swapping model, the authors of \cite{pt_lowtemp} show that a geometric sequence of $\beta_i$'s leads to optimal performance in the low temperature limit. 
Our results also support choosing $a$ to be large, with some natural qualifications in the discrete-time setting. See Remark \ref{rem:swap}.

\subsection{Organization}

The main results on the spectral gap of parallel tempering are presented in \S\ref{sec:technicalintro}. In \S\ref{sec:examples}, we apply the spectral gap bounds to two examples: a mixture of two isotropic Gaussian distributions and the mean-field Potts model. In \S\ref{sec:specproof}, we prove the spectral gap bounds for parallel tempering. Finally, we prove in \S\ref{sec:exampleproofs} various estimates used in our examples.

% The proofs of certain bounds needed to apply our results the Gaussian mixture model and mean-field Potts model in \S\ref{sec:examples} may be of interest in their own right. We postponed the proofs to \S\ref{sec:exampleproofs} in order to not distract from the emphasis of \S\ref{sec:examples} which is to illustrate the application of our results.

\subsection{Notation}

We let $\NN = \{1,2,3,\dots\}$ and $\NN_0 = \{0\} \cup \NN = \{0,1,2,\dots\}$. For $k \in \NN$, we let $[k] = \{j \in \NN : 1 \leq j \leq k\}$. If $d \in \NN$, $S$ is a set, and $x \in S^d$, we write $x = x_{1:d}$ to indicate that the entries of $x$ are denoted by $(x_1,x_2,\dots,x_d)$. More generally, if $1 \leq j \leq k \leq d$ are integers, we let $x_{j:k} = (x_j,x_{j+1},\dots,x_k) \in S^{k - j + 1}$ (with the convention that $x_{j:j} = x_j$). Hence $x_{1:d} = (x_{1:j}, x_{j+1:d})$ for all $j \in [d-1]$. 

If $a,b \in \RR$, we denote the maximum and the minimum of $a$ and $b$ by $a \vee b = \max\{a,b\}$ and $a \wedge b = \min\{a,b\}$, respectively. In the order of operations, multiplication takes precedence over $\vee$ and $\wedge$. Thus, for example, $a b \vee c = (a b) \vee c$ for any $a,b,c \in \RR$. For any $a \in \RR$, $[a]_+ = a \vee 0$.

If $A$ and $B$ are $d \times d$ real symmetric matrices, we write $A \preceq B$ (or equivalently $B \succeq A$) if $B - A$ is positive semidefinite. Similarly, $A \prec B$ (or $B \succ A$) means $B - A$ is positive definite.

If $x = (x_1,\dots,x_d)$ is a vector in $\RR^d$, then for $p \in [1,\infty)$, the $\ell^p$-norm of $x$ is denoted by $\| x \|_p := \left(\sum_{i = 1}^d |x|^p \right)^{1/p}$, and we let $|x| = \|x\|_2$.

If $f$ is a twice-differentiable function on $\RR^d$, then $\grad f$ denotes the gradient of $f$, $\Delta f$ denotes the Laplacian of $f$, and $\grad^2 f$ denotes the $d \times d$ Hessian matrix of $f$.

\subsection{Acknowledgments}

I am grateful to Pierre Nyquist for many discussions and very helpful advice. This work was supported by the Swedish Research Council (grant VR-2023-03484).

\subsection{Statement on AI use}

In the initial stages of this project, artificial intelligence was not used, but later on we incorporated suggestions from OpenAI's GPT-6 Astra to establish several results in \S\ref{sec:exampleproofs}. We adopt the convention of explicitly noting in the text if a proof was obtained with the assistance of AI. 

%All of the writing is our own.

%Artificial intelligence was not used in the writing of the paper, nor was it used to develop the arguments of the paper except in the proofs explicitly noted. In particular, OpenAI's GPT-6 Astra provided important suggestions for several estimates in \S\ref{sec:exampleproofs}.

\section{Spectral gap bounds} \label{sec:technicalintro}

\subsection{Preliminaries} \label{ssec:prelim}

\subsubsection{Basic definitions and notation} \label{sssec:basic}

Let $(S,\mathcal{S},\mu)$ be a measure space, let $V$ be a real function on $S$, let $\beta > 0$, and consider a Gibbs probability measure $\pi_\beta$ and associated partition function $Z(\beta)$, defined as in \eqref{eq:Gibbs}.

We will assume throughout that $V$ is measurable, takes values in $\half$, satisfies $\min V = 0$, and is such that $Z(\beta)$ is finite. Depending on the context, we will refer to $V$ as the \textit{energy function} or as the \textit{Hamiltonian}. The quantities $\beta^{-1}$ and $\beta$ are referred to as the \textit{temperature} and \textit{inverse temperature}, respectively.

We denote the inner product associated with $\pi_\beta$ by
\[
\langle f,g \rangle_\beta = \int_S f(x)g(x)\pi_\beta(dx), \quad\quad f,g \in L^2(\pi_\beta).
\]
The expectation and variance of a function $f$ with respect to $\pi_\beta$ are denoted as
\[
E_\beta(f) = \int_S f(x)\pi_\beta(dx), \quad \Var_\beta(f) = \int_S (f(x) - E_\beta(f))^2 \pi_\beta(dx) = \langle f,f \rangle_\beta - E_\beta(f)^2.
\]

Sometimes we will want to work with multiple energy functions at once. To avoid ambiguity, in such a case we will denote the Gibbs measure and corresponding inner product, expectation, and variance by $\pi_{\beta,V}$, $\langle \cdot, \cdot \rangle_{\beta,V}$, $E_{\beta,V}$ and $\Var_{\beta,V}$, respectively.

We investigate discrete- and continuous-time Markov processes which are reversible with respect to $\pi_\beta$. In order to handle the presentation in a unified manner, we initially suppose that, for each $\beta > 0$, the Markov process is specified by a Markov semigroup  $(P_\beta^t)_{t \in T}$ acting on $L^2(\pi_\beta)$, where $T$ can be either $\NN_0$ or $\half$.   We will assume that $(P_\beta^t)_{t\in T}$ is reversible with respect to $\pi_\beta$, in the sense that 
\[
\langle P_\beta^t f, g \rangle_\beta = \langle f, P_\beta^t g \rangle_\beta, \text{ for all } t \in T \text{ and } f,g \in L^2(\pi_\beta).
\]
If $T = \half$, we will also assume that $(P_\beta^t)$ is $L^2(\pi_\beta)$-strongly continuous, in the sense that $\lim_{t \searrow 0} \| P_t f - f \|_{L^2(\pi_\beta)} = 0$ for all $f \in L^2(\pi_\beta)$. We will specialize this abstract setting to several fundamental sampling processes used in Markov chain Monte Carlo in \S\ref{ssec:components}. 

The \textit{Laplacian} associated to the semigroup $(P_\beta^t)_{t \in T}$ is a linear operator $L_\beta$ on a domain $D(L_\beta) \subset L^2(\pi_\beta)$. In the discrete-time case $T = \NN_0$, by definition $L_\beta = P_\beta - I$, where $I$ is the identity operator on $L^2(\pi_\beta)$. Reversibility implies that the operator is defined on all of $L^2(\pi_\beta)$, and we can take $D(L_\beta) = L^2(\pi_\beta)$. In the continuous-time case $T = \half$, 
\[
L_\beta g = \lim_{t \searrow 0} \frac{P_\beta^t g - g}{t}, \quad g \in D(L_\beta),
\]
where $D(L_\beta)$ is the set of all $g$ in $L^2(\pi_\beta)$ such that the right-hand limiting expression exists in $L^2(\pi_\beta)$. The strong continuity assumption ensures that $D(L_\beta)$ is dense in $L^2(\pi_\beta)$; see \cite[Appendix A.1]{markovop}.

\subsubsection{Parallel tempering} \label{sssec:ptintro}

Suppose we wish to sample from $\pi_{\bt}$, for some target parameter $\bt \in \ohalf$. Fix $K \in \NN$ and auxiliary parameters 
\begin{equation} \label{eq:invtempsequence}
0 < \beta_1 \leq \beta_2 \leq \cdots \leq \beta_K = \bt. 
\end{equation}
Let $\Pi = \Pi_{\beta_{1:K}}$ denote the product probability measure on $S^{K}$, given by
\begin{equation} \label{eq:productgibbs}
\Pi(dx_{1:K}) = \bigotimes_{i = 1}^K \pi_{\beta_i}(dx_i).
\end{equation}
In parallel tempering, the swap moves can be described by a certain jump kernel $J$ on $S^K$. We define this jump kernel as follows.
%roughly speaking, one constructs a Markov process on the space $S^{K}$ by taking a Markov chain in which coordinates evolve independently according to the semigroups $(P_{\beta_i}^t)_{t \in T}$ and perturbing the chain by a jump process $J$ in which coordinates are swapped according to a certain state-dependent Metropolis--Hastings rate. Since first chain and the jump process are both reversible with respect to the measure $\Pi$, the perturbed chain is also reversible with respect to $\Pi$.
%To define this process precisely, denote 
Denote the density of $\Pi$ with respect to $\mu^{\otimes K} := \mu \otimes \mu \otimes \cdots \otimes \mu$ ($K$ times) by $\widehat{\Pi} = \widehat{\Pi}_{\beta_{1:K}}$, i.e. 
\[
\widehat{\Pi}(x) = \frac{e^{-\sum_{i = 1}^K \beta_i V(x_i)}}{ \prod_{i = 1}^K Z(\beta_i) }, \quad x = x_{1:K} \in S^{K}.
\]
Let $\Sigma_K$ denote the set of permutations of $[K]$, and for $\sigma \in \Sigma_K$ and $x = x_{1:K} \in S^{K}$, let 
\[
\sigma x = (x_{\sigma(1)}, x_{\sigma(2)},\dots,x_{\sigma(K)}) \in S^{K}.
\] 
For $\sigma \in \Sigma_K$, let 
\[
g_\sigma(x) = g_{\sigma,\beta_{1:K}}(x) = 1 \wedge \frac{\widehat{\Pi}(\sigma x)}{\widehat{\Pi}(x)} = 1 \wedge \exp( -\sum_{i = 1}^K \beta_i(V(x_{\sigma(i)}) - V(x_i)) ), \quad x \in S^{K}.
\]
All of the notation above has a natural interpretation when $K = 1$, namely $\Pi = \pi_{\beta_1}$, $\widehat{\Pi} = e^{-{\beta_1 V}}/Z(\beta_1)$, $\Sigma_1 = \{\text{Id}\}$, and $g_{\text{Id}} \equiv 1$.

For $K \geq 2$, let $\mathcal{R}_K$ be the subset of $\Sigma_K$ consisting of all permutations $\sigma$ which transpose the coordinates $i$ and $i+1$ for some $1 \leq i \leq K-1$, leaving all other coordinates fixed.
We define the jump kernel $J = J_{\beta_{1:K}}$ by
\[
J(x_{1:K}, dy_{1:K}) = \frac{1}{K-1} \sum_{\sigma \in \mathcal{R}_K} \left[ g_\sigma(x_{1:K})\delta_{\sigma x_{1:K}}(dy_{1:K}) + (1 - g_\sigma(x_{1:K}))\delta_{x_{1:K}}(dy_{1:K}) \right].
\]
This is the Markov kernel that selects an element $\sigma \in \mathcal{R}_K$ at random and with probability $g_\sigma(x_{1:K})$ permutes the coordinates in $S^K$ according to $\sigma$. 

Depending on whether time is discrete or continuous, we will have different definitions for the semigroup that governs the evolution between jumps. If $T = \NN_0$, we use the transition kernel in which a coordinate $i$ is selected at random, and that coordinate is updated according to the transition kernel $P_{\beta_i}$ while all other coordinates are fixed: 
\begin{equation} \label{eq:transition-d}
\mathbf{P}_{\text{d}}(x_{1:K},dy_{1:K}) = \frac{1}{K} \sum_{i = 1}^K P_{\beta_i}(x_i,dy_i) \otimes \delta_{(x_{1:i-1},x_{i+1:K})}(dy_{1:i-1} dy_{i+1:K}), \quad x_{1:K} \in S^K.
\end{equation} 
If $T = \half$, we instead use the semigroup on $S^K$ in which coordinates evolve independently: 
\begin{equation} \label{eq:transition-c}
\mathbf{P}_{\text{c}}^t(x_{1:K}, dy_{1:K}) = \bigotimes_{i = 1}^K P_{\beta_i}^t(x_i,dy_i), \quad x_{1:K} \in S^{K}, \quad t \in \half.
\end{equation}

We now define the parallel tempering process. In discrete time $T = \mathbb{N}_0$, for some swap rate $a > 0$, the parallel tempering chain takes a step according to the transition kernel $\mathbf{P}_{\text{d}}$ with probability $1/(1+a)$, and it takes a step according to $J$ with probability $a/(1+a)$. That is, the transition kernel is given by 
\begin{equation} \label{eq:pt-kernel}
\mathbf{P}_{\text{PT}}(x,dy) = (\frac{1}{1+a})\mathbf{P}_{\text{d}}(x,dy) + (\frac{a}{1 + a}) J(x,dy). 
\end{equation}
The corresponding Laplacian is 
\begin{equation} \label{eq:LPT-d}
\mathbf{L}_{\text{PT}} = (\frac{1}{1+a}) \mathbf{L}_{\text{d}} + (\frac{a}{1+a})(J - I),
\end{equation}
where $\mathbf{L}_{\text{d}} = \mathbf{P}_{\text{d}} - I$. In continuous time $T = \half$, the process is defined analogously. It evolves according to the semigroup $(\mathbf{P}_{\text{c}}^t)_{t \in \half}$, but at random times, given by an independent Poisson($(K-1)a$) clock, coordinates are permuted according to the jump kernel $J$. (Equivalently, for each $\sigma \in \mathcal{R}_K$ we associate an independent Poisson($a$) clock $\text{C}_\sigma$; when $\text{C}_\sigma$ rings, a swap according to the permutation $\sigma$ is proposed.) Here it is easiest to specify the process through its generator. The Laplacian for the process in which coordinates evolve independently is 
\[
\mathbf{L}_{\text{c}} = \mathbf{L}_{{\text{c}},\beta_{1:K}} = \sum_{i = 1}^K L_{\beta_i}, \quad f \in D(\mathbf{L}_{\text{c}}).
\] 
Here $D(\mathbf{L}_{\text{c}})$ is the domain of the generator $\mathbf{L}_{\text{c}}$; it is the set of all functions $f$ in $L^2(\Pi)$ for which the limiting expression that defines $\mathbf{L}_{\text{c}}f$ exists in $L^2(\Pi)$. The generator then is
\begin{equation} \label{eq:LPT-c}
\mathbf{L}_{\text{PT}}f(x) = \mathbf{L}_{\text{c}}f(x) + (K-1)a (J - I)f(x), \quad f \in D(\mathbf{L_{\text{PT}}}) = D(\mathbf{L_{\text{c}}}).
\end{equation}

\begin{remark} \label{rem:commute} \normalfont
Instead of \eqref{eq:transition-d}, by analogy to \eqref{eq:transition-c} we could have defined $\mathbf{P}_{\text{d}} = \bigotimes_{i = 1}^K P_{\beta_i}$. The spectral gap bounds for discrete-time parallel tempering given in \S\ref{sssec:main-d} would still hold with minimal changes to the statements and proofs. The seemingly disanalogous definitions of $\mathbf{P}_{\text{d}}$ and $\mathbf{P}_{\text{c}}$ lead, however, to the following nice property. Note that it is always possible to `lift' the discrete-time semigroup $(P^t_\beta)_{t \in \NN_0}$ to a continuous-time semigroup $(\widehat{P}^t_\beta)_{t \in \half}$ by introducing a Poisson(1) clock and letting the latter semigroup correspond to the jump process that takes a random step according to $P_\beta$ each time the clock rings. One can also `project' the semigroup $(\widehat{P}^t_\beta)_{t \in \half}$ back down to $(P^t_\beta)_{t \in \NN_0}$ by forgetting the exponential waiting times and just observing the jumps. One can define similar lifting and projection operations for the processes $(\mathbf{P}_{\text{d}}^t)_{t \in \NN_0}$ and  $(\widehat{\mathbf{P}}_{\text{c}}^t)_{t \in \half}$ constructed from $(P^t_{\beta_i})_{t \in \NN_0}$ and $(\widehat{P}^t_{\beta_i})_{t \in \half}$, respectively, where the only difference is that we instead use a Poisson($K$) clock to dictate the jump times. In particular, the lifting and projection operations applied to the component processes and to the resulting processes \eqref{eq:transition-d} and \eqref{eq:transition-c} commute. This property does not hold, however, if we define $\mathbf{P}_{\text{d}}$ as a product chain. 
\end{remark}

\subsubsection{Spectral gap and convergence in total variation} \label{sssec:sg-tv}

To motivate our main results, we here recall the definitions of the Dirichlet form and spectral gap in general and briefly review the relationship between the spectral gap and convergence in total variation. For more details, we refer the reader to \cite[Chapter 12]{LPW2017} and 
\cite[\S4.2.2]{markovop} for the discrete- and continuous-time cases, respectively.

Fix a probability space $(S,\mathcal{S},\pi)$, and denote the usual inner product on $L^2(\pi)$ by $\langle \cdot,\cdot \rangle_\pi$. Let $E_\pi(\cdot)$, $\Var_\pi(\cdot)$ denote the expectation and variance, respectively, with respect to $\pi$. Suppose $(P^t)_{t \in T}$ is a Markov semigroup on $S$ that is ergodic and reversible with respect to $\pi$. We denote the associated Laplacian operator by $L$ and its domain by $D(L) \subset L^2(\pi)$.

The \textit{Dirichlet form} associated with the semigroup $P^t$ is the bilinear form  given by 
\[
\clE(f,g) = \langle f, -L g \rangle_\pi, \quad\quad f,g \in D(L).
\]
By the reversibility assumption, $L$ is self-adjoint and $\clE$ is symmetric. The domain $D(L)$ can be extended to the set $D(\clE)$, defined to be the completion of $D(L)$ with respect to the norm $\| f \|_{\clE} := \| f \|_{L^2(\pi)} + \clE(f,f)$. In discrete time, $L = P - I$ is bounded, so $D(\clE) = L^2(\pi)$. See \cite[Appendix A.3]{markovop} for more details.

Let $D_0(L) = \{f \in D(L) : E_{\pi}(f) = 0\}$. This is a linear subspace of $D(L)$. Self-adjointness implies that $-L$ has a real spectrum. Denote the spectrum of the restriction of $-L$ to $D_0(L)$ by $\sigma(-L|_{D_0(L)})$. The \textit{spectral gap} of the Markov process is the quantity 
$$
\lambda = \inf\{ \theta : \theta \in \sigma(-L|_{D_0(L)}) \}.
$$
The spectral gap also has the variational characterization
\begin{equation} \label{eq:specgapdef}
\lambda = \inf\{ \clE(f,f) : f \in D(L), \Var_\pi(f) = 1 \}.
\end{equation}
If $\lambda$ lies in $\sigma(-L|_{D_0(L)})$ (in other words, the infimum in the definition of $\lambda$ is achieved) and it has a corresponding eigenfunction $\tilde{f}$, normalized to have variance 1, then $\tilde{f}$ achieves the infimum in \eqref{eq:specgapdef}.

In the discrete-time setting, the spectral gap can also be defined as follows. Let $L^2_0(\pi) = \{f \in L^2(\pi) : E_\pi(f) = 0\}$. Denote the spectrum of $P$ by $\sigma(P)$, and denote the spectrum of $P|_{L^2_0(\pi)}$ by $\sigma(P|_{L^2_0(\pi)})$. Since $P$ acts as a contraction on $L^2(\pi)$, $\sigma(P|_{L^2_0(\pi)}) \subset \sigma(P) \subset [-1,1]$. The spectral gap is then given by 
\[
\lambda = 1 - \eta_2, \text{ where } \eta_2 = \sup \{\eta : \eta \in \sigma(P|_{L^2_0(\pi)}) \}.
\]
The \textit{absolute spectral gap} is the quantity  
\[
\lambda^* = 1 - \eta_2^*, \text{ where } \eta_2^* =  \sup\{|\eta| : \eta \in \sigma(P|_{L^2_0(\pi)})\}.
\]

For any two probability measures $\nu_1$ and $\nu_2$ on $(S,\mathcal{S})$, the total variation distance between $\nu_1$ and $\nu_2$ is the quantity 
\[
\| \nu_1 - \nu_2 \|_{\text{TV}} = \sup_{A \subset S} |\nu_1(A) - \nu_2(A)|.
\]
The relationship between convergence in total variation and the spectral gap is as follows. For any probability measure $\eta$ on $(S,\mathcal{S})$, let 
$$
\eta P^t(dy) = \int_{S} \eta(dx)P^t(x,dy), \quad t \in T.
$$
Suppose that $\eta$ is absolutely continuous with respect to $\pi$. If $T = \half$, then
\begin{equation} \label{eq:gap_to_TV}
\| \eta P^t - \pi \|_{\text{TV}} \leq \frac{1}{2}e^{-\lambda t}\left\| \frac{d\eta}{d\pi} - 1 \right\|_{L^2(\pi)}, \quad t \in \half.
\end{equation}
In discrete time $T = \NN_0$, a similar relationship holds, except that we must replace the spectral gap $\lambda$ with the absolute spectral gap $\lambda^*$, giving
\begin{equation} \label{eq:gap_to_TV-d}
\| \eta P^t - \pi \|_{\text{TV}} \leq \frac{1}{2}e^{-\lambda^* t}\left\| \frac{d\eta}{d\pi} - 1 \right\|_{L^2(\pi)}, \quad t \in \NN_0.
\end{equation}
Alternatively, we can modify the Markov kernel, introducing the \textit{lazy chain} $\overline{P} = (I + P)/2$. Denoting the spectral gap and absolute spectral gap of $\overline{P}$ by $\overline{\lambda}$ and $\overline{\lambda}^*$, respectively, we can check that $\overline{\lambda} = \overline{\lambda}^* = \lambda/2$, and hence, 
\begin{equation} \label{eq:gap_to_TV-lazy}
\| \eta \overline{P}^t - \pi \|_{\text{TV}} \leq \frac{1}{2}e^{-\lambda t/2}\left\| \frac{d\eta}{d\pi} - 1 \right\|_{L^2(\pi)}, \quad t \in \NN_0.
\end{equation}
The bounds above motivate defining the \textit{relaxation time}
\[
t_{\text{rel}} = \frac{1}{\lambda^*}.
\]
The relaxation time captures the exponential rate of convergence of a discrete-time Markov process to stationarity in total variation distance.

%\begin{remark} \normalfont Technically, we could do away with the ergodicity assumption, taking \eqref{eq:specgapdef} as the definition of $\lambda$. In the non-ergodic case, $L$ has a nontrivial nullspace, implying $\lambda = 0$. Hence the bounds \eqref{eq:gap_to_TV} and \eqref{eq:gap_to_TV-lazy} would still hold.\end{remark}

\subsubsection{Dirichlet forms for parallel tempering} \label{sssec:DirPT}

For each $\beta \in \ohalf$, we denote the Dirichlet form associated with the semigroup $(P_\beta^t)_{t \in T}$ by $\clE_\beta$, and we denote the corresponding spectral gap by $\lambda_\beta$. We denote the Dirichlet form associated with the parallel tempering process by $\clEPT$ and the spectral gap by $\sgPT$.

Using \eqref{eq:LPT-d} and \eqref{eq:LPT-c}, we can write down formulas for $\clE_{\text{PT}}$ in discrete and continuous time. If $T = \NN_0$, the Dirichlet form is given by 
\begin{equation} \label{eq:def-discdir}
\clEPT(f,g) = \frac{1}{1+a} \langle f, -\mathbf{L}_{\text{d}}g \rangle_{\Pi} + \frac{a}{1+a} \langle f, (I - J)g \rangle_{\Pi}, \quad\quad f,g \in D(\mathbf{L}_{\text{PT}}).
\end{equation}
If $T = \half$, it is given instead by
\begin{equation} \label{eq:def-contdir}
\clEPT(f,g) = \langle f, -\mathbf{L}_{\text{c}}g \rangle_{\Pi} + (K-1)a\langle f, (I - J)g \rangle_{\Pi},  \quad\quad f,g \in D(\mathbf{L}_{\text{PT}}). 
\end{equation}
We will sometimes wish to emphasize the dependence of the Dirichlet form and the spectral gap on the inverse temperature sequence $\beta_1 \leq \beta_2 \leq \cdots \leq \beta_K$. In this case, we will use the notation $\clE_{\beta_{1:K}}$ and $\lambda_{\beta_{1:K}}$ for $\clEPT$ and $\sgPT$, respectively. The Dirichlet form $\clE_{\beta_{1:K}}$ has only been defined for $K \geq 2$, but it is also useful to adopt the convention that 
\[
\clE_{\beta_{1:1}}(f,g) = \clE_{\beta_1}(f,g).
\]
Similarly, $\lambda_{\beta_{1:1}} = \lambda_{\beta_1}$.

For some of our arguments, it will be useful to work with the following truncated spectral gaps. For $m > 0$, let
\begin{equation} \label{eq:truncated}
\lambda_{\beta_k}^{(m)} := \frac{1}{m} \wedge \lambda_{\beta_k}, \qquad \lambda_{\beta_{1:k}}^{(m)} = \frac{1}{m} \wedge \lambda_{\beta_{1:k}}.
\end{equation}
Note that in discrete time the spectral gap is  guaranteed to lie in $[0,2]$, whereas in continuous time the spectral gap can take any value in $\half$.

\subsection{Main results} \label{ssec:main}

\subsubsection{Continuous-time spectral gap bounds} \label{sssec:main-c}

The results presented in this paper are derived as consequences of a certain recursive relationship satisfied by the spectral gaps of parallel tempering processes constructed from different numbers of component chains. We begin with the continuous-time version of this result and its consequences.

Recall the partition function $Z$, defined in \eqref{eq:Gibbs}. For $0 < v \leq w < \infty$, let 
\begin{equation} \label{eq:rdef-c}
\rc(v,w) = \frac{ \left\{\left( \frac{Z(v)}{Z(w)} \right)^{1/2} - \left( \frac{Z(v)}{Z(w)} + \frac{Z(2w - v)}{Z(w)} - 2 \right)^{1/2} \right\}^2 }{ 1 + 2 a^{-1}  +  \frac{Z(v)}{Z(w)} }.
\end{equation}
Since $Z$ is log-convex and decreasing, one may show that $\rc(v,w)$ lies in $[0,(2 + 2 a^{-1})^{-1}]$ for all $v,w$ as above, and for each fixed $v$, $\rc(v,w) \to (2 + 2 a^{-1})^{-1}$ as $w \searrow v$.

\begin{theorem} \label{thm:sgbd-rec-c}
Fix an increasing sequence $0 < \beta_1 \leq \beta_2 \leq \beta_3 \leq \dots $. For each $k \in \{2,3,4,\dots\}$, consider parallel tempering in continuous time with $k$ component chains and inverse temperature sequence $\{\beta_i\}_{1 \leq i \leq k}$, as defined in \S\ref{sssec:ptintro}. Recall the truncated spectral gaps \eqref{eq:truncated}. The following bound holds: For all $k \in \{2,3,4,\dots\}$,
\begin{equation} \label{eq:sgbd-rec-c}
\lambda^{(1)}_{\beta_{1:k}} \geq 
\lambda^{(1)}_{\beta_{1:k-1}} \wedge \Big\{ \rc(\beta_{k-1},\beta_k) \lambda^{(1)}_{\beta_{1:k-1}} + (1 - \rc(\beta_{k-1},\beta_k)) \lambda^{(1)}_{\beta_k} \Big\}.
\end{equation}
Consequently, for all $k \in \{2,3,4,\dots\}$, 
\begin{equation} \label{eq:sgbd-c}
\lambda_{\beta_{1:k}} \geq \lambda^{(1)}_{\beta_1} \prod_{i = 2}^k \rc(\beta_{i-1},\beta_i).
\end{equation}
\end{theorem}

To obtain a small relaxation time for parallel tempering, we would ideally try to maximize the right-hand side of \eqref{eq:sgbd-c} over the parameters. To do this, we must balance three competing conditions: 1) The parameter $\beta_1$ should be small enough that $\lambda^{(1)}_{\beta_1}$ is non-negligible. 2) The ratios $\beta_i/\beta_{i-1}$ should be small enough that the factors $\rc(\beta_{i-1},\beta_i)$ are not too close to zero. 3) $k$ should be small enough that the product is not too small. 

Additional assumptions allow us to obtain a bound that we can optimize over the parameters explicitly. As a consequence of the Holley--Stroock perturbation principle (see e.g.\ \cite[Proposition 4.2.7]{markovop}), the semigroups $P_\beta^t$ will often satisfy a spectral gap bound of the form
\begin{equation} \label{eq:singlechain-sgbd}
\lambda_\beta \geq \kappa e^{-\beta M},
\end{equation}
for all $\beta \in \ohalf$ (or sometimes a smaller interval), where $\kappa$ and $M$ are positive constants. We will assume a bound of the form \eqref{eq:singlechain-sgbd} holds in the next theorem. The exponential decay in $\beta$ captures the typical metastable behavior observed in energy landscapes with multiple potential wells, where passing from one local minimum to another becomes exponentially harder as the temperature goes to zero. We illustrate how a bound of the form \eqref{eq:singlechain-sgbd} arises for Langevin diffusions and Metropolis--Hastings chains in \S\ref{ssec:components}, with more detailed results of this type given in \S\ref{sec:examples}. 
%The sorts of assumptions which the Hamiltonian must satisfy for such a bound to hold are quite minimal. When $S$ is a finite set, a bound of the form \eqref{eq:singlechain-sgbd} is always available. More generally, such a lower bound will hold when, roughly speaking, $V$ may be expressed as a perturbation of some `nice' (e.g. strictly convex) function $U$ by a bounded function $h$. Thus, highly multimodal energy functions are permissible. 
%Moreover, in most of our examples, the lower bound \eqref{eq:singlechain-sgbd} is sharp, in the sense that there choices of $V$ within the general class of energy functions considered for which the lower bound is realized by the spectral gap. 
%Usually, the constants $\kappa$ and $M$ will have a straightforward geometric interpretation. 

We would also like to have a lower bound for the quantities $\rc(\beta_{i-1},\beta_{i})$. For $\beta \in \ohalf$, let 
\begin{equation} \label{eq:Deltak}
\begin{split}
& \clD_1(\beta) = -\frac{\beta Z'(\beta)}{Z(\beta)} = \int_{S} \beta V(x) \pi_\beta (dx), 
\\
& \clD_2(\beta)^2 = \frac{\beta^2 Z''(\beta)}{Z(\beta)} = \int_S \beta^2 V(x)^2 \pi_\beta(dx).
\end{split}
\end{equation}
(The quantity $\beta^{-1}\clD_1(\beta)$ is sometimes referred to as the \textit{internal energy} of the Gibbs ensemble.) 
%The scaling by $\beta$ and $\beta^2$, respectively, ensures that, under appropriate conditions, $\clD_k(\beta)$, $k \in \{1,2\}$, stays uniformly bounded on an interval large enough to contain the sequence of inverse temperatures used in parallel tempering.
Fix $0 \leq b < B \leq \infty$, and let 
\begin{equation} \label{eq:D1D2defs}
D_1[b,B] = \sup_{\beta \in [b,B] \cap (0,\infty)} \clD_1(\beta), \quad\quad D_2[b,B] = \sup_{\beta \in [b,B] \cap (0,\infty)} \clD_2(\beta),
\end{equation}
and 
\begin{equation} \label{eq:tDdef}
\widetilde{D}[b,B] = 2D_1[b,B] + 2D_2[b,B].
\end{equation}
The following lower bound holds: For $\beta \in [b,B] \cap \ohalf$ and $R \in [1,B/\beta]$, 
\begin{equation} \label{eq:littlerbd}
\rc(\beta,R\beta) \geq \exp(-\widetilde{D}[b,B](R - 1) - \log(2 + 2a^{-1})).
\end{equation}
% Analogous lower bounds hold for the quantities $\rd{k}(\beta,R\beta)$ and $\trd{k}(\beta,R\beta)$, for $k \in \{2,3,4,\dots\}$. 
This will be proved in Lemma \ref{lem:ratiobds}. 

The next theorem is obtained by using \eqref{eq:singlechain-sgbd} and \eqref{eq:littlerbd} to lower bound the right-hand side of \eqref{eq:sgbd-c} and optimizing the resulting bound over the $\beta_i$'s with $K$ fixed. 

\begin{theorem} \label{thm:sgbd-optimized-c}
Fix $K \in \{2,3,4,\dots\}$, and assume there exist constants $\kappa \in (0,1]$, $M \in \ohalf$, $D \in (0, M\bt)$, and $b \in [0,\bt)$ such that: 
\begin{enumerate}[label = (\roman*)]
\item \label{it:compgap} The family of measures $\{\pi_\beta\}_{\beta \in \ohalf}$ and family of Markov chains $\{P_\beta^t\}_{\beta \in \ohalf}$ satisfy the bound \eqref{eq:singlechain-sgbd}, for all $\beta \in \left[ \frac{D}{M}, \bt \right]$. 
\item \label{it:Dbd} The following bound holds:
\begin{equation} \label{eq:inrange}
M \cdot b \cdot \left( \frac{D}{M\bt} \right)^{1/K}  \vee \widetilde{D}[b,\bt] \leq D. 
\end{equation}
\end{enumerate}
Choose the inverse temperature sequence $0 < \beta_1 \leq \beta_2 \leq \cdots \leq \beta_{K-1} \leq \beta_K = \bt$ so that the ratios of adjacent $\beta_j$'s are given by 
\begin{equation} \label{eq:betaratio}
\frac{\beta_j}{\beta_{j-1}} = \left( \frac{M \bt}{D} \right)^{1/K}, \qquad 2 \leq j \leq K.
\end{equation}
Then 
\begin{equation} \label{eq:sgbd-opt-c}
\begin{split}
\frac{1}{\sgPT} & \leq \frac{1}{\kappa}\exp( KD \left( \frac{M \bt }{D} \right)^{1/K} - (K-1)\left[ D - \log( 2 + 2a^{-1} ) \right] ).
\end{split}
\end{equation}
\end{theorem}

\begin{remark} \label{rem:0case} \normalfont
If $\widetilde{D}[0,\bt] \leq D$, then assumption \ref{it:Dbd} holds with $b = 0$.
\end{remark}

\begin{remark} \label{rem:tDD2} \normalfont
By Cauchy--Schwarz, $\clD_1(\beta) \leq \clD_2(\beta)$ for any $\beta \in \ohalf$. Consequently, $D_1[0,\bt] \leq D_2[0,\bt]$ and $\widetilde{D}[0,\bt] \leq 4 D_2[0,\bt]$. Thus to verify \ref{it:Dbd}, it suffices to find a bound for $D_2[0,\bt]$.
\end{remark}

The result above shows that if $\bt$ is large, the optimal $K$ should be proportional to $\log(M\bt/D)$. This leads to the following result.

\begin{corollary} \label{cor:Kchoice-c}
Assume there exist constants $\kappa \in (0,1]$, $M, \rho_0 \in \ohalf$, $D \in (0,M\bt)$, and $b \in [0,\bt)$ such that \ref{it:compgap} holds and  
\begin{equation} \label{eq:Dbounds}
M \cdot b \cdot e^{1/\rho_0} \vee \widetilde{D}[b,\bt] \leq D.
\end{equation} 
Let $\Bt = \frac{M \bt}{D}$, and choose $K \in \{2,3,4,\dots\}$ and $\rho \in [\rho_0,\infty)$ such that
\begin{equation} \label{eq:Kchoice}
K = \rho\log \Bt.
\end{equation}
Choose the inverse temperature sequence $0 < \beta_1 \leq \beta_2 \leq \cdots \leq \beta_K = \bt$ such that 
\begin{equation} \label{eq:betachoice2}
\frac{\beta_{j}}{\beta_{j-1}} = e^{1/\rho}, 
\end{equation}
for $2 \leq j \leq K$. Then 
\begin{equation} \label{eq:sgbd-Kchoice-c}
\frac{1}{\sgPT} \leq \frac{1}{\kappa} \cdot \frac{1}{2 + 2a^{-1}} \cdot e^{D} \cdot \Bt^{D \rho(e^{1/\rho} - 1) + \rho \log(2 + 2a^{-1})}.
\end{equation}
\end{corollary}

\begin{remark} \label{rem:complexity} \normalfont
In the introduction, we referred to the possibility of obtaining a bound on the inverse spectral gap that is polynomial in complexity parameters. Here we can describe more precisely when such a result can be obtained. As a general principle, whenever the following three conditions hold,
\begin{enumerate}
    \item $M$ is polynomial in the complexity parameters, 
    \item $\kappa^{-1}$ is polynomial in the complexity parameters, and
    \item $D$ is independent of the complexity parameters,
\end{enumerate}
the spectral gap bound from Corollary \ref{cor:Kchoice-c} will be polynomial in the complexity parameters. In practice, most of the work in deriving a polynomial relaxation time bound goes toward establishing (3). All three conditions will be met in the examples considered in \S\ref{sec:examples}.
% For example, in the case of Gaussian mixtures, we will obtain an $M$ which is linear in dimension, while in the case of the mean-field Potts model, $M$ is linear in the number of sites $n$. In both cases, modifying the family of Gibbs measures as in \ref{ssec:contribution}, we obtain a $D$ that independent of the complexity parameters. More broadly, as explained in \S\ref{sssec:MHgen}, if $S$ is a discrete finite space and the component chains are given by Metropolis--Hastings chains, we can always choose $M$ to be proportional to $\max_{x \in S} V(x)$, which in turn will often be polynomial in some appropriate measure of the size of the system. 
\end{remark}

\begin{remark} \label{rem:sublevel} \normalfont
For $u \in \ohalf$, let  
\[
F(u) = \mu\{x \in S : V(x) \leq u\}.
\]
Using the layer cake representation and integrating by parts, for $k \in \{1,2\}$ and $\beta \in \ohalf$, we have 
\[
\clD_k(\beta)^k = \frac{ \int_0^\infty (u^k - ku^{k-1}) e^{-u} F(u/\beta) du }{ \int_0^\infty e^{-u} F(u/\beta) du }.
\]
The representation is particularly satisfactory insofar as it shows that the quantities \eqref{eq:D1D2defs} are completely determined by the volumes of the energy sublevel sets. Features such as the number of modes or their level of separation are irrelevant for finding the exponent $D$. In fact, to obtain a $D$ that is independent of $\bt$, it suffices to have some control on $F(u)$ near zero and as $u \to \infty$. Geometric features only come into play in the bounds from Theorem \ref{thm:sgbd-optimized-c} and Corollary \ref{cor:Kchoice-c} through the estimate \eqref{eq:singlechain-sgbd}.
\end{remark}

\subsubsection{Discrete-time spectral gap bounds} \label{sssec:main-d} 

A recursive relationship analogous to the one given in Theorem \ref{thm:sgbd-rec-c} holds in discrete time, and we can use this to obtain a bound on the inverse spectral gap and optimize over the parameters in much the same way as in the continuous-time case. An important difference is that we truncate the spectral gap of parallel tempering with $k$ component chains by $1/k$, working with $\lambda_{\beta_{1:k}}^{(k)}$ instead of $\lambda_{\beta_{1:k}}^{(1)}$. This seems to be necessary to obtain a spectral gap bound with polynomial dependence on the $\bt$ comparable to  Corollary \ref{cor:Kchoice-c}. An intuitive explanation for this is the difference of timescales in the discrete and continuous settings. Observe that on a time interval of length $1$, the discrete-time process with $k$ chains will on average attempt a swap move $\frac{a}{a+1}$ times, whereas the continuous-time process on a time interval of the same length will on average attempt a swap move $(k-1)a$ times.

We now describe the discrete-time recursive relationship. Fix $a \in \ohalf$, and for each $k \in \{2,3,4,\dots\}$, define 
\begin{equation} \label{eq:const-d}
\Ad{k} = \begin{cases}
\frac{1}{2(1+a)} & \text{ if } k = 2, \\
\frac{k-2}{k-1} & \text{ if } k \geq 3,
\end{cases}
\quad\quad \Bd{k} = \frac{1}{k(1 + a)}, \quad\quad \Cd{k} = \frac{a}{2(1+a)(k-1)}.
\end{equation}
For such $k$ and for $0 < v \leq w < \infty$, define 
\begin{equation} \label{eq:rdef-d}
\rd{k}(v,w) = \frac{ \left\{\left( \frac{Z(v)}{Z(w)} \right)^{1/2} - \left( \frac{Z(v)}{Z(w)} + \frac{Z(2w - v)}{Z(w)} - 2 \right)^{1/2} \right\}^2 }{ 1 + (k-1)^{-1}\Ad{k} \Cd{k}^{-1}  +  \frac{Z(v)}{Z(w)} }.
\end{equation}
Notice the quantity $(k-1)^{-1}\Ad{k} \Cd{k}^{-1}$ is $O(1)$ as $k \to \infty$.

\begin{theorem} \label{thm:sgbd-rec-d}
Fix an infinite increasing sequence $0 < \beta_1 \leq \beta_2 \leq \beta_3 \leq \dots$. For each $k \in \{2,3,4,\dots\}$, consider parallel tempering in discrete time with $k$ component chains and inverse temperature sequence $\{\beta_i\}_{1 \leq i \leq k}$, as described in \S\ref{sssec:ptintro}. Recall the truncated spectral gaps \eqref{eq:truncated}. The following bound holds: 
\begin{equation} \label{eq:itrecurs-d}
\begin{split}
\lambda_{\beta_{1:k}}^{(k)} & \geq 
\Ad{k}\lambda_{\beta_{1:k-1}}^{(k-1)} \wedge \Big\{ \rd{k}(\beta_{k-1},\beta_k)\Ad{k}\lambda_{\beta_{1:k-1}}^{(k-1)} + \left(1 - \rd{k}(\beta_{k-1},\beta_k) \right)\Bd{k}\lambda_{\beta_k}^{(1)} \Big\}, \quad k \geq 2.
\end{split}
\end{equation}
Consequently,
\begin{equation} \label{eq:sgbd-dit}
\lambda_{\beta_{1:k}} \geq \lambda_{\beta_1}^{(1)} \cdot \frac{1}{2(1 + a)(k-1)} \cdot \prod_{j = 2}^k \rd{j}(\beta_{j-1},\beta_j), \quad k \geq 2.
\end{equation}
\end{theorem}

The same sorts of assumptions as in the continuous-time case allow us to obtain lower bounds that can be explicitly optimized. Here we state the discrete-time versions of Theorem \ref{thm:sgbd-optimized-c} and Corollary \ref{cor:Kchoice-c}.

\begin{theorem} \label{thm:sgbd-optimized-d}
Fix $K \in \{2,3,4,\dots\}$, and assume there exist constants $\kappa \in (0,1]$, $M \in \ohalf$, $D \in (0, M\bt)$, and $b \in [0,\bt)$ such that \ref{it:compgap} and \ref{it:Dbd} hold. Choose the inverse temperature sequence $0 < \beta_1 \leq \cdots \leq \beta_K = \bt$ as in \eqref{eq:betaratio}. Then 
\begin{equation} \label{eq:sgbd-opt-dit}
\begin{split}
\frac{1}{\sgPT} & \leq  2(1 + a)(K-1) \cdot \frac{1}{\kappa} \cdot \exp( KD \left( \frac{M \bt }{D} \right)^{1/K} - (K-1)\left[D - \log(4 + 2a^{-1}) \right] ).
\end{split}
\end{equation}
\end{theorem}

\begin{corollary} \label{cor:Kchoice-d}
Assume there exist constants $\kappa \in (0,1]$, $M, \rho_0 \in \ohalf$, $D \in (0,M\bt)$, and $b \in [0,\bt)$ such that \ref{it:compgap} and \eqref{eq:Dbounds} hold. Choose $K$ and $\rho$ as in \eqref{eq:Kchoice} and choose the inverse temperature sequence $0 < \beta_1 \leq \cdots \leq \beta_K = \bt$ as in \eqref{eq:betachoice2}. Then
\begin{equation} \label{eq:sgbd-Kchoice-dit}
\frac{1}{\sgPT} \leq \frac{1}{\kappa} \cdot \frac{(1+a)(\rho \log \Bt)}{2 + a^{-1}} \cdot e^{D} \cdot \Bt^{D \rho(e^{1/\rho} - 1) + \rho \log(4 + 2a^{-1})}.
\end{equation}
\end{corollary}

Remarks \ref{rem:0case}, \ref{rem:tDD2}, \ref{rem:complexity}, and \ref{rem:sublevel} also apply in the discrete-time setting above. In particular, under the conditions of Remark \ref{rem:complexity}, the bound \eqref{eq:sgbd-Kchoice-dit} will be polynomial in the complexity parameters.

\begin{remark} \label{rem:swap} \normalfont
Notice that the continuous-time estimate \eqref{eq:sgbd-Kchoice-c} decays monotonically with the swap rate $a$, whereas the discrete-time estimate \eqref{eq:sgbd-Kchoice-dit} initially decreases and then increases with $a$. This is to be expected, since in discrete time, as the swap rate $a$ tends to infinity, the probability of advancing the chain according to the kernel $\mathbf{P}_{\text{d}}$ tends to zero (see \eqref{eq:pt-kernel}). A similar phenomenon does not occur in continuous time. 
\end{remark}

% In practice, one verifies the assumption above by finding an upper bound on $\widetilde{D}[b,B]$, where the interval $[b,B]$ is chosen to be as large as possible. In the ideal situation, $\widetilde{D}[0,\infty]$ is finite. In that case, one can take $D = \widetilde{D}[0,\infty]$. Verifying \eqref{eq:Dsandwich} then amounts to showing that $D \leq M \cdot \bt$, and this will not cause any trouble since one always increase $M$ in Assumption \ref{assump:compspec}. 

% If $D = D[0,\infty] < \infty$, then the lower bound on the spectral gap in the next theorem is truly polynomial in $\bt$. As suggested by the heuristic calculation ..., often it will be the case that $D[0,\infty]$ finite. The reason for not imposing this as the assumption but using the weaker (and more complicated) form above is that it will give us considerably more flexibility in applications. For example, when we derive a spectral gap bound for parallel tempering for Gaussian mixtures,  `temperature' will most naturally be interpreted as a multivariate quantity decoupled from the $\beta_i$'s, namely the covariances of the Gaussian distributions which constitute the mixture. We will take $\bt = 1$, and we will just want to find an upper bound for $\widetilde{D}[0,1]$. In the case of the Potts model, the main interest will be to find a spectral gap bound which is polynomial not in the temperature but in the number of sites $n$, and again there will be no reason for finding a bound on $\widetilde{D}[0,\infty]$.

\subsection{Spectral gap bounds for the component processes} \label{ssec:components}

Here we discuss parallel tempering when the component processes follow Langevin dynamics in $\RR^d$ or Metropolis--Hastings dynamics in discrete or continuous spaces.  Our objective is to show that in each of these cases, the component process satisfies the estimate \eqref{eq:singlechain-sgbd} for some constants $\kappa, M \in \ohalf$. This will allow us to apply Theorems \ref{thm:sgbd-optimized-c} and \ref{thm:sgbd-optimized-d} to bound the spectral gap for specific models in \S\ref{sec:examples}. 

\subsubsection{Langevin diffusions} \label{sssec:langevin}

Consider the case where $S = \RR^d$ and the base measure $\mu$ is Lebesgue measure. In the notation of Section \ref{ssec:prelim}, we first consider parallel tempering constructed from component chains with semigroups $P_\beta^t(x,dy) = \PP_x(X(t) \in dy)$, where $X = X^{(\beta)}$ is the diffusion in $\RR^d$ satisfying the Langevin SDE 
\begin{equation} \label{eq:langevinSDE}
dX(t) = -\grad V(X(t))dt + \sqrt{2\beta^{-1}}dB(t), \quad t \in \half.
\end{equation}
Here $B$ is a standard Brownian motion in $\RR^d$. 
%$V$ satisfies the assumptions stated at the beginning of Section \ref{ssec:basic}, and in addition satisfies assumptions sufficient for the SDE above to have a pathwise unique global strong solution, namely (i) $V \in C^2(\RR^d)$, (ii) there exist constants $m > 0$ and $b \geq 0$ such that $\langle x, \grad V(x) \rangle \geq m|x|^2 - b,$ and (iii) the gradient has at most polynomial growth, in the sense that for some constants $C, p > 0$, $|\grad V(x)| \leq C(1 + |x|^p).$ These assumptions also ensure that the generator of $X$ is well-defined (see [...]). 
The generator for the process above is given by 
\[
L_\beta f = -\grad V \cdot \grad f + \beta^{-1} \Delta f, \quad\quad f \in D(L_\beta).
\]
For each $\beta$, the process $X$ is reversible with respect to $\pi_\beta$, and the Dirichlet form is
\begin{equation} \label{eq:langevinDF}
\clE_\beta(f,g) = \langle f, -L_\beta g \rangle_{\beta} = \beta^{-1} \int_{\RR^d} \grad f(x) \cdot \grad g(x) \pi_\beta(dx), \quad\quad f,g \in \mathcal{D}(\clE_\beta).
\end{equation}
The second expression implies that the domain of the Dirichlet form is given by $\mathcal{D}(\clE_\beta) = H^1(\pi_\beta) := \{f \in L^2(\pi_\beta) : \grad f \in L^2(\pi_\beta : \RR^d)\}$, whenever $V$ is locally bounded.

We are here deliberately vague about the assumptions on $V$ needed to ensure that the Langevin SDE is well-posed. The reason is that the arguments establishing our main results depend only on properties of the Dirichlet form, and the assumptions on $V$ stated in the introduction are sufficient for these purposes.
%The right-most expression in \eqref{eq:langevinDF} defines $\clE_\beta$ is a symmetric bilinear form on $H^1(\pi_\beta) := \{f \in L^2(\pi_\beta) : \grad f \in L^2(\pi_\beta : \RR^d)\}$, and this is sufficient for our purposes. 
%The same formula defines $L_\beta$ as an operator on $H^1(\pi_\beta)$. See Remark .... 
In applications, if one must work directly with the underlying process $X$, one can impose additional assumptions on $V$ to ensure that the solution to \eqref{eq:langevinSDE} exists, is pathwise unique, is ergodic, and so forth.

To obtain a lower bound on the associated spectral gap \eqref{eq:specgapdef}, we do impose an additional assumption on $V$; namely, we suppose that 
\[
V(x) = U(x) + h(x), \quad x \in \RR^d,
\]
where $U$ is some function in $C^2(\RR^d)$ satisfying the convexity bound $\grad^2 U \succeq \kappa I$, for some $\kappa > 0$, and $h$ satisfies
\begin{equation}
\sup_{x,y \in \RR^d} |h(x) - h(y)| \leq M/4, 
\end{equation}
for some $M > 0$. We claim that
\begin{equation} \label{eq:poinc-const}
\lambda_\beta \geq \kappa e^{-M\beta}.
\end{equation}
To justify this claim, let $\hat\pi_{U,\beta}(x) = e^{-\beta U(x)}/Z_U(\beta)$, where $Z_U(\beta)$ is the normalization constant making $\hat\pi_{U,\beta}$ into a probability density. 
By the Bakry--\'{E}mery criterion (see \cite[Corollary 4.8.2]{markovop}), $\hat\pi_{U,\beta}$ satisfies a Poincar\'{e} inequality with constant $\kappa^{-1}$. Furthermore, for all $x \in \RR^d$,
$$
e^{-M\beta/2} \hat\pi_{U,\beta}(x) \leq \hat{\pi}_\beta(x) \leq e^{M\beta/2} \hat{\pi}_{U,\beta}(x).
$$
Hence, the bound \eqref{eq:poinc-const} follows by the Holley--Stroock perturbation principle (see, for example, \cite[Proposition 4.2.7]{markovop}). 
Theorem \ref{thm:sgbd-optimized-c} and Corollary \ref{cor:Kchoice-c} then apply to parallel tempering with component chains given by Langevin diffusions, with $\kappa$ and $M$ as above.

% \subsubsection{Jump processes from discrete-time chains}

% Let $P_\beta$, $\beta \in \ohalf$, be a family of Markov kernels on $S$. For each $\beta$, we associate $P_\beta$ with the continuous-time Markov process on $S$ defined by introducing an independent Poisson($1$) clock and considering the process which, each time the clock rings, jumps according to $P_\beta$. Denote the semigroup of the associated continuous-time process by $(\widetilde{P}_{\beta}^t)_{t \in \ohalf}$. Then $P_\beta$ is reversible with respect to $\pi_\beta$ if and only if $\widetilde{P}_{\beta}^t$ is. Moreover, it is easy to check that if $\clE_\beta$ and $\widetilde{\clE}_{\beta}$ are the Dirichlet forms determined by $P_\beta$ and $\widetilde{P}_\beta^t$, respectively, then $\clE_\beta = \widetilde{\clE}_\beta$. Consequently, the spectral gaps also agree. Thus, to show that \eqref{eq:singlechain-sgbd} is satisfied by either process, it suffices to just work with the discrete-time chain $P_\beta$. 

\subsubsection{Metropolis--Hastings chain: general case} \label{sssec:MHgen}

Let $Q(x,dy)$ be a Markov kernel on $S$, and suppose that $\widehat{Q}(x,y) = Q(x,dy)/\mu(dy)$ exists for all $x \in S$. The \textit{Metropolis--Hastings chain with proposal kernel $Q$} for sampling from $\pi_{\beta,V}$ is the Markov chain with transition kernel 
\begin{equation} \label{eq:MHkernel}
P_{\beta,V}(x,dy) = A_{\beta,V}(x,y)Q(x,dy) + \delta_x(dy) \int_{S} (1 - A_\beta(x,z))Q(x,dz),
\end{equation}
where 
\begin{equation} \label{eq:acceptance}
A_{\beta,V}(x,y) = 1 \wedge \frac{ \widehat{Q}(y,x)\hat{\pi}_{\beta,V}(y) }{ \widehat{Q}(x,y)\hat{\pi}_{\beta,V}(x) } = 1 \wedge \frac{\widehat{Q}(y,x)}{\widehat{Q}(x,y)}e^{-\beta(V(y) - V(x))}
\end{equation}
(referred to as the \textit{acceptance probability}). 
One may check that $P_\beta$ is reversible with respect to $\pi_{\beta,V}$. The Dirichlet form associated with $P_\beta$ is 
\[
\clE_{\beta,V}(f,g) = \frac{1}{2}\int_{S \times S} (f(y) - f(x))(g(y) - g(x))A_{\beta,V}(x,y)Q(x,dy)\pi_{\beta,V}(dx).
\]
We denote the spectral gap associated with the chain $P_{\beta,V}$ by $\lambda_{\beta,V}$. A basic result which we will apply to specific examples below is the following.

\begin{proposition} \label{prop:MHpertspec}
Suppose that $Q$ is reversible with respect to $\mu$. Fix $\beta > 0$, and assume that $V = U + h$, where $h$ satisfies the uniform bound
\begin{equation} \label{eq:pert-unifbd}
\sup_{x,y \in S} |h(y) - h(x)| \leq M/5,
\end{equation}
for some $M > 0$. Then 
\begin{equation} \label{eq:MHpertspec}
\lambda_{\beta,V} \geq e^{-M \beta} \lambda_{\beta,U}.
\end{equation}
\end{proposition}

\begin{proof}
In view of \eqref{eq:pert-unifbd}, the following bounds hold:
\[
e^{-2M\beta/5}\hat{\pi}_{\beta,U}(x) \leq \hat{\pi}_{\beta,V}(x) \leq e^{2M\beta/5}\hat{\pi}_{\beta,U}(x).
\]
Furthermore, since $Q$ is reversible, $\widehat{Q}$ is symmetric. Thus 
\[
A_{\beta,V}(x,y) = 1 \wedge e^{-\beta(V(y) - V(x))} \geq e^{-\beta M/5} A_{\beta,U}(x,y). 
\]
Therefore, for any $f$ in the domain of $\clE_{\beta,V}$, we have 
\[
\begin{split}
\mathcal{E}_{\beta,V}(f,f) & = \frac{1}{2}\int_{S \times S} (f(y) - f(x))^2 A_{\beta,V}(x,y)Q(x,dy)\pi_{\beta,V}(dx) \\
& \geq e^{-3M\beta/5} \frac{1}{2} \int_{S \times S} (f(y) - f(x))^2 A_{\beta,U}(x,y)Q(x,dy)\pi_{\beta,U}(dx) \\
& = e^{-3M\beta/5}\clE_{\beta,U}(f,f),
\end{split}
\]
and
\[
\begin{split}
\Var_{\beta,V}(f) &\leq \Var_{\beta,V}(f) + E_{\beta,V}[f - E_{\beta,U}f]^2 \\
& = E_{\beta,V}\left[ (f - E_{\beta,U}f)^2 \right] \\
& \leq e^{2M\beta/5}E_{\beta,U}\left[ (f - E_{\beta,U}f)^2 \right] = e^{2M\beta/5} \Var_{\beta,U}(f).
\end{split}
\]
Taking the ratio of these bounds and minimizing over $f$ gives us the result.
\end{proof}

\subsubsection{Metropolis random walk} \label{sssec:mrw}

Let $S = \RR^d$, let $\mu$ be Lebesgue measure, and fix some energy function $V : \RR^d \to \half$. Consider the \textit{Metropolis random walk (MRW)}. This is the Metropolis--Hastings chain in $\RR^d$ with Gaussian proposal kernel 
\[
Q(x,dy) = Q_\sigma(x,dy) = \frac{1}{(2\pi \sigma^2)^{d/2}}e^{-\frac{|x-y|^2}{2\sigma^2}}dy,
\]
for some $\sigma > 0$. Let $P_{\sigma,\beta,V}$ denote the transition kernel for MRW at inverse temperature parameter $\beta$, as defined in \eqref{eq:MHkernel}. 

The paper \cite{ALPW2024} establishes upper and lower bounds on the spectral gap for MRW when $V = U$, where $U$ is $m$-strongly convex and $\Lambda$-smooth for some $0 < m \leq \Lambda < \infty$. That is, the gradient $\grad U$ exists, and for all $x, z \in \RR^d$, 
\[
\frac{m}{2}|z|^2 \leq U(x + z) - U(x) - \langle \grad U(x), z \rangle \leq \frac{\Lambda}{2}|z|^2.
\]
By Theorem 1 in the above paper, if we choose 
\begin{equation} \label{eq:proposalvar}
\sigma = \varsigma \beta^{-1/2}\Lambda^{-1/2} d^{-1/2},
\end{equation}
for any $\varsigma > 0$, then 
\begin{equation} \label{eq:MRWnice}
\lambda_{\beta,U} \geq C \varsigma^2 \exp(-2\varsigma^2) \frac{m}{\Lambda} \frac{1}{d},
\end{equation}
for some constant $C \geq 1.972 \times 10^{-4}$. Note that the right-hand side is independent of $\beta$.

Now suppose $V = U + h$, where $U$ is as above and $h$ satisfies \eqref{eq:pert-unifbd} for some $M > 0$. Then in view of Proposition \ref{prop:MHpertspec}, the bound \eqref{eq:singlechain-sgbd} is satisfied, with $\kappa$ equal to the right-hand side of \eqref{eq:MRWnice}.

\subsubsection{Metropolis--Hastings chain in a finite space} \label{sssec:mhdisc}

Consider the case where $S$ is a finite set and $\mu$ is a probability measure on $S$. Fix some energy function $V : S \to \half$. Let $m = |S| \in \NN$. Suppose that $Q$ is a Markov kernel on $S$ that is reversible with respect to $\mu$, and suppose $Q$ has spectral gap $\lambda_{\text{prop}}$. To sample from the Gibbs measure $\pi_{\beta} \propto e^{-\beta V} \mu$, we implement the Metropolis--Hastings chain with proposal kernel $Q$. Assume that 
\begin{equation} \label{eq:Munifbd}
0 \leq \sup_{x \in S} V(x) \leq M/5.
\end{equation}
Then we can apply Proposition \ref{prop:MHpertspec} with the trivial decomposition $(U,h) = (0,V)$ to obtain 
\begin{equation} \label{eq:discMH-sgbd}
\lambda_{\beta,V} \geq e^{-\beta M} \lambda_{\text{prop}}.
\end{equation}
Hence, \eqref{eq:singlechain-sgbd} holds with $\kappa = \lambda_{\text{prop}}$.

A very simple choice of $Q$ is possible when $\mu$ is uniform measure on $S$. We can use the uniform proposal $Q(x,y) = \frac{1}{m}$ for all $x,y \in S$. In this case $\lambda_{\text{prop}} = 1$, and \eqref{eq:discMH-sgbd} becomes $\lambda_{\beta,V} \geq e^{-\beta M}$.

An example with more structure arises when $S = F^n$ for some finite set $F$ and $n \in \NN$, and $\mu = \eta^{\bigotimes n}$ for some probability measure $\eta$ on $F$. We can take $Q$ to be given by \textit{Glauber dynamics}, where on each step one coordinate $i \in \{1,\dots,n\}$ is selected uniformly at random and resampled according to $\eta$. That is, for $x = (x_1,\dots,x_n)$ and $y = (y_1,\dots,y_n)$ in $S$, 
\[
Q(x,y) = \sum_{i = 1}^n \frac{1}{n}\eta(y_i) \mathbf{1}\left\{ y_j = x_j \text{ for all } j \neq i \right\}.
\]
It follows from Corollary 12.13 in \cite{LPW2017} that $\lambda_{\text{prop}} = \frac{1}{n}$. Thus \eqref{eq:discMH-sgbd} becomes $\lambda_{\beta,V} \geq \frac{1}{n}e^{-\beta M}$.

It may happen that there is not an efficient method for resampling from $\eta$ or that the measure $\mu$ is not product-form. In this case, Glauber dynamics may still be a sensible choice. One can define $Q$ to resample the coordinates uniformly, i.e. 
\[
Q(x,y) = \sum_{i = 1}^n \frac{1}{n|F|} \mathbf{1}\left\{ y_j = x_j \text{ for all } j \neq i \right\}.
\]
Then $Q$ is reversible with respect to uniform measure on $S$. One can implement Metropolis--Hastings dynamics, with acceptance probability 
\[
A_\beta(x,y) = 1 \wedge \frac{ \mu(y) }{ \mu(x) } e^{-\beta(V(y) - V(x))}.
\]
Here Proposition \ref{prop:MHpertspec} does not apply, and a separate analysis is needed to establish a lower bound on $\lambda_{\beta,V}$. This will be our approach for the mean-field Potts model in \S\ref{ssec:potts}. 

The key point to emphasize is that choosing $M$ based on the crude bound \eqref{eq:Munifbd} is often sufficient to obtain a good relaxation time bound when $S$ is finite. As long as $M$ depends only polynomially on the complexity parameters of the model, there is no obstruction to the inverse spectral gap bound from Corollary \ref{cor:Kchoice-d} being polynomial in the complexity parameters and the choice of $K$ being logarithmic in the complexity parameters.

\section{Sampling applications} \label{sec:examples}

Here we demonstrate the application of the spectral gap bounds from \S\ref{ssec:main} in two examples of sampling distributions: a mixture of two isotropic Gaussians in $\RR^d$ and  the mean-field $q$-state Potts model on $n$ sites. In each case,  proofs of the estimates needed to verify the hypotheses of Corollary \ref{cor:Kchoice-c} and Corollary \ref{cor:Kchoice-d} are presented in Section \ref{sec:exampleproofs}.

\subsection{Gaussian mixtures}

Fix $\mu_1, \mu_2 \in \RR^d$ with $\mu_1 \neq \mu_2$ and $\sigma_1, \sigma_2 \in \ohalf$ with $\sigma_1 \leq \sigma_2$. For $i \in \{1,2\}$, consider the unnormalized isotropic Gaussian functions
\[
\gamma_i(x) = e^{-\frac{1}{2\sigma_i^2}|x - \mu_i|^2}, \quad x \in \RR^d.
\]
Let 
\[
\varrho(x) = p_1 \gamma_1(x) + p_2 \gamma_2(x), \quad\quad x \in \RR^d,
\]
where $p_1 = 1 - p_2 \in (0,1)$. The probability measure $\pi(dx) = \varrho(x)dx/\int_{\RR^d} \varrho(y)dy$ is then the distribution of a mixture of the two isotropic Gaussians $\mathcal{N}(\mu_i, \sigma_i^2 I)$, $i \in \{1,2\}$. Here $I$ is the $d \times d$ identity matrix. Hence, $\pi$ may be viewed as a Gibbs measure with 
\[
H(x) = -\log\varrho(x), \quad x \in \RR^d.
\]

The measure $\pi$ is a protypical example of a bimodal distribution. The energy function $H$ has potential wells at approximately $\mu_1$ and $\mu_2$ provided that $|\mu_1 - \mu_2|$ is sufficiently large, and if $p_1$ and $p_2$ do not depend on the dimension, then 
\[
| H(\mu_1) - H(\mu_2) | = O(1) \text{ as } d \to \infty.
\]
In this setting, we will obtain rapid mixing for parallel tempering, in the sense that the spectral gap decays polynomially in $d$. If the difference $|H(\mu_1) - H(\mu_2)|$ grows with the dimension, rapid mixing is not guaranteed. See Remark \ref{rem:truemix}.

To perform parallel tempering, we must choose a family of Gibbs measures $\pi_\beta$. The natural choice $\pi_\beta(dx) \propto e^{-\beta H(x)} dx$ turns out to be unideal, as the resulting spectral gap bound will decay exponentially in $d$. The reason seems to be related to the transience of random walks in higher dimensions. If the potential well at $\mu_1$ is significantly narrower than the potential well at $\mu_2$, then the higher-temperature component chains may struggle to `discover' the potential well at $\mu_1$ in a short amount of time. See also Remark \ref{rem:correction}. A better choice is as follows. For some $s \in (\sigma_1 \vee \sigma_2, \infty)$ to be chosen later, let
\[
\widetilde{H}(x) = -\log\varrho(x) - \frac{1}{2s^2}(x - \hat{\mu})^T \widehat{A} (x - \hat{\mu}), \quad\quad \tilde{\mu}(dx) = \exp(- \frac{1}{2s^2}(x - \hat{\mu})^T \widehat{A} (x - \hat{\mu}))dx,
\]
where 
\[
\hat{\mu} = \frac{\mu_1 + \mu_2}{2}, \quad\quad \widehat{A} = I - \frac{(\mu_2 - \mu_1)(\mu_2 - \mu_1)^T}{|\mu_2 - \mu_1|^2}.
\]
Here $\widehat{A}$ is the $d \times d$ matrix that maps the span of $\mu_2 - \mu_1$ to zero and acts as the identity on the orthogonal complement of $\mu_2 - \mu_1$. We  define the family of Gibbs probability measures
\[
\tilde{\pi}_\beta(dx) \propto e^{-\beta\widetilde{H}(x) } \tilde{\mu}(dx), \quad \beta > 0.
\]
Since $\tilde{\pi}_1 = \pi_1 = \pi$, we can sample from $\pi$ by applying parallel tempering to the family above with $\bt = 1$. 
%In order to make use of the results of \S\ref{sec:technicalintro}, we should subtract a constant from $\widetilde{H}$ so that the minimum of the energy is zero. 
We let 
\begin{equation} \label{eq:GaussmixV}
V(x) = \widetilde{H}(x) - \min_{y \in \RR^d} \widetilde{H}(y), \quad x \in \RR^d.
\end{equation}
The assumption that $s > \sigma_2$ ensures that the minimum exists.

We implement parallel tempering with component processes given by one of the following classes of processes:

\begin{enumerate}[label = (\alph*)]
\item \textit{Continuous-time Langevin diffusion (see \S\ref{sssec:langevin}).} More precisely, the relevant Langevin SDE defining the process is not \eqref{eq:langevinSDE} with $V$ as above but rather 
\begin{equation} \label{eq:Gmixdiffusion}
dX^{(\beta)}(t) = -\grad \widetilde{H}_\beta(X^{(\beta)}(t))dt + \sqrt{2\beta^{-1}} dB(t),
\end{equation}
where $B$ is a standard Brownian motion, and 
\begin{equation} \label{eq:Wbeta-def}
\widetilde{H}_\beta(x) = \widetilde{H}(x) + \frac{\beta^{-1}}{2s^2}(x - \hat{\mu})^T \widehat{A} (x - \hat{\mu}), \quad x \in \RR^d.
\end{equation}
We choose energy function above because $\tilde{\pi}_\beta(dx) \propto e^{-\beta \widetilde{H}_\beta(x)} dx$, and hence $\tilde{\pi}_\beta$ is the reversible measure for the process \eqref{eq:Gmixdiffusion}. \label{it:GmixLD}

\item \textit{Discrete-time Metropolis random walk (see \S\ref{sssec:mrw}).} We also suppose that for each $\beta > 0$, the variance $\sigma^2$ for the proposal kernel is given by
\begin{equation} \label{eq:varchoice}
\sigma^2 = \varsigma^2  \sigma_2^2 \left( \frac{\beta}{2} + 1 \right)^{-1} \frac{1}{d},
\end{equation}
for some $\varsigma > 0$. As in the Langevin case, the energy function $V$ is replaced with $\widetilde{H}_\beta$, defined by \eqref{eq:Wbeta-def}, so that the resulting process is reversible with respect to $\tilde{\pi}_\beta$. \label{it:GmixMRW}
\end{enumerate}

Recall that two main ingredients are needed to apply Corollaries \ref{cor:Kchoice-c} and \ref{cor:Kchoice-d}: a spectral gap bound of the form \eqref{eq:singlechain-sgbd} for the component processes and a bound on the quantity $\widetilde{D}[0,1]$ defined by \eqref{eq:tDdef}. 

For each $\beta > 0$, let $\sgLDb$ be the spectral gap of the Langevin diffusion \ref{it:GmixLD}, and let $\sgMRWb$ be the spectral gap for the Metropolis random walk \ref{it:GmixMRW}. We also introduce the constant 
\begin{equation} \label{eq:Lipconst}
L = \frac{|\mu_1 - \mu_2|}{\sigma_1\sigma_2} + \sqrt{ \left( \frac{1}{\sigma_1^2} - \frac{1}{\sigma_2^2} \right) \left(\frac{1}{e} + 2\left| \log(\frac{p_1}{p_2}) \right| \right) }.
\end{equation}
The first ingredient is supplied by the following proposition.

\begin{proposition} \label{prop:sg-LD-MRW}
The following bounds hold for all $\beta \in (0,1]$:
\begin{equation} \label{eq:sg-LD-MRW}
\sgLDb \geq \kapLD e^{-\MLD \beta}, \quad\quad \sgMRWb \geq \kapMRW(\beta) e^{-\MMRW \beta},
\end{equation}
where in the Langevin diffusion case, 
\begin{equation} \label{eq:LDconstants}
\kapLD = \frac{1}{2\sigma_2^2}, \quad\quad \MLD = \left( \frac{32d}{\pi} + \frac{16\sqrt{2d}}{\sqrt{\pi}} \right) L^2 \sigma_2^2,
\end{equation}
with $L$ given by \eqref{eq:Lipconst},
and in the Metropolis random walk case, 
\begin{equation} \label{eq:MRWconstants}
\kapMRW(\beta) = \frac{C \varsigma^2 \exp( -2\varsigma^2 )}{(1 + 2\beta^{-1})d}, \quad\quad \MMRW = \left( \frac{40d}{\pi} + \frac{20\sqrt{2d}}{\sqrt{\pi}} \right) L^2 \sigma_2^2,
\end{equation}
where $C$ is the constant from \eqref{eq:MRWnice}.
\end{proposition}

\begin{remark} \normalfont
It may seem odd that $\kapLD$ scales like the reciprocal of the variance $\sigma_2^2$, whereas $\kapMRW(\beta)$ does not. This can be explained by the scaling of the variance of the proposal kernel for MRW, given by \eqref{eq:varchoice}. If we were to rescale time in the Langevin diffusion case by a factor of $\sigma_2^2$, then the resulting $\kapLD$ would also be independent of $\sigma_2^2$. 
\end{remark}

For the second ingredient, we will use the following bound. 

\begin{proposition} \label{prop:gmix-Dbd}
Let 
$
s^2 = \left( 1 - \frac{\alpha}{d} \right)^{-1}\sigma_2^2
$
for some $\alpha \in (0,d)$. The following bound holds:
\begin{equation} \label{eq:Gmix-tDbd}
\widetilde{D}[0,1] \leq -4\log p_2 +  \frac{8|\mu_2 - \mu_1|^2}{\sigma_2^2} + 8\sqrt{2}\alpha + 16.
\end{equation}
\end{proposition}

\begin{remark} \label{rem:correction} \normalfont
The significance of the correction term in the definition of $\widetilde{H}$ becomes clear from this proposition. Adding no correction roughly corresponds to taking $s = \infty$, or equivalently $\alpha = d$. But for such a choice, the bound \eqref{eq:Gmix-tDbd} would grow linearly with the dimension, and the resulting inverse spectral gap bound in the next proposition would grow exponentially with the dimension.
\end{remark}

From these results we obtain the following spectral gap bounds.

\begin{proposition} \label{prop:gmixPT}
Let $s$ be chosen as in Proposition \ref{prop:gmix-Dbd}, and consider parallel tempering applied to the family of Gibbs measures $\tilde{\pi}_\beta$, with target parameter $\bt = 1$. Let 
\begin{equation} \label{eq:GmixD}
D = -4\log p_2 +  \frac{8|\mu_2 - \mu_1|^2}{\sigma_2^2} + 8\sqrt{2}\alpha + 16.
\end{equation}

(i) If the component processes are the Langevin diffusions \ref{it:GmixLD}, choose $K \in \{2,3,4,\dots\}$ and $\rho > 0$ such that 
\[
K = \rho\log( \frac{\MLD}{D} \vee e ).
\]
Fix the sequence $0 < \beta_1 < \beta_2  < \cdots < \beta_K = 1$ such that $\frac{\beta_j}{\beta_{j-1}} = e^{1/\rho}$ for $2 \leq j \leq K$. Then 
\begin{equation} \label{eq:gmix-pt-sg-c}
\frac{1}{\sgPT} \leq  \frac{1 \vee 2\sigma_2^2}{2 + 2a^{-1}} \cdot e^{D} \cdot \left( \frac{\MLD}{D} \vee e \right)^{D\rho(e^{1/\rho} - 1) + \rho\log(2 + 2a^{-1})}.
\end{equation}

(ii) If the component processes are the Metropolis random walks \ref{it:GmixMRW}, choose $K \in \{2,3,4,\dots\}$, $\rho > 0$, and $\beta_j$ for $1 \leq j \leq K$ as in part (i), replacing $\MLD$ with $\MMRW$. Then 
\begin{equation} \label{eq:gmix-pt-sg-dit}
\begin{split}
\frac{1}{\sgPT} & \leq  \kapMRW\left(\frac{D}{\MMRW} \wedge e^{-1}\right)^{-1} \cdot \left( \frac{ 1 + a }{ 2 + a^{-1} } \right) \cdot \left[ \rho \log( \frac{\MMRW}{D} \vee e ) \right] \cdot e^D \\
& \hspace{2.2in} \times \left( \frac{\MMRW}{D} \vee e \right)^{D\rho(e^{1/\rho} - 1) + \rho \log(4 + 2 a^{-1})}.
\end{split}
\end{equation}
\end{proposition}

\begin{remark} \normalfont
To get a sense for how the bounds \eqref{eq:gmix-pt-sg-c} and \eqref{eq:gmix-pt-sg-dit} depend on the parameters of the model, set 
\[
\text{SD}_1 = \frac{|\mu_2 - \mu_1|}{\sigma_1}, \quad\quad \text{SD}_2 = \frac{|\mu_2 - \mu_1|}{\sigma_2}, \quad\quad R = \frac{\sigma_2}{\sigma_1}.
\]
By assumption, $\text{SD}_1 \geq \text{SD}_2$ and $R \geq 1$. If we assume that the quantities $\alpha$ and $|\log (p_2/p_1)|$ are $O(1)$, then the following asymptotics hold as $d, \text{SD}_1, \text{SD}_2, R \to \infty$:  
\[
D = O\left(\text{SD}_2^2 \right), \quad\quad M = O\left( \left[ R^2 \cdot \text{SD}_1^2 +  R^4 \right] \cdot d \right), \quad\quad \frac{M}{D} = O\left( R^4 \cdot d \right),
\]
for $M \in \{\MLD, \MMRW\}$. Whether the component processes are Langevin diffusions or Metropolis random walks, we choose $K = O( \log R + \log d )$. In the Langevin case, the spectral gap bound implies that
\[
\frac{1}{\sgPT} = \exp\left\{ O\left( \text{SD}_2^2 \cdot \log( R^4 \cdot d ) + \log(\sigma_2) \right) \right\},
\]
while in the MRW case, 
\[
\frac{1}{\sgPT} = \exp\left\{ O\left( \text{SD}_2^2 \cdot \log( R^4 \cdot d )  \right) \right\}.
\]
In particular, the bounds \eqref{eq:gmix-pt-sg-c} and \eqref{eq:gmix-pt-sg-dit} are polynomial in $d$. Hence, in both the continuous- and discrete-time implementations of parallel tempering above, we obtain (possibly after inserting a lazy random walk step) a polynomial in $d$ relaxation time.
\end{remark}

\begin{remark} \label{rem:truemix} \normalfont
An alternative parameterization of our model is 
\[
\bar{\varrho}(x) = q_1 \bar{\gamma}_1(x) + q_2\bar{\gamma}_2(x), \quad\quad x \in \RR^d,
\]
where $q_1 = 1 - q_2 \in (0,1)$, and for $i \in \{1,2\}$, $\bar{\gamma}_i(x) = (2\pi \sigma_i^2)^{-d/2} \exp(-\frac{1}{2\sigma_i^2}|x - \mu_i|^2)$ is the $\mathcal{N}(\mu_i,\sigma_i^2)$-density function. This parameterization corresponds to our model with 
\[
p_i = \frac{q_i \sigma_i^{-d}}{q_1 \sigma_1^{-d} + q_2 \sigma_2^{-d}}, \quad i \in \{1,2\}.
\]
If the $q_i$'s do not depend on the dimension and $\sigma_1 < \sigma_2$, then the $p_i$'s do depend on the dimension, and $|H(\mu_1) - H(\mu_2)|$ can grow linearly with $d$. In view of the term $-\log p_2$ in \eqref{eq:GmixD}, $D = \Theta(\text{SD}_2^2 + d)$, and the inverse spectral gap bounds from Proposition \ref{prop:gmixPT} are exponential in $d$. If $\sigma_1 = \sigma_2$, then $p_i = q_i$ and the bounds are polynomial in $d$. 
\end{remark}

Below we prove the spectral gap bounds in Proposition \ref{prop:gmixPT}. We prove Propositions \ref{prop:sg-LD-MRW} and \ref{prop:gmix-Dbd} in \S\ref{app:Gmix}.

\begin{proof}[Proof of Proposition \ref{prop:gmixPT}]
Part (i) is a direct application of Corollary \ref{cor:Kchoice-c}. Choose $D$ as in \eqref{eq:GmixD}, let $M = \MLD \vee De$, and let $\kappa = 1 \wedge \kapLD$. Since $M \geq \MLD$, the hypothesis \ref{it:compgap} is immediate from Proposition \ref{prop:sg-LD-MRW}. Moreover, choosing $b = 0$ and recalling that $\bt = 1$, we see that the bound \eqref{eq:Dbounds} is clearly satisfied for any choice of $\rho_0 \in \ohalf$. Part (i) then follows by substituting $\Bt = \frac{M\bt}{D} = \frac{\MLD}{D} \vee e$ into the formula \eqref{eq:Kchoice} for $K$ and into the bound \eqref{eq:sgbd-Kchoice-c} for the spectral gap. 

Part (ii) follows from Corollary \ref{cor:Kchoice-d}. Once again choose $D$ as in \eqref{eq:GmixD}, and let $M = \MMRW \vee De$. Note that we cannot directly use the second bound in \eqref{eq:sg-LD-MRW} to verify the hypothesis \ref{it:compgap} since $\kapMRW$ depends on $\beta$ and tends to zero as $\beta \to 0$. However, it suffices for the bound \eqref{eq:singlechain-sgbd} to hold for $\beta \in [\frac{D}{M},1]$, where in this case $\frac{D}{M} = \frac{D}{\MMRW} \wedge e^{-1}$. By \eqref{eq:sg-LD-MRW} we have
\[
\sgMRWb \geq \kapMRW\left( \frac{D}{\MMRW} \wedge e^{-1} \right)e^{-\MMRW \beta}, \quad \text{ for } \frac{D}{\MMRW} \wedge e^{-1} \leq \beta \leq 1.
\]
Hence, \ref{it:compgap} holds with $\kappa = \kapMRW\left( \frac{D}{\MMRW} \wedge e^{-1} \right)$ and $M$ chosen as above. The rest of the argument proceeds as in the proof of (i).
\end{proof}

\subsection{The mean-field Potts model} \label{ssec:potts}

Fix $q, n \in \NN$ with $q \geq 2$, and let $S = \{1,2,\dots,q\}^n$. The $q$-state mean-field Potts model is the family of Gibbs measures $\pi_\beta \propto e^{-\beta H} \mu$ on $S$, where $\mu$ is counting measure on $S$, and 
\[
H(x) = -\frac{1}{n} \sum_{1 \leq i < j \leq n} \mathbf{1}\{x_i = x_j\}, \quad x \in S.
\]
One can view $\pi_\beta$ as a probability distribution on $q$-colorings of the complete graph on $n$ vertices. Following standard terminology, we will refer to the coordinate indices $i \in \{1,\dots,n\}$ as the \textit{sites} and the coordinate values $\ell \in \{1,\dots,q\}$ as the \textit{colors}.

Consider the discrete simplex
\begin{equation} \label{eq:discsim}
T_q(n) = \{\mathbf{k} = (k_1,k_2,\dots,k_q) \in \NN_0^q : k_1 + k_2 + \cdots + k_q = n\}.
\end{equation}
For each $\ell \in \{1,2,\dots,q\}$ and $x \in S$, let $N_\ell(x) = |\{i : x_i = \ell\}|$. Let $\mathbf{N}(x) = (N_1(x),N_2(x),$ $\dots,N_q(x)) \in T_q(n)$. We refer to $\mathbf{N}(x)$ as the vector of \textit{magnetizations} associated with the state $x$. We may write
\begin{equation} \label{eq:magH}
H(x) = -\frac{1}{n} \sum_{\ell = 1}^q \frac{N_\ell(x)(N_\ell(x) - 1)}{2} = -\frac{1}{2n} |\mathbf{N}(x)|^2 + \frac{1}{2},
\end{equation}
here using the fact that $\sum_{\ell = 1}^q N_\ell(x) = n$.

Suppose we wish to sample from $\pi_{\bt}$, for some $\bt \in \ohalf$. The papers \cite{BR2004torpid} and \cite{WSH2009torpidPTST} show that parallel tempering on the family of Gibbs measures $\pi_\beta$ can be torpidly mixing when $q \geq 3$. This seems to be caused by the discontinuous phase transition observed for $q \geq 3$ at the (asymptotic in $n$) critical inverse temperature
$$
\beta_c = \frac{ 2(q - 1)\log(q - 1) }{ q-2 }.
$$
The model passes from having a single equilibrium state when $\beta < \beta_c$ to having multiple equilibrium states when $\beta \geq \beta_c$. For more details, see \cite{Wu1982potts, GRW2026limittheorems}. Because there is not a continuous interpolation between mode locations as $\beta$ increases from subcritical to supercritical regimes, the component chains with $\beta < \beta_c$ do not easily find the modes of the distribution with $\beta \geq \beta_c$, and the mode discovery becomes exponentially worse as $n \to \infty$.

This suggests that to use parallel tempering to sample from $\pi_{\bt}$, we should introduce a modified family of Gibbs measures $\tilde{\pi}_\beta$, following the general approach described in \S\ref{ssec:sginformal}, where $w$ is chosen so that the new family does not undergo a phase transition as the temperature changes. Consider the simplex
\[
\mathcal{T}_q := \{\mathbf{p} = (p_1,p_2,\dots,p_q) \in [0,1]^q : p_1 + p_2 + \cdots + p_q = 1\},
\]
and for $\mathbf{p} \in \mathcal{T}_q$, let 
\[
E(\mathbf{p}) = -\sum_{i = 1}^q p_i \log p_i
\]
(with the convention that $0 \log 0 = 0$)
and 
\[
\Psi(\mathbf{p}) = \Psi_{\bt}(\mathbf{p}) = \frac{1}{2}|\mathbf{p}|^2 + \frac{1}{\bt}E(\mathbf{p}).
\]
For $x \in S$, let
\[
\widetilde{H}(x) = \widetilde{H}_{\bt}(x) = -n\Psi_{\bt}\left( \frac{\mathbf{N}(x)}{n} \right)
\]
and 
\[
\tilde{\mu}(x) = \exp(-n E\left(\frac{\mathbf{N}(x)}{n}\right)).
\]
For $\beta > 0$, we define $\tilde{\pi}_\beta$ to be the Gibbs probability measure on $S$ proportional to $e^{-\beta \widetilde{H}}\tilde{\mu}$. In view of \eqref{eq:magH},  
\[
\widetilde{H}(x) = H(x) - \frac{1}{2} - \frac{n}{\bt}E\left( \frac{\mathbf{N}(x)}{n} \right).
\]
Thus $\tilde{\pi}_{\bt} = \pi_{\bt}$, and we can use the family $\tilde{\pi}_\beta$ in parallel tempering to sample from the target distribution.

The family $\{\tilde{\pi}_\beta\}$ is well-suited for parallel tempering because the modified base measure $\tilde{\mu}$ is not exponentially dominated by high-entropy states as $n \to \infty$. This can be seen by writing an expression for the $\tilde{\mu}$-weighted sum of a function of the magnetizations. For $\mathbf{k} = (k_1,k_2,\dots,k_q) \in T_q(n)$, let 
\[
\binom{n}{\mathbf{k}} = \frac{n!}{k_1!k_2!\cdots k_q!}
\]
denote the usual multinomial coefficient. If $f: T_q(n) \to \mathbb{R}$ is a function, then
\begin{equation} \label{eq:magfunc}
\sum_{x \in S} f(\mathbf{N}(x)) \tilde{\mu}(x) = \sum_{\mathbf{k} \in T_q(n)} f(\mathbf{k}) e^{-n E(\mathbf{k}/n)} \binom{n}{\mathbf{k}}.
\end{equation}
By Stirling's approximation \cite{Robbins1955Stir}, for $n \in \NN$,
\begin{equation} \label{eq:stirbd}
\sqrt{2\pi}n^{n+1/2}e^{-n + 1/(12n+1)} < n! < \sqrt{2\pi}n^{n+1/2}e^{-n + 1/(12n)}.
\end{equation}
Using these bounds, we obtain
\begin{equation} \label{eq:logmult}
\log \binom{n}{\mathbf{k}} = n E\left( \frac{\mathbf{k}}{n} \right) -\frac{1}{2}\log( \prod_{k_\ell \neq 0} \frac{k_\ell}{n} ) - (m_+(\mathbf{k})-1)\log\sqrt{2\pi n} + \delta_{n,q}(\mathbf{k}),
\end{equation}
where
\[
m_+(\mathbf{k}) = |\{\ell : k_\ell > 0\}| \in \{1,2,\dots,q\},
\]
and $\delta_{n,q}(\mathbf{k})$ is an error term satisfying the uniform bounds 
\begin{equation} \label{eq:errorbds}
-\frac{q}{12} \leq \delta_{n,q}(\mathbf{k}) \leq 0.
\end{equation}
Thus 
\[
e^{-n E(\mathbf{k}/n)} \binom{n}{\mathbf{k}} = (2\pi n)^{-\frac{q-1}{2}}\lambda_n(\mathbf{k}),
\]
where 
\begin{equation} \label{eq:lambdandef}
\lambda_n(\mathbf{k}) =   (2\pi n)^{\frac{q - m_+(\mathbf{k})}{2}} e^{\delta_{n,q}(\mathbf{k})} \prod_{k_\ell \neq 0} \left(\frac{k_\ell}{n} \right)^{-1/2}.
\end{equation}
Then \eqref{eq:magfunc} may be written as 
\begin{equation} \label{eq:magfunc2}
\sum_{x \in S} f(\mathbf{N}(x))\tilde{\mu}(x) = (2\pi n)^{-\frac{q-1}{2}} \sum_{\mathbf{k} \in T_q(n)} f(\mathbf{k}) \lambda_n(\mathbf{k}).
\end{equation}
The measure $\lambda_n$, appropriately renormalized, does not approach a degenerate limit as $n \to \infty$. It can be viewed as a lattice approximation of an absolutely continuous measure on the simplex $\mathcal{T}_q$; see \eqref{eq:lambdadef}.

To do parallel tempering, we must specify the component chains. These will be given by Glauber dynamics: For each $\beta > 0$, $P_\beta$ is a Metropolis--Hastings chain with proposal kernel 
\begin{equation} \label{eq:Glaubproposal}
Q(x,y) = \sum_{i = 1}^n \frac{1}{nq}\mathbf{1}\left\{y_j = x_j \text{ for all } j \neq i \right\},
\end{equation}
and acceptance rate 
\begin{equation} \label{eq:Glaubaccept}
A_\beta(x,y) = 1 \wedge \frac{\tilde{\pi}_\beta(y)}{\tilde{\pi}_\beta(x)}.
\end{equation}
Let $\sgGl$ denote the spectral gap for the chain $P_\beta$. 

\begin{proposition} \label{prop:sgGlaub}
For all $\beta \in \ohalf$, 
\[
\sgGl \geq \kapGl e^{-\MGl \beta},
\]
where 
\[
\kapGl = (2\pi)^{-\frac{q-1}{2}}e^{-\frac{q}{12}} q^{-1} n^{-\frac{q+3}{2}}, \quad\quad \MGl = n  \left[ \frac{1}{2} + \frac{1}{\bt}\log q \right].
\]
\end{proposition}

%\begin{remark} \normalfont The dependence of $\kapGl$ on $n$ can likely be improved substantially.\end{remark}

\begin{remark} \normalfont 
An alternative choice for $P_\beta$ is the Metropolis--Hastings chain with uniform proposal kernel. While the chain is certainly simpler to analyze, it does not seem possible to obtain a bound of the form \eqref{eq:singlechain-sgbd} in which $\kappa$ does not decay exponentially with $n$.\end{remark}

The second ingredient needed to apply our main results is a bound on the quantity $\widetilde{D}[0,\bt]$, defined by \eqref{eq:tDdef} with
\[
V(x) = \widetilde{H}(x) - \min_{y \in S} \widetilde{H}(y).
\]
To describe such a bound, for $\mathbf{p} \in \mathcal{T}_q$, we define  
\begin{equation} \label{eq:psidef}
\psi(\mathbf{p}) = -\Psi(\mathbf{p}) + \max_{\mathbf{p}' \in \mathcal{T}_q} \Psi(\mathbf{p}').
\end{equation}
Also, for $\mathbf{p}$ in the interior of $\mathcal{T}_q$, let
\begin{equation} \label{eq:lambdadef}
\lambda(\mathbf{p}) = \prod_{\ell = 1}^q p_\ell^{-1/2}.
\end{equation}
Let $l$ be Lebesgue measure on $\mathcal{T}_q$, and for $\alpha > 0$, let 
\begin{equation} \label{eq:Imdef}
\mathcal{J}(\alpha) := \left( \frac{ \int_{\mathcal{T}_q} \alpha^2 \psi(\mathbf{p})^2 e^{-\alpha \psi(\mathbf{p}) } \lambda(\mathbf{p})l(d\mathbf{p}) }{ \int_{\mathcal{T}_q} e^{-\alpha \psi(\mathbf{p}) } \lambda(\mathbf{p})l(d\mathbf{p}) } \right)^{1/2}.
\end{equation}

The global minima of $\psi$ are investigated in the paper \cite{Wu1982potts}, with further details worked out for a more general model in \cite{GRW2026limittheorems}. By \cite[Theorem 2.3]{GRW2026limittheorems}, the all the minima of $\psi$ occur in the interior of $\mathcal{T}_q$. Consequently, by compactness and continuity, there exists $\eps_0 \in (0,1)$ such that, for all $\mathbf{p} = (p_1,\dots,p_q) \in \mathcal{T}_q$,
\[
\min_{i \in \{1,\dots,q\}} p_i \leq 4\eps_0 \quad \Rightarrow \quad \psi(\mathbf{p}) \geq \eps_0.
\]
Recall the quantity \eqref{eq:tDdef}.

\begin{proposition} \label{prop:Potts-tDbd}
Assume 
\begin{equation} \label{eq:nlb0}
n \geq n_0(q,\eps_0,\bt) := \frac{2(q-1)}{\eps_0} \vee 2\pi.
\end{equation}
The following bound holds,
\begin{equation} \label{eq:PottstDbd}
\widetilde{D}[0,\bt] \leq Q_1 \mathcal{J}^* + Q_2,
\end{equation}
where  
\[
\mathcal{J}^* = \sup_{\alpha \in (0,\infty)} \mathcal{J}(\alpha) < \infty,
\]
and the constants are given as follows:
\begin{equation} \label{eq:Q1Q2def}
\begin{split}
& Q_1 = 4\exp( \frac{q}{2}\left[\log q-6\log \eps_0 +4\bt+\log(1 + \frac{1}{\bt})+13\right]+\frac{\log2}{2} ), \\
& Q_2 = 4\exp( \frac{q}{2}\left[2\log q-7\log\eps_0 +5\bt+\log(1 + \frac{1}{\bt})+14\right] ) \\
& \hspace{1in} + 4\exp( \frac{q}{2}\left[3\log q-7\log\eps_0+2\bt+3\log(1 + \frac{1}{\bt})+13\right] ).
\end{split}
\end{equation}
\end{proposition}

\begin{remark} \normalfont
We felt that it was important to obtain an upper bound for $\widetilde{D}[0,\bt]$ that is independent of $n$ and sufficiently explicit that it can at least in principle be computed numerically for specific choices of $q$ and $\bt$. For the sake of brevity, we did not seek any further refinements of the bound.

Although we have defined $\eps_0$ implicitly in terms of the function $\psi$, it should be possible to obtain an explicit value for $\eps_0$ through appropriate bounds on the derivatives of $\psi$. Moreover, the proof we supply of finiteness of $\mathcal{J}^*$ can in principle be converted into an explicit upper bound for $\mathcal{J}^*$ by obtaining bounds on the Hessian of $\psi$ near its minima. The constants $Q_1$ and $Q_2$, though explicit, are certainly not optimal.
\end{remark}

Propositions \ref{prop:sgGlaub} and \ref{prop:Potts-tDbd} are proved in \S\ref{app:Potts}. From the two propositions, we obtain the following result.

\begin{proposition} \label{prop:PTPotts-sgbd}
Consider parallel tempering applied to the family of Gibbs measures $\tilde{\pi}_\beta$, with target parameter $\bt \in \ohalf$. Assume that the component chains are given by the Glauber dynamics described above. Furthermore, assume that $n \geq n_0(q,\eps_0,\bt)$, where $n_0$ is defined as in \eqref{eq:nlb0}.

Let 
\[
D = Q_1 \mathcal{J}^* + Q_2,
\]
where the quantities $Q_1$, $Q_2$, and $\mathcal{J}^*$ are defined as in Proposition \ref{prop:Potts-tDbd}, and let $\kapGl$ and $\MGl$ be defined as in Proposition \ref{prop:sgGlaub}. Choose $K \in \{2,3,4,\dots\}$ and $\rho > 0$ so that 
\[
K = \rho \log( \frac{\bt \MGl}{D} \vee e ).
\]
Fix the sequence $0 < \beta_1 < \beta_2  < \cdots < \beta_K = \bt$ such that $\frac{\beta_j}{\beta_{j-1}} = e^{1/\rho}$ for $2 \leq j \leq K$. Then 
\begin{equation} \label{eq:Potts-pt-sg-dit}
\begin{split}
\frac{1}{\sgPT} & \leq  \frac{1}{\kapGl} \cdot \left(\frac{1+a}{2 + a^{-1}}\right) \cdot \left[ \rho \log( \frac{\bt \MGl}{D} \vee e ) \right] \cdot e^D \\
& \hspace{2in} \times \left( \frac{\bt \MGl}{D} \vee e \right)^{D\rho(e^{1/\rho} - 1) + \rho \log(4 + 2 a^{-1})}.
\end{split}
\end{equation}
\end{proposition}

\begin{remark} \normalfont
Since $\kapGl$ decays polynomially in $n$ and $\MGl$ grows linearly in $n$, the proposition shows that $1/\sgPT$ grows polynomially in $n$. This shows that parallel tempering as implemented above, after perhaps inserting a lazy random walk step, has a relaxation time that is polynomial in $n$.
\end{remark}

\begin{proof}[Proof of Proposition \ref{prop:PTPotts-sgbd}]
The result is a direct application of Corollary \ref{cor:Kchoice-d} with $M = \MGl \vee (De/\bt)$ and $\kappa = \kapGl$. See also the proof of Proposition \ref{prop:gmixPT}.
\end{proof}

\section{Proof of the spectral gap bounds} \label{sec:specproof}

In this section, we will prove the main results stated in \S\ref{ssec:main}. Although we stated these results separately for continuous-time and discrete-time component chains, the arguments establishing these results are most efficiently presented in parallel. We will first prove the recursive spectral gap bounds of Theorems \ref{thm:sgbd-rec-c} and \ref{thm:sgbd-rec-d}. We will then use these results to prove Theorems \ref{thm:sgbd-optimized-c} and \ref{thm:sgbd-optimized-d} and Corollaries \ref{cor:Kchoice-c} and \ref{cor:Kchoice-d}.

\subsection{Proof of Theorems \ref{thm:sgbd-rec-c} and \ref{thm:sgbd-rec-d}}

Fix an infinite increasing sequence $0 < \beta_1 \leq \beta_2 \leq \beta_3 \leq \dots$. 
The first step to proving Theorems \ref{thm:sgbd-rec-c} and \ref{thm:sgbd-rec-d} is to show that the collection of Dirichlet forms $\clE_{\beta_{1:k}}$, $k \in \NN$, satisfies a recursion relation.  

\begin{lemma} \label{lem:recurs}
Let $k \in \{2,3,4,\dots\}$, and let $\tau_k = (k - 1 \ k) \in \Sw_k$. For every $h$ in the domain of the Dirichlet form,
\begin{equation} \label{eq:recurs}
\begin{split}
\clE_{\beta_{1:k}}(h,h) & \geq A_k \int_S \clE_{\beta_{1:k-1}}(h(\cdot,x_k),h(\cdot, x_k))  \pi_{\beta_k}(dx_k)  \\
& \quad + B_k \int_{S^{k-1}} \clE_{\beta_k}(h(x_{1:k-1},\cdot),h(x_{1:k-1},\cdot)) \Pi_{\beta_{1:k-1}}(dx_{1:k-1}) \\
& \quad + C_k \int_{S^{k}} \left( h(\tau_k x_{1:k}) - h(x_{1:k})\right)^2 g_{\tau_k,\beta_{1:k}}(x_{1:k})\Pi_{\beta_{1:k}}(dx_{1:k}),
\end{split} 
\end{equation}
where 
\[
(A_k, B_k, C_k) = \begin{cases}
(1, 1, a/2) & \text{ if } T = \half, \\
(\Ad{k}, \Bd{k}, \Cd{k}) & \text{ if } T = \NN_0,
\end{cases}
\]
recalling that the constants in the second case are defined by \eqref{eq:const-d}.
Moreover, if $T = \half$, then \eqref{eq:recurs} is an equality.
\end{lemma}

\begin{proof}
Recall the definition of the Dirichlet form in the discrete- and continuous-time cases \eqref{eq:def-discdir} and \eqref{eq:def-contdir}, respectively. First we prove the result in the continuous-time case. Recall
\begin{equation} \label{eq:Etaut}
\begin{split}
\clE_{\beta_{1:k}}(h,h) = \begin{cases}
\langle h, -\mathbf{L}_{\beta_{1:k}}h \rangle_{\beta_{1:k}} + (k-1)a\langle h,(I - J_{\beta_{1:k}})h \rangle_{\beta_{1:k}} & \text{ if } k \geq 2, \\
\langle h, -L_{\beta_1}h \rangle_{\beta_{1:k}} & \text{ if } k = 1.
\end{cases}
\end{split}
\end{equation}
Fix $k \geq 2$. Using the equality $\mathbf{L}_{\beta_{1:k}} = \mathbf{L}_{\beta_{1:k-1}} + L_{\beta_k}$ and the product structure of $\Pi_{\beta_{1:k}}$, we may write 
\begin{equation} \label{eq:nonswap-term}
\begin{split}
\langle h, -\mathbf{L}_{\beta_{1:k}}h \rangle_{\beta_{1:k}} & = \int_S \langle h(\cdot,x_k), -\mathbf{L}_{\beta_{1:k-1}}h(\cdot, x_k) \rangle_{\beta_{1:k-1}} \pi_{\beta_k}(dx_k) \\
& \quad\quad + \int_{S^{k-1}}  \langle h(x_{1:k-1},\cdot), -L_{\beta_k}h(x_{1:k-1},\cdot) \rangle_{\beta_k} \Pi_{\beta_{1:k-1}}(dx_{1:k-1}) \\
& = \int_S \langle h(\cdot,x_k), -\mathbf{L}_{\beta_{1:k-1}}h(\cdot, x_k) \rangle_{\beta_{1:k-1}} \pi_{\beta_k}(dx_k) \\
& \quad\quad + \int_{S^{k-1}} \clE_{\beta_k}(h(x_{1:k-1},\cdot),h(x_{1:k-1},\cdot)) \Pi_{\beta_{1:k-1}}(dx_{1:k-1}).
\end{split}
\end{equation}
Furthermore, 
\[
\begin{split}
& \langle h,(I - J_{\beta_{1:k}})h \rangle_{\beta_{1:k}} = \left\langle h(x_{1:k}), -\frac{1}{k-1} \sum_{\sigma \in \Sw_k} g_{\sigma, \beta_{1:k}}(x_{1:k})[h(\sigma x_{1:k}) - h(x_{1:k})] \right\rangle_{\beta_{1:k}} \\
& \quad\quad = -\frac{1}{k-1} \sum_{\sigma \in \Sw_k} \int_{S^{k}} h(x_{1:k})[h(\sigma x_{1:k}) - h(x_{1:k})] \left[ \widehat{\Pi}_{\beta_{1:k}}(\sigma x_{1:k}) \wedge \widehat{\Pi}_{\beta_{1:k}}(x_{1:k}) \right] \mu^{\otimes k}(dx_{1:k}),
\end{split}
\]
here observing that $g_{\sigma, \beta_{1:k}}(x_{1:k}) \widehat{\Pi}_{\beta_{1:k}}(x_{1:k}) = \widehat{\Pi}_{\beta_{1:k}}(\sigma x_{1:k}) \wedge \widehat{\Pi}_{\beta_{1:k}}(x_{1:k})$. Since $\Sw_k = \Sw_{k-1} \cup \{\tau_k\}$, we can write
\begin{equation} \label{eq:swap-term+}
\langle h,(I - J_{\beta_{1:k}})h \rangle_{\beta_{1:k}} = I_1 + I_2,
\end{equation}
where 
\[
I_1 = -\frac{1}{k-1} \sum_{\sigma \in \Sw_{k-1}} \int_{S^{k}} h(x_{1:k})[h(\sigma x_{1:k}) - h(x_{1:k})] \left[ \widehat{\Pi}_{\beta_{1:k}}(\sigma x_{1:k}) \wedge \widehat{\Pi}_{\beta_{1:k}}(x_{1:k}) \right] \mu^{\otimes k}(dx_{1:k}),
\]
and 
\[
I_2 = -\frac{1}{k-1}\int_{S^{k}} [h(x_{1:k})h(\tau_k x_{1:k}) - h(x_{1:k})^2] \left[ \widehat{\Pi}_{\beta_{1:k}}(\tau_k x_{1:k}) \wedge \widehat{\Pi}_{\beta_{1:k}}(x_{1:k}) \right] \mu^{\otimes k}(dx_{1:k}). 
\]
(If $k = 2$, then $\Sw_{k-1} = \emptyset$ and we interpret $I_1 = 0$.) For each $\sigma \in \Sw_{k-1}$, since $\sigma$ fixes the $k$th coordinate of $x_{1:k}$,
\[
\widehat{\Pi}_{\beta_{1:k}}(\sigma x_{1:k}) \wedge \widehat{\Pi}_{\beta_{1:k}}(x_{1:k}) = \left[\widehat{\Pi}_{\beta_{1:k-1}}(\sigma x_{1:k-1}) \wedge \widehat{\Pi}_{\beta_{1:k-1}}(x_{1:k-1}) \right] \hat{\pi}_{\beta_k}(x_k),
\]
and hence, if $k \geq 3$,
\begin{equation} \label{eq:I1formula}
\begin{split}
I_1 & = -\frac{1}{k-1} \sum_{\sigma \in \Sw_{k-1}} \int_{S^{k}} h(x_{1:k})[h(\sigma x_{1:k}) - h(x_{1:k})] \\
& \hspace{1.5in} \times \left[ \widehat{\Pi}_{\beta_{1:k-1}}(\sigma x_{1:k-1}) \wedge \widehat{\Pi}_{\beta_{1:k-1}}(x_{1:k-1}) \right] \hat{\pi}_{\beta_k}(x_k) \mu^{\otimes k}(dx_{1:k}) \\
& = \frac{k-2}{k-1}\int_{S} \langle h(\cdot,x_k), (I - J_{\beta_{1:k-1}})h(\cdot,x_k) \rangle_{\beta_{1:k-1}} \pi_{\beta_k}(dx_k).
\end{split}
\end{equation}
Furthermore, the quantity $\widehat{\Pi}_{\beta_{1:k}}(\tau_k x_{1:k}) \wedge \widehat{\Pi}_{\beta_{1:k}}(x_{1:k})$ is invariant under the transposition of coordinates by $\tau_k$. Hence, we can replace the quantity $h(x_{1:k})^2$ in the definition of $I_2$ with $\frac{1}{2}h(x_{1:k})^2 + \frac{1}{2}h(\tau_k x_{1:k})^2$, giving us 
\begin{equation} \label{eq:I2bound}
\begin{split}
I_2 & = -\frac{1}{k-1}\int_{S^{k}} \left( h(x_{1:k})h(\tau_k x_{1:k}) - \frac{1}{2}h(x_{1:k})^2 - \frac{1}{2}h(\tau_k x_{1:k})^2 \right) \\
& \hspace{2.5in} \times \left[ \widehat{\Pi}_{\beta_{1:k}}(\tau_k x_{1:k}) \wedge \widehat{\Pi}_{\beta_{1:k}}(x_{1:k}) \right] \mu^{\otimes k}(dx_{1:k})  \\
& = \frac{1}{2(k-1)} \int_{S^{k}} \left( h(\tau_k x_{1:k}) - h(x_{1:k})\right)^2 g_{\tau_k,\beta_{1:k}}(x_{1:k})\Pi_{\beta_{1:k}}(dx_{1:k}).
\end{split}
\end{equation}
In view of \eqref{eq:Etaut}, \eqref{eq:nonswap-term}, and \eqref{eq:swap-term+}, 
\[
\begin{split}
\clE_{\beta_{1:k}}(h,h) & =  \int_S \langle h(\cdot,x_k), -\mathbf{L}_{\beta_{1:k-1}}h(\cdot, x_k) \rangle_{\beta_{1:k-1}} \pi_{\beta_k}(dx_k) + (k-1)a I_1  \\
& \quad\quad\quad +  \int_{S^{k-1}} \clE_{\beta_k}(h(x_{1:k-1},\cdot),h(x_{1:k-1},\cdot)) \Pi_{\beta_{1:k-1}}(dx_{1:k-1}) + (k-1)a I_2.
\end{split}
\]
Also, observe that if $k \geq 3$,
\[
\begin{split}
& \int_S \langle h(\cdot,x_k), -\mathbf{L}_{\beta_{1:k-1}}h(\cdot, x_k) \rangle_{\beta_{1:k-1}} \pi_{\beta_k}(dx_k) + (k-1)a I_1 \\
& \quad\quad\quad = \int_S \Big\{\langle h(\cdot,x_k), -\mathbf{L}_{\beta_{1:k-1}}h(\cdot, x_k) \rangle_{\beta_{1:k-1}} \\
& \hspace{1in} + (k-2)a \langle h(\cdot,x_k), (I - J_{\beta_{1:k-1}})h(\cdot,x_k) \rangle_{\beta_{1:k-1}} \Big\} \pi_{\beta_k}(dx_k) \\
& \quad\quad\quad = \int_S \clE_{\beta_{1:k-1}}(h(\cdot,x_k),h(\cdot, x_k))  \pi_{\beta_k}(dx_k).
\end{split}
\]
Moreover, if $k = 2$, then the same equality holds because $I_1 = 0$. The result follows by combining the last two displays and the formula \eqref{eq:I2bound} for $I_2$.

The proof of the discrete-time bound proceeds in the same way, with a few minor changes. Recall
\begin{equation} \label{eq:Etaut-d}
\begin{split}
\clE_{\beta_{1:k}}(h,h) = \begin{cases}
\frac{1}{1+a}\langle h, -\mathbf{L}_{\beta_{1:k}}h \rangle_{\beta_{1:k}} + \frac{a}{1+a}\langle h,(I - J_{\beta_{1:k}})h \rangle_{\beta_{1:k}} & \text{ if } k \geq 2, \\
\langle h, -L_{\beta_1}h \rangle_{\beta_{1:k}} & \text{ if } k = 1.
\end{cases}
\end{split}
\end{equation}
Due to the difference in coefficients and in the definitions of the Laplacian in the discrete- and continuous-time cases, instead of \eqref{eq:nonswap-term}, we get 
\begin{equation} \label{eq:nonswap-term-d}
\begin{split}
\langle h, -\mathbf{L}_{\beta_{1:k}}h \rangle_{\beta_{1:k}} & = \frac{k-1}{k}\int_S \langle h(\cdot,x_k), -\mathbf{L}_{\beta_{1:k-1}}h(\cdot, x_k) \rangle_{\beta_{1:k-1}} \pi_{\beta_k}(dx_k) \\
& \quad\quad + \frac{1}{k}\int_{S^{k-1}} \clE_{\beta_k}(h(x_{1:k-1},\cdot),h(x_{1:k-1},\cdot)) \Pi_{\beta_{1:k-1}}(dx_{1:k-1}).
\end{split}
\end{equation}
Since the definition of the jump kernel $J$ does not change in the discrete- and continuous-time cases, \eqref{eq:swap-term+} and \eqref{eq:I1formula} still hold. In view of \eqref{eq:Etaut-d}, \eqref{eq:nonswap-term-d}, and \eqref{eq:swap-term+}, for $k \geq 2$,
\[
\begin{split}
\clE_{\beta_{1:k}}(h,h) & = \frac{k-1}{k(1 + a)}\int_S \langle h(\cdot,x_k), -\mathbf{L}_{\beta_{1:k-1}}h(\cdot, x_k) \rangle_{\beta_{1:k-1}} \pi_{\beta_k}(dx_k) + \frac{a}{1+a} I_1  \\
& \quad\quad + \frac{1}{k(1+a)}\int_{S^{k-1}} \clE_{\beta_k}(h(x_{1:k-1},\cdot),h(x_{1:k-1},\cdot)) \Pi_{\beta_{1:k-1}}(dx_{1:k-1}) + \frac{a}{1+a} I_2,
\end{split}
\]
again interpreting $I_1$ as zero if $k = 2$. In view of \eqref{eq:I1formula}, if $k \geq 3$,
\[
\begin{split}
& \frac{k-1}{k(1 + a)}\int_S \langle h(\cdot,x_k), -\mathbf{L}_{\beta_{1:k-1}}h(\cdot, x_k) \rangle_{\beta_{1:k-1}} \pi_{\beta_k}(dx_k) + \frac{a}{1+a} I_1 \\
& \quad\quad\quad \geq \frac{k-2}{k-1} \int_S \bigg\{ \frac{1}{1+a} \langle h(\cdot,x_k), -\mathbf{L}_{\beta_{1:k-1}}h(\cdot, x_k) \rangle_{\beta_{1:k-1}} \\
& \hspace{2in} + \frac{a}{1+a} \langle h(\cdot,x_k), (I - J_{\beta_{1:k-1}})h(\cdot,x_k) \rangle_{\beta_{1:k-1}} \bigg\} \pi_{\beta_k}(dx_k) \\
& \quad\quad\quad = \frac{k-2}{k-1} \int_S \clE_{\beta_{1:k-1}}(h(\cdot,x_k),h(\cdot, x_k))  \pi_{\beta_k}(dx_k).
\end{split}
\]
The same bound holds if $k = 2$, except the coefficient $\frac{k-2}{k-1}$ is replaced by $\frac{1}{2(1+a)}$.
The result follows by combining the last two displays and equation \eqref{eq:I2bound} for $I_2$. 
\end{proof}

We now prove our main results.

\begin{proof}[Proof of Theorems \ref{thm:sgbd-rec-c} and \ref{thm:sgbd-rec-d}] 
To prove the lower bounds from Theorems \ref{thm:sgbd-rec-c} and \ref{thm:sgbd-rec-d}, we will use the variational characterization of the spectral gap \eqref{eq:specgapdef}. Fix $k \geq 2$. Let $f$ be a function in the domain of $\clE_{\beta_{1:k}}$ with $\Var_{\beta_{1:k}}(f) = 1$. We will first find a lower bound for $\clE_{\beta_{1:k}}(f,f)$ and then optimize over $f$. Subtracting a constant from $f$ if necessary, we may assume without loss of generality that $E_{\beta_{1:k}} f = 0$. The argument now proceeds in four steps.

\textit{Step 1. First we prove some identities for the variances defined in \S\ref{sssec:basic}.} For $y,z \in S$, let
\[
f_1(y) = E_{\beta_{1:k-1}} f(\cdot,y), \quad\quad f_2(y,z) = E_{\beta_{1:k-2}} f(\cdot, y,z). 
\]
(If $k = 2$, we let $f_2(y,z) = f(y,z)$.) We compute:
\begin{align} \label{eq:varsplit1}
& \Var_{\beta_{1:k}}(f) \notag \\
& = \int_{S^{k}} (f(x_{1:k-1},x_k) - E_{\beta_{1:k-1}}f(\cdot,x_k) + E_{\beta_{1:k-1}}f(\cdot,x_k) - E_{\beta_{1:k}} f)^2 \Pi_{\beta_{1:k-1}}(dx_{1:k-1})\pi_{\beta_k}(dx_k) \notag \\
& = \int_{S^{k}} (f(x_{1:k-1},x_k) - E_{\beta_{1:k-1}}f(\cdot,x_k))^2 \Pi_{\beta_{1:k-1}}(dx_{1:k-1})\pi_{\beta_k}(dx_k) \notag \\
& \quad + 2\int_{S^{k}} (f(x_{1:k-1},x_k) - E_{\beta_{1:k-1}}f(\cdot,x_k))(E_{\beta_{1:k-1}}f(\cdot,x_k) - E_{\beta_{1:k}} f) \Pi_{\beta_{1:k-1}}(dx_{1:k-1})\pi_{\beta_k}(dx_k) \notag \\
& \quad + \int_{S^{k}} (E_{\beta_{1:k-1}}f(\cdot,x_k) - E_{\beta_{1:k}} f)^2 \Pi_{\beta_{1:k-1}}(dx_{1:k-1})\pi_{\beta_k}(dx_k) \notag \\
& = \int_{S} \Var_{\beta_{1:k-1}}(f(\cdot,y)) \pi_{\beta_k}(dy) + \Var_{\beta_k}(f_1). 
\end{align}
Here the two terms in the last line are obtained from the first and last terms of the preceding three-term expansion, with the middle term vanishing. If $k \geq 3$, we may iterate this identity a second time to obtain 
\begin{equation} \label{eq:varsplit2}
\begin{split}
\Var_{\beta_{1:k}}(f) & = \int_{S \times S} \Var_{\beta_{1:k-2}}(f(\cdot,y,z)) \pi_{\beta_{k-1}}(dy)\pi_{\beta_k}(dz) \\
& \quad\quad + \int_{S} \Var_{\beta_{k-1}}(f_2(\cdot,z))\pi_{\beta_k}(dz)  + \Var_{\beta_k} (f_1).
\end{split}
\end{equation}
If $k = 2$, then $f_2 = f$, and the equality is still valid if we interpret $\Var_{\beta_{k-2}}(\cdot) = 0$.

\textit{Step 2. We next find lower bounds for the first two terms on the right-hand side of \eqref{eq:recurs} from Lemma \ref{lem:recurs} with $h = f$.} Observe that by \eqref{eq:specgapdef},  
\begin{equation} \label{eq:Eterm1bd}
\begin{split}
\int_S \clE_{\beta_{1:k-1}}(f(\cdot,x_k),f(\cdot, x_k))  \pi_{\beta_k}(dx_k) & \geq \lambda_{\beta_{1:k-1}}\int_{S} \Var_{\beta_{1:k-1}}(f(\cdot, x_k))\pi_{\beta_k}(dx_k) \\
& = \lambda_{\beta_{1:k-1}}(1 - \Var_{\beta_k}(f_1)),
\end{split}
\end{equation}
here using the identity \eqref{eq:varsplit1} and recalling that $\Var_{\beta_{1:k}}(f) = 1$. Furthermore, by \eqref{eq:specgapdef} and Jensen's inequality,
\begin{equation}
\begin{split}
& \int_{S^{k-1}} \clE_{\beta_k}(f(x_{1:k-1},\cdot),f(x_{1:k-1},\cdot)) \Pi_{\beta_{1:k-1}}(dx_{1:k-1}) \\
& \geq \lambda_{\beta_k} \int_{S^{k-1}} \Var_{\beta_{k}}(f(x_{1:k-1},\cdot)) \Pi_{\beta_{1:k-1}}(dx_{1:k-1}) \\
& = \lambda_{\beta_k} \int_{S^{k-1}} \int_S \left(f(x_{1:k-1},x_k) - E_{\beta_k}(f(x_{1:k-1},\cdot) )\right)^2 \pi_{\beta_k}(dx_k) \Pi_{\beta_{1:k-1}}(dx_{1:k-1}) \\
& \geq \lambda_{\beta_k} \int_S \left( \int_{S^{k-1}} \left(  f(x_{1:k-1},x_k) - E_{\beta_k}(f(x_{1:k-1},\cdot)) \right)\Pi_{\beta_{1:k-1}}(dx_{1:k-1}) \right)^2 \pi_{\beta_k}(dx_k) \\
& = \lambda_{\beta_k}\Var_{\beta_k}(f_1).
\end{split}
\end{equation}
Combining the bounds obtained above with \eqref{eq:recurs}, we conclude that 
\begin{equation} \label{eq:Dfflb}
\begin{split}
\clE_{\beta_{1:k}}(f,f) & \geq A_k \lambda_{\beta_{1:k-1}}(1 - \Var_{\beta_k}(f_1)) + B_k \lambda_{\beta_k}\Var_{\beta_k}(f_1) \\
& \quad + C_k \int_{S^{k}} \left( f(\tau_k x_{1:k}) - f(x_{1:k})\right)^2 g_{\tau_k,\beta_{1:k}}(x_{1:k})\Pi_{\beta_{1:k}}(dx_{1:k}).
\end{split}
\end{equation}

\textit{Step 3. We will next show that if the third term in \eqref{eq:Dfflb} is not too large, then $\Var_{\beta_k}(f_1)$ has an upper bound which is strictly less than 1. More precisely, set  
\begin{equation} \label{eq:akbkdefs}
a_k = \left( \frac{Z(\beta_{k-1})}{Z(\beta_{k})} \right)^{1/2}, \quad\quad b_k = \left( \frac{Z(\beta_{k-1})}{Z(\beta_{k})} + \frac{Z(2\beta_{k} - \beta_{k-1})}{Z(\beta_{k})} - 2 \right)^{1/2}
\end{equation}
and set
\begin{equation} \label{eq:deltabd}
\delta = \int_{S^{k}} \left( f(\tau_k x_{1:k}) - f(x_{1:k})\right)^2 g_{\tau_k,\beta_{1:k}}(x_{1:k})\Pi_{\beta_{1:k}}(dx_{1:k}).
\end{equation}
We will show that 
\[
\Var_{\beta_k}(f_1) \leq U_k(\delta), \quad \text{ where } \quad U_k(\delta) = 1 - \frac{[a_k - b_k - \delta^{1/2}]_+^2}{1 + a_k^2}.
\]
}

By the identity \eqref{eq:varsplit2} and the fact that $\Var_{\beta_{1:k}}(f) = 1$, we have 
\begin{equation} \label{eq:varsplit-ub}
\begin{split}
1 \geq \int_{S} \Var_{\beta_{k-1}}(f_2(\cdot,z))\pi_{\beta_k}(dz)  + \Var_{\beta_k}(f_1).
\end{split}
\end{equation}
Furthermore, since $\tau_k$ just permutes the $k-1$'st and $k$'th coordinates, 
\begin{equation} \label{eq:getam}
g_{\tau_k,\beta_{1:k}}(x_{1:k-2},y,z) = g_k(y,z) := 1 \wedge \frac{\hat{\pi}_{\beta_{k-1}}(z)\hat{\pi}_{\beta_{k}}(y)}{\hat{\pi}_{\beta_{k-1}}(y)\hat{\pi}_{\beta_{k}}(z)},
\end{equation}
and we have
\begin{equation} \label{eq:varrembd1}
\begin{split}
& \int_{S} \Var_{\beta_{k-1}}(f_2(\cdot,z))\pi_{\beta_k}(dz)  \\
& = \int_{S \times S} \left( f_2(y,z) - f_1(z) \right)^2 \pi_{\beta_{k-1}}(dy)\pi_{\beta_k}(dz) \\
& \geq  \int_{S \times S} \left( f_2(y,z) - f_1(z) \right)^2 g_k(y,z)\pi_{\beta_{k-1}}(dy)\pi_{\beta_k}(dz)  \\
& \geq \left( J_{1,k}^{1/2} - J_{2,k}^{1/2} \right)^2,
\end{split}
\end{equation}
where 
\[
\begin{split}
& J_{1,k} = \int_{S \times S} \left( f_2(z,y) - f_1(z) \right)^2 g_k(y,z)\pi_{\beta_{k-1}}(dy)\pi_{\beta_k}(dz), \\
& J_{2,k} = \int_{S \times S} \left( f_2(z,y) - f_2(y,z) \right)^2 g_k(y,z)\pi_{\beta_{k-1}}(dy)\pi_{\beta_k}(dz).
\end{split}
\]
We will lower bound the last line of \eqref{eq:varrembd1} by finding an appropriate upper bound for $J_{2,k}$ and lower bound for $J_{1,k}$. By the definition of $f_2$ and Jensen's inequality, 
\[
\begin{split}
\left( f_2(z,y) - f_2(y,z) \right)^2 \leq \int_{S^{[k-2]}} \left(f(x_{1:k-2},z,y) - f(x_{1:k-2},y,z) \right)^2 \Pi_{\beta_{1:k-2}}(dx_{1:k-2});
\end{split}
\]
hence, in view of \eqref{eq:deltabd},
\begin{equation} \label{eq:j2ub}
J_{2,k} \leq \int_{S^{k}} \left( f(\tau_k x_{1:k}) - f(x_{1:k})\right)^2 g_{\tau_k,\beta_{1:k}}(x_{1:k})\Pi_{\beta_{1:k}}(dx_{1:k}) = \delta.
\end{equation}
Now turning our attention to bounding $J_{1,k}$, we fix a measurable function $G : S \to (0,1]$ such that  
\begin{equation} \label{eq:finite_intG}
\int_{S} |f_1(z)|G(z)\pi_{\beta_{k-1}}(dz) < \infty.
\end{equation}
We will make a specific choice for $G$ shortly. Let
\[
\begin{split}
s(G) & = \inf_{(y,z) \in S \times S} G(z)^{-1}\frac{\hat\pi_{\beta_{k-1}}(y)\hat\pi_{\beta_{k}}(z)g_k(y,z)}{\hat\pi_{\beta_{k-1}}(z)\hat\pi_{\beta_{k}}(y)} \\
& = \inf_{(y,z) \in S \times S} G(z)^{-1}\left(1 \wedge \frac{\hat\pi_{\beta_{k-1}}(y)\hat\pi_{\beta_{k}}(z)}{\hat\pi_{\beta_{k-1}}(z)\hat\pi_{\beta_{k}}(y)}\right) \\
& = \inf_{(y,z) \in S \times S} G(z)^{-1}\left( 1 \wedge e^{-(\beta_k - \beta_{k-1})(V(z) - V(y))} \right).
\end{split}
\]
Observe that
\begin{equation} \label{eq:remainderterm}
\begin{split}
J_{1,k}
& \geq s(G) \int_{S \times S} \left( f_2(z,y) - f_1(z) \right)^2 G(z)\pi_{\beta_{k-1}}(dz)\pi_{\beta_k}(dy) \\
& = s(G) \int_{S} \left( \int_{S} \left( f_2(z,y) - f_1(z) \right)^2 G(z)\pi_{\beta_{k-1}}(dz) \right) \pi_{\beta_k}(dy) \\
& \geq \frac{s(G)}{\pi_{\beta_{k-1}}(G)} \int_{S} \left( \int_{S} (f_2(z,y) - f_1(z))G(z)\pi_{\beta_{k-1}}(dz) \right)^2 \pi_{\beta_k}(dy) \\
& = \frac{s(G)}{\pi_{\beta_{k-1}}(G)}  \int_{S} \bigg( 
f_1(y) - \int_{S} f_2(z,y)(1-G(z))\pi_{\beta_{k-1}}(dz) \\
& \hi\hi\hi + \int_{S} f_1(z)\left[\pi_{\beta_k}(dz) - G(z)\pi_{\beta_{k-1}}(dz)\right]
\bigg)^2 \pi_{\beta_k}(dy).
\end{split}
\end{equation}
Here the second-to-last line follows from Jensen's inequality, and the last line follows by observing that $\int_{S} f_1(z)\pi_{\beta_k}(dz) = E_{\beta_k} f_1 = E_{\beta_{1:k}} f = 0$. By the triangle inequality applied to \eqref{eq:remainderterm}, 
\begin{equation} \label{eq:rterm2}
\begin{split}
& J_{1,k}^{1/2} \geq \left(\frac{s(G)}{\pi_{\beta_{k-1}}(G)}\right)^{1/2} 
\Bigg[\left( \int_{S} \left( f_1(y) + K_k(G) \right)^2 \pi_{\beta_k}(dy) \right)^{1/2} - L_k(G)^{1/2}
\Bigg]_+,
\end{split}
\end{equation}
where 
\[
K_k(G) = \int_{S} f_1(z)\left[\pi_{\beta_k}(dz) - G(z)\pi_{\beta_{k-1}}(dz)\right],
\]
\[
L_k(G) = \int_{S} \left( \int_{S} f_2(z,y)(1-G(z))\pi_{\beta_{k-1}}(dz) \right)^2 \pi_{\beta_{k}}(dy).
\]
(Note that these quantities are finite by \eqref{eq:finite_intG}.) We now choose 
$$
G(z) = \frac{Z(\beta_k)}{Z(\beta_{k-1})}\frac{\hat\pi_{\beta_k}(z)}{\hat\pi_{\beta_{k-1}}(z)} = e^{-(\beta_k - \beta_{k-1})V(z)}.
$$
Because $f_1 \in L^2(\pi_{\beta_k})$, it is easy to check that \eqref{eq:finite_intG} holds. Since $\min_{y \in S} V(y) = 0$, this choice gives us 
\[
s(G) = \inf_{(y,z) \in S \times S} e^{(\beta_k - \beta_{k-1})V(y)} \wedge e^{(\beta_k - \beta_{k-1})V(z)} = 1,
\]
and
\[
\pi_{\beta_{k-1}}(G) = \frac{1}{Z(\beta_{k-1})} \int_{S} e^{-(\beta_k - \beta_{k-1})V(y)} e^{-\beta_{k-1}V(y)}\mu(dy) = \frac{Z(\beta_k)}{Z(\beta_{k-1})}.
\]
Moreover, 
\[
K_k(G) = \int_{S} f_1(y) \left( \hat\pi_{\beta_k}(y) - \frac{Z(\beta_k)}{Z(\beta_{k-1})} \hat\pi_{\beta_k}(y) \right) \mu(dy) = \left( 1 - \frac{Z(\beta_k)}{Z(\beta_{k-1})} \right)E_{\beta_k}(f_1) = 0;
\] 
hence, 
\[
\int_{S} \left( f_1(y) + K_k(G) \right)^2 \pi_{\beta_k}(dy) = \int_{S} f_1(y)^2 \pi_{\beta_k}(dy) = \Var_{\beta_k}(f_1).
\]
By the Minkowski and Cauchy--Schwarz inequalities, 
\[
\begin{split}
L_k(G)^{1/2} & \leq \int_{S} \left( \int_{S} f_2(z,y)^2 \pi_{\beta_k}(dy) \right)^{1/2} |1 - G(z)|\pi_{\beta_{k-1}}(dz) \\
& \leq \pi_{\beta_{k-1}}((1-G)^2)^{1/2} \left( \int_{S \times S} f_2(z,y)^2 \pi_{\beta_{k-1}}(dz)\pi_{\beta_k}(dy) \right)^{1/2} \\
& \leq \pi_{\beta_{k-1}}((1-G)^2)^{1/2} \Var_{\beta_{1:k}}(f)^{1/2} \\
& = \pi_{\beta_{k-1}}((1-G)^2)^{1/2} \\
& = \left(1 - 2\pi_{\beta_{k-1}}(G) + \pi_{\beta_{k-1}}(G^2) \right)^{1/2} \\
& = \left(1 - 2 \frac{Z(\beta_k)}{Z(\beta_{k-1})} + \frac{Z(2\beta_k - \beta_{k-1})}{Z(\beta_{k-1})} \right)^{1/2}.
\end{split}
\]
Applying these equalities and bounds to \eqref{eq:rterm2}, we conclude that 
\begin{equation} \label{eq:j1lb}
\begin{split}
J_{1,k}^{1/2} & \geq \left( \frac{Z(\beta_{k-1})}{Z(\beta_k)} \right)^{1/2} \left[ \Var_{\beta_k}(f_1)^{1/2} - \left(1 - 2 \frac{Z(\beta_k)}{Z(\beta_{k-1})} + \frac{Z(2\beta_k - \beta_{k-1})}{Z(\beta_{k-1})} \right)^{1/2} \right]_+ \\
& = \left[ a_k \Var_{\beta_k}(f_1)^{1/2} - b_k \right]_+,
\end{split}
\end{equation}
where $a_k$ and $b_k$ are defined as in \eqref{eq:akbkdefs}. Hence, in view of \eqref{eq:varrembd1}, \eqref{eq:j2ub}, and \eqref{eq:j1lb}, we obtain 
\begin{equation} \label{eq:varrembd2}
\begin{split}
\left(\int_{S} \Var_{\beta_{k-1}}(f_2(\cdot,z))\pi_{\beta_k}(dz) \right)^{1/2} \geq \left[ a_k \Var_{\beta_k}(f_1)^{1/2} - b_k \right]_+ - \delta^{1/2}.
\end{split}
\end{equation}
Combining \eqref{eq:varsplit-ub} and \eqref{eq:varrembd2}, we obtain 
\begin{equation} \label{eq:varf1inequality}
\left[\left[ a_k \Var_{\beta_k}(f_1)^{1/2} - b_k \right]_+ - \delta^{1/2} \right]_+^2 + \Var_{\beta_k}(f_1) \leq 1.
\end{equation}
To use this inequality to obtain a bound for $\Var_{\beta_k}(f_1)$, we prove the following result.

\begin{claim}{1}
Given $\beta,\gamma \geq 0$ and $\alpha > \beta + \gamma$, suppose $u \geq 0$ satisfies the inequality 
\begin{equation} \label{eq:claimbd}
\left[[\alpha u - \beta]_+ - \gamma \right]_+^2 + u^2 \leq 1.
\end{equation}
Then
\begin{equation} \label{eq:claimconcl}
u^2 \leq 1 - \frac{(\alpha - \beta - \gamma)^2}{1 + \alpha^2}.
\end{equation}
\end{claim}

\textit{Proof of claim.} First note that if $u \leq (\beta + \gamma)/\alpha$, then the bound \eqref{eq:claimconcl} holds, since 
\[
\left( \frac{\beta + \gamma}{\alpha} \right)^2 \leq \frac{\beta + \gamma}{\alpha} = 1 - \frac{\alpha - \beta - \gamma}{\alpha} \leq 1 -  \left(\frac{\alpha - \beta - \gamma}{\alpha}\right)^2 \leq 1 - \frac{(\alpha - \beta - \gamma)^2}{1 + \alpha^2},
\]
here recalling that $\alpha > \beta + \gamma$. On the other hand, if $u > (\beta + \gamma)/\alpha$, then by \eqref{eq:claimbd}, the following inequality holds:
\[
(\alpha u - \beta - \gamma)^2 + u^2 \leq 1.
\]
Then $u$ is bounded between the two roots of the quadratic equation obtained in the equality case. We deduce that
\[
\begin{split}
|u| \leq \frac{\alpha(\beta + \gamma) + \sqrt{(1 + \alpha^2) - (\beta + \gamma)^2}}{1 + \alpha^2}.
\end{split}
\]
Noting the inequality $\sqrt{1 + \alpha^2 - x^2} \leq 1 - \alpha(x - \alpha)$ for $x \in [0,\alpha]$, we obtain 
\[
\begin{split}
u^2 & \leq \left( \frac{\alpha(\beta + \gamma) + \sqrt{(1 + \alpha^2) - (\beta + \gamma)^2}}{1 + \alpha^2} \right)^2 \\
& \leq \frac{ \alpha^2(\beta + \gamma)^2 + 2\alpha(\beta + \gamma)\sqrt{(1 + \alpha^2) - (\beta + \gamma)^2} + (1 + \alpha^2) - (\beta + \gamma)^2 }{ (1 + \alpha^2)^2 } \\
& \leq \frac{ \alpha^2(\beta + \gamma)^2 + 2\alpha(\beta + \gamma)(1 - \alpha(\beta + \gamma - \alpha)) + (1 + \alpha^2) - (\beta + \gamma)^2 }{ (1 + \alpha^2)^2 } \\
& = \frac{-(1+\alpha^2)(\alpha - \beta - \gamma)^2 + (1 + \alpha^2)^2}{(1 + \alpha^2)^2} = 1 - \frac{(\alpha - \beta - \gamma)^2}{1 + \alpha^2}.
\end{split}
\]
The claim is proved.

We deduce from the claim and \eqref{eq:varf1inequality} that 
\begin{equation} \label{eq:varf1bdfin}
\Var_{\beta_{k}}(f_1) \leq 1 - \frac{[a_k - b_k - \delta^{1/2}]_+^2}{1 + a_k^2} = U_k(\delta).
\end{equation}
(We take the positive part in the expression above so that the bound is valid even when $a_k > b_k + \delta^{1/2}$ does not hold. Note that $\Var_{\beta_k}(f_1)$ is guaranteed to be bounded by 1.) This completes Step 3.

\textit{Step 4. We now apply the bound \eqref{eq:varf1bdfin} to the estimate from Step 2 to obtain a lower bound for $\clE_{\beta_{1:k}}(f,f)$. Specializing this lower bound to the continuous- and discrete-time settings and optimizing over $f$ in each case will yield Theorems \ref{thm:sgbd-rec-c} and \ref{thm:sgbd-rec-d}, respectively.} Fix $m > 0$ to be chosen later. In view of \eqref{eq:Dfflb} and \eqref{eq:deltabd},
\begin{equation} \label{eq:Elb-0}
\begin{split}
\clE_{\beta_{1:k}}(f,f) & \geq A_k \lambda_{\beta_{1:k-1}}(1 - \Var_{\beta_k}(f_1)) + B_k \lambda_{\beta_k}\Var_{\beta_k}(f_1) + C_k \delta \\
& \geq A_k \lambda_{\beta_{1:k-1}}^{(m)}(1 - \Var_{\beta_k}(f_1)) + B_k \lambda_{\beta_k}^{(1)}\Var_{\beta_k}(f_1) + C_k \delta.
\end{split}
\end{equation}
For $\delta$ defined by \eqref{eq:deltabd}, we also saw that $\Var_{\beta_k}(f_1) \leq U_k(\delta)$. Hence, minimizing over the range of possible values for $\delta$ and $\Var_{\beta_k}(f_1)$, we obtain  
\begin{equation} \label{eq:EmKlb}
\clE_{\beta_{1:k}}(f,f) \geq \min_{\delta \geq 0} \min_{0 \leq v \leq U_k(\delta)} A_k \lambda_{\beta_{1:k-1}}^{(m)}(1 - v) + B_k \lambda_{\beta_k}^{(1)}v + C_k \delta.
\end{equation}
Now consider two cases:

\textit{Case 1. $A_k \lambda_{\beta_{1:k-1}}^{(m)} < B_k \lambda_{\beta_k}^{(1)}$.} Then the minimum is attained at $v = 0$ and $\delta = 0$, giving us the bound 
\begin{equation} \label{eq:easycase-bd}
\clE_{\beta_{1:k}}(f,f) \geq A_k \lambda_{\beta_{1:k-1}}^{(m)}.
\end{equation}

\textit{Case 2. $A_k \lambda_{\beta_{1:k-1}}^{(m)} \geq B_k \lambda_{\beta_k}^{(1)}$.} Then the inner minimum is attained at $v = U_k(\delta)$, and the right-hand side of 
\eqref{eq:EmKlb} is equal to 
\[
\min_{\delta \geq 0} H(\delta),
\]
where 
\begin{equation} \label{eq:Hdeltadef}
\begin{split}
H(\delta) & = A_k \lambda_{\beta_{1:k-1}}^{(m)}(1 - U_k(\delta)) + B_k \lambda_{\beta_k}^{(1)}U_k(\delta) + C_k \delta \\
& = B_k \lambda_{\beta_k}^{(1)} + \left(A_k \lambda_{\beta_{1:k-1}}^{(m)} - B_k \lambda_{\beta_k}^{(1)} \right) \frac{[a_k - b_k - \delta^{1/2}]_+^2}{1 + a_k^2} + C_k \delta.
\end{split}
\end{equation}
We compute the minimum by proving the following result.

\begin{claim}{2}
Let $P \geq 0$ and $Q, C > 0$. The function $h(x) = P[Q - x]_+^2 + Cx^2$ attains its minimum on the interval $x \geq 0$ at 
\[
x^* = \frac{PQ}{C + P},
\]
with minimum value given by 
\[
h(x^*) = \frac{CPQ^2}{C+P}.
\]
\end{claim}

\textit{Proof of claim.} On the interval $[Q,\infty)$, $h(x) = Cx^2$, and hence $h$ is minimized at $x = Q$ with corresponding minimum value $CQ^2$. On the other hand, on the interval $[0,Q]$, $h(x) = P(Q - x)^2 + Cx^2$, and the function attains its minimum at the unique critical point: 
\[
-2P(Q - x) + 2Cx = 0 \quad \Rightarrow \quad x = \frac{PQ}{C + P}.
\]
The resulting minimum value is 
\[
h(\frac{PQ}{C + P}) = P\left(Q - \frac{PQ}{C + P} \right)^2 + C\left( \frac{PQ}{C + P} \right)^2 = \frac{CPQ^2}{C+P}.
\]
Since this value is less than $C Q^2$, it is the global minimum, and the claim is proved.

Applying the claim to $H$ with $P = (A_k \lambda_{\beta_{1:k-1}}^{(m)} - B_k \lambda_{\beta_k}^{(1)})/(1 + a_k^2)$, $Q = a_k - b_k$, and $C = C_k$, we see that  
\begin{equation} \label{eq:nonlinearbd}
\clE_{\beta_{1:k}}(f,f) \geq H_{\text{min}} = B_k \lambda_{\beta_k}^{(1)} + \frac{C_k(A_k \lambda_{\beta_{1:k-1}}^{(m)} - B_k \lambda_{\beta_k}^{(1)})(a_k - b_k)^2}{C_k(1 + a_k^2) + (A_k \lambda_{\beta_{1:k-1}}^{(m)} - B_k \lambda_{\beta_k}^{(1)})}.
\end{equation}
Note that since the truncated spectral gap $\lambda_{\beta_{1:k-1}}^{(m)}$ lies in $[0,1/m]$,
$$
0 \leq A_k \lambda_{\beta_{1:k-1}}^{(m)} - B_k \lambda_{\beta_k}^{(1)} \leq A_k \lambda_{\beta_{1:k-1}}^{(m)} \leq m^{-1} A_k.
$$
Hence, by concavity, we can lower bound the right-hand side of \eqref{eq:nonlinearbd} by a linear function of $A_k \lambda_{\beta_{1:k-1}}^{(m)} - B_k \lambda_{\beta_k}^{(1)}$, yielding 
\begin{equation} \label{eq:hardcase-bd}
\begin{split}
\clE_{\beta_{1:k}}(f,f) & \geq B_k \lambda_{\beta_k}^{(1)} + \frac{C_k(a_k - b_k)^2}{C_k(1 + a_k^2) + m^{-1}A_k} (A_k \lambda_{\beta_{1:k-1}}^{(m)} - B_k \lambda_{\beta_k}^{(1)}) \\
& = \frac{(a_k - b_k)^2}{(1 + a_k^2) + m^{-1}A_k C_k^{-1}} A_k\lambda_{\beta_{1:k-1}}^{(m)} + \left(1 - \frac{(a_k - b_k)^2}{(1 + a_k^2) + m^{-1}A_k C_k^{-1}} \right) B_k\lambda_{\beta_k}^{(1)}.
\end{split}
\end{equation}
This completes the bound for Case 2.

We now combine the results of Case 1 and Case 2, considering the continuous- and discrete-time settings separately to obtain Theorem \ref{thm:sgbd-rec-c} and Theorem \ref{thm:sgbd-rec-d}, respectively.

\textit{Proof of Theorem \ref{thm:sgbd-rec-c}.} If $T = \half$, we choose $m = 1$. Inspecting the final expression in \eqref{eq:hardcase-bd} and recalling that $A_k = B_k = 1$, and $C_k = a/2$, we see that 
\[
\frac{(a_k - b_k)^2}{(1 + a_k^2) + m^{-1}A_k C_k^{-1}} = \rc(\beta_{k-1},\beta_k).
\]
Hence, combining the two cases, the following bound holds:
\[
\clE_{\beta_{1:k}}(f,f) \geq \lambda_{\beta_{1:k-1}}^{(1)} \wedge \Big\{ \rc(\beta_{k-1},\beta_k)\lambda_{\beta_{1:k-1}}^{(1)} + \left(1 - \rc(\beta_{k-1},\beta_k) \right)\lambda_{\beta_k}^{(1)} \Big\}.
\]
Since the quantities $\rc(\beta_{k-1},\beta_k)$, $\lambda_{\beta_{1:k-1}}^{(1)}$, and $\lambda_{\beta_k}^{(1)}$ all lie in $[0,1]$, the right-hand side lies in $[0,1]$, and therefore we can replace the left-hand side with $1 \wedge \clE_{\beta_{1:k}}(f,f)$. Taking the infimum over the resulting expression over $f$ yields the bound \eqref{eq:sgbd-rec-c}. Note that $\eqref{eq:sgbd-rec-c}$ implies $\lambda_{\beta_{1:k}}^{(1)} \geq \rc(\beta_{k-1},\beta_k)\lambda_{\beta_{1:k-1}}^{(1)}$ for all $k \geq 2$.  Iterating this bound and recalling that $\lambda_{\beta_{1:1}} = \lambda_{\beta_1}$ yields \eqref{eq:sgbd-c}. Theorem \ref{thm:sgbd-rec-c} is proved.

\textit{Proof of Theorem \ref{thm:sgbd-rec-d}.} On the other hand, if $T = \NN_0$, we choose $m = k-1$. Inspecting the final expression in \eqref{eq:hardcase-bd} and recalling that $A_k = \Ad{k}$, $B_k = \Bd{k}$, and $C_k = \Cd{k}$, we see that 
\[
\frac{(a_k - b_k)^2}{(1 + a_k^2) + m^{-1}A_k C_k^{-1}} = \rd{k}(\beta_{k-1},\beta_k).
\]
Hence, combining the two cases yields 
\begin{equation} \label{eq:Ebklb}
\clE_{\beta_{1:k}}(f,f) \geq \Ad{k}\lambda_{\beta_{1:k-1}}^{(k-1)} \wedge \Big\{ \rd{k}(\beta_{k-1},\beta_k)\Ad{k}\lambda_{\beta_{1:k-1}}^{(k-1)} + \left(1 - \rd{k}(\beta_{k-1},\beta_k) \right)\Bd{k}\lambda_{\beta_k}^{(1)} \Big\}.
\end{equation}
Observe that 
\[
\Ad{k}\lambda_{\beta_{1:k-1}}^{(k-1)} \leq \frac{\Ad{k}}{k-1} \leq \frac{1}{k}, \quad \text{ and } \quad \Bd{k}\lambda_{\beta_k}^{(1)} \leq \Bd{k} \leq \frac{1}{k}.
\]
Since $\rd{k}(\beta_{k-1},\beta_k)$ lies in $[0,1]$, it follows that the right-hand expression in \eqref{eq:Ebklb} is bounded above by $k^{-1}$, and we can therefore replace $\clE_{\beta_{1:k}}(f,f)$ with $k^{-1} \wedge \clE_{\beta_{1:k}}(f,f)$. Taking the infimum over $f$ then yields \eqref{eq:itrecurs-d}. This bound implies that $$\lambda_{\beta_{1:k}}^{(k)} \geq \rd{k}(\beta_{k-1},\beta_k)\Ad{k}\lambda_{\beta_{1:k-1}}^{(k-1)}$$ for all $k \geq 2$. Iterating this bound yields 
\[
\lambda_{\beta_{1:k}} \geq \lambda_{\beta_{1:k}}^{(k)} \geq \lambda_{\beta_1}^{(1)} \cdot \left(\prod_{j = 2}^k \Ad{j} \right) \cdot \left(\prod_{j = 2}^k \rd{j}(\beta_{j-1},\beta_j) \right).
\]
Since $\prod_{j = 2}^k \Ad{j} = [2(1+a)(k-1)]^{-1}$, \eqref{eq:sgbd-dit} follows, and Theorem \ref{thm:sgbd-rec-d} is proved.
\end{proof}

\subsection{Proof of Theorems \ref{thm:sgbd-optimized-c} and \ref{thm:sgbd-optimized-d} and Corollaries \ref{cor:Kchoice-c} and \ref{cor:Kchoice-d}}

Recall the quantities $\rc(v,w)$ and $\rd{k}(v,w)$, defined by \eqref{eq:rdef-c} and \eqref{eq:rdef-d}.

\begin{lemma} \label{lem:ratiobds}
Fix $0 \leq b < B \leq \infty$, and let $D_1 = D_1[b,B]$, $D_2 = D_2[b,B]$, and $\widetilde{D} = \widetilde{D}[b,B]$ be defined as in \eqref{eq:D1D2defs} and \eqref{eq:tDdef}, and assume that these three quantities are finite. For all $\beta \in [b,B] \cap \ohalf$ and $R \in [1,B/\beta] \cap \ohalf$, the following bounds hold:
\begin{equation} \label{eq:Zratio_bd1}
\frac{Z(\beta)}{Z(R\beta)} \leq R^{D_1};
\end{equation}
\begin{equation} \label{eq:Zratio_bd2}
\frac{Z(\beta)}{Z(R\beta)} + \frac{Z((2R - 1)\beta)}{Z(R\beta)} - 2 \leq (R - 1)^2 R^{D_1} D_2^2;
\end{equation}
and for all $k \in \{2,3,4,\dots\}$, 
\begin{equation} \label{eq:rlb-c}
\rc(\beta,R\beta) \geq \exp(-\widetilde{D}(R - 1) - \log(2 + 2a^{-1}));
\end{equation}
\begin{equation} \label{eq:rlb-d}
\rd{k}(\beta,R\beta) \geq \exp(-\widetilde{D}(R - 1) - \log(2 + (k-1)^{-1}\Ad{k}\Cd{k}^{-1})).
\end{equation}
%\begin{equation} \label{eq:rlb-dit}\trd{k}(\beta,R\beta) \geq \exp(-\widetilde{D}(R - 1) - \log(2 + \tAd{k}\tCd{k}^{-1})).\end{equation}
Moreover, the bounds \eqref{eq:rlb-c} and \eqref{eq:rlb-d} still hold if we replace $\widetilde{D}$ with $4D_2$. %update261107
\end{lemma}

\begin{proof}
Fix $\beta \in [b,B] \cap \ohalf$, and let
\[
f(R) = -\log \frac{Z(R\beta)}{Z(\beta)}.
\]
To prove \eqref{eq:Zratio_bd1}, observe that
\[
\frac{\partial}{\partial R} Z(R\beta) = \int_{S} \frac{\partial}{\partial R} e^{-R\beta V(x)}\mu(dx) = -\beta \int_{S} V(x) e^{-R\beta V(x)}\mu(dx);
\]
hence, 
\[
f'(R) = -\frac{Z(\beta)}{Z(R\beta)} \frac{\partial Z(R\beta)/\partial R}{Z(\beta)} = R^{-1} \frac{R\beta}{Z(R\beta)} \int_{S} V(x) e^{-R\beta V(x)}\mu(dx) \leq D_1 R^{-1}.
\]
Noting that $f(1) = 0$ and integrating yields the bound
\[
f(R) \leq D_1\log R.
\]
Exponentiating both sides gives us \eqref{eq:Zratio_bd1}.

To prove \eqref{eq:Zratio_bd2}, we compute 
\[
\begin{split}
& Z(\beta) + Z((2R - 1)\beta) - 2Z(R\beta) \\
& = \int_S \left( e^{-\beta V(x)} + e^{-(2R-1)\beta V(x)} - 2e^{-R\beta V(x)} \right)\mu(dx) \\
& = \int_S \left( 1 + e^{-2(R - 1)\beta V(x)} - 2e^{-(R - 1)\beta V(x)} \right) e^{-\beta V(x)}\mu(dx) \\
& = \int_S \left(1 - e^{-(R - 1)\beta V(x)} \right)^2 e^{-\beta V(x)}\mu(dx) \\
& \leq (R - 1)^2 \beta^2 \int_S V(x)^2 e^{-\beta V(x)}\mu(dx).
\end{split}
\]
Hence,
\[
\begin{split}
& \frac{Z(\beta)}{Z(R\beta)} + \frac{Z((2R - 1)\beta)}{Z(R\beta)} - 2 \\
& \leq (R - 1)^2 \beta^2 \frac{1}{Z(R\beta)} \int_S V(x)^2 e^{-\beta V(x)}\mu(dx) \\
& = (R - 1)^2 \frac{Z(\beta)}{Z(R\beta)} \frac{\beta^2}{Z(\beta)} \int_S V(x)^2 e^{-\beta V(x)}\mu(dx) \\
& \leq (R - 1)^2 R^{D_1} D_2^2,
\end{split}
\]
here using \eqref{eq:Zratio_bd1} to obtain the last line. 

The proofs of \eqref{eq:rlb-c} and \eqref{eq:rlb-d} are essentially the same, so we will just focus on the first inequality. We write 
\begin{equation} \label{eq:rj-factored}
\rc(\beta,R\beta) = F(R)^2 G(R),
\end{equation}
where 
\[
F(R) = \left( \frac{Z(\beta)}{Z(R\beta)} \right)^{1/2} - \left( \frac{Z(\beta)}{Z(R\beta)} + \frac{Z((2R - 1)\beta)}{Z(R\beta)} - 2 \right)^{1/2}, 
\]
and 
\[
G(R) = \left( 1 + 2a^{-1}  + \frac{Z(\beta)}{Z(R\beta)} \right)^{-1}.
\]
We estimate each factor separately. First, we may write 
\begin{equation} \label{eq:fractionalFR}
F(R) = \frac{ 2 - \frac{Z((2R - 1)\beta)}{Z(R\beta)} }{ \left( \frac{Z(\beta)}{Z(R\beta)} \right)^{1/2} + \left( \frac{Z(\beta)}{Z(R\beta)} + \frac{Z((2R - 1)\beta)}{Z(R\beta)} - 2 \right)^{1/2} }.
\end{equation}
Since $2R - 1 \geq R$, 
\[
\frac{Z((2R - 1)\beta)}{Z(R\beta)} \leq 1.
\]
On the other hand, the two terms in the denominator in \eqref{eq:fractionalFR} may be estimated using \eqref{eq:Zratio_bd1} and \eqref{eq:Zratio_bd2}. Combining these estimates gives us
\begin{equation} \label{eq:Fest}
\begin{split}
F(R) & \geq \frac{ 2 - 1 }{ R^{D_1/2} + (R - 1) R^{D_1/2} D_2 } = \frac{1 }{ R^{D_1/2}\left(1 + D_2(R - 1) \right)} \geq e^{-\frac{D_1}{2}(R-1)} e^{-D_2(R-1)},
\end{split}
\end{equation}
here using the elementary bound $1 + x \leq e^x$.

To estimate $G(R)$, note that by \eqref{eq:Zratio_bd1}, 
\[
G(R) \geq \frac{1}{2 + 2a^{-1}}e^{-m(R)},
\]
where 
\[
m(R) = \log( 1 + 2a^{-1} + R^{D_1}) - \log(2 + 2a^{-1}).
\]
Furthermore, 
\[
m'(R) = \frac{D_1 R^{D_1 - 1}}{1 + 2a^{-1} + R^{D_1}} \leq D_1 \quad \Rightarrow \quad m(R) \leq D_1(R - 1).
\]
We conclude that 
\begin{equation} \label{eq:Gest}
G(R) \geq \frac{1}{2 + 2a^{-1}} e^{-D_1(R - 1)}.
\end{equation}
Using \eqref{eq:Fest} and \eqref{eq:Gest} to lower bound \eqref{eq:rj-factored} yields \eqref{eq:rlb-c}.

Finally, note that $D_1 \leq D_2$ by Jensen's inequality. Hence, we can replace $\widetilde{D}$ with $4 D_2$ in \eqref{eq:rlb-c} and \eqref{eq:rlb-d}.
\end{proof}

\begin{proof}[Proof of Theorem \ref{thm:sgbd-optimized-c}]
Let $b$, $M$, $D$ be chosen as in the hypothesis.
Consider a sequence of inverse temperatures $\beta_j$, with 
\begin{equation} \label{eq:betarange}
b \vee \frac{D}{M} \leq \beta_1 \leq \beta_2 \leq \cdots \leq \beta_{K-1} \leq \beta_K = \bt.
\end{equation}
In view of \ref{it:compgap} and \ref{it:Dbd}, the bounds \eqref{eq:singlechain-sgbd} and \eqref{eq:rlb-c} apply, and they can be used to lower bound the right-hand side of \eqref{eq:sgbd-c} as follows. Set
\[
R_j = \frac{\beta_j}{\beta_{j-1}}, \quad 2 \leq j \leq K.
\]
Note that the $R_j$'s, together with the condition $\beta_K = \bt$, determine the sequence of $\beta_j$'s. In view of \eqref{eq:inrange}, we may replace $\widetilde{D} = \widetilde{D}[b,\bt]$ with $D$ in $\eqref{eq:rlb-c}$. Substituting the resulting lower bound for $\rc(\beta_{j-1},\beta_j) = \rc(\beta_{j-1},R_j\beta_{j-1})$ 
and the bound \eqref{eq:singlechain-sgbd} into \eqref{eq:sgbd-c}, we obtain 
\begin{equation} \label{eq:gettingtherelb}
\lambda_{\beta_{1:K}} \geq \kappa \exp( -M\beta_1 + D(K-1) - D \sum_{j = 2}^K R_j - (K-1)\log(2 + 2a^{-1})  ).
\end{equation}
% The last sum inside the exponential may be estimated as follows. If $K \geq 3$,
%\[\begin{split}\sum_{j = 2}^K \log(2 + 2a^{-1}) & = \log(2 + 2a^{-1}) + \sum_{j = 3}^K \log( 2 + 2q(a)^{-1}(j-2) ) \\& \leq \log(2 + 2a^{-1}) + (K-2)\log( \sum_{j = 3}^K \left\{ 2 + 2q(a)^{-1}(j-2) \right\} \cdot \frac{1}{K - 2} ) \\& = \log(2 + 2a^{-1}) + (K - 2) \log( 2 + q(a)^{-1}(K - 1)) \\& = \log( \frac{2 + 2a^{-1}}{2 + q(a)^{-1}(K-1)} ) + (K-1)\log( 2 + q(a)^{-1}(K - 1)),\end{split}\]
%here using Jensen's inequality in the second line. On the other hand, if $K = 2$, the bound above still holds trivially. In addition, recalling that $\beta_K = \bt$, we have
Since $\beta_K = \bt$, 
\begin{equation} \label{eq:beta1formula}
\beta_1 = \bt \prod_{j = 2}^K R_j^{-1}.
\end{equation}
Substituting the above into  \eqref{eq:gettingtherelb}, we obtain 
\begin{equation} \label{eq:sgbd-Rjs}
\begin{split}
\lambda_{\beta_{1:K}} & \geq \kappa \exp\left( -M \bt \prod_{j = 2}^K R_j^{-1} - D \sum_{j = 2}^K R_j \right) \exp(-(K-1)\left[ -D + \log( 2 + 2a^{-1} ) \right] ).
\end{split}
\end{equation}
We will now optimize this lower bound over the region $R_j > 0$ for $2 \leq j \leq K$. Upon checking that the resulting sequence of $\beta_j$'s satisfies \eqref{eq:betarange} and \eqref{eq:betaratio} and that the optimized bound is \eqref{eq:sgbd-opt-c}, the result will follow.

Let $F_1 = F_1(R_2,R_3,\dots,R_K)$ denote the first exponential factor in the expression on the right-hand side of \eqref{eq:sgbd-Rjs}. We maximize $F_1$ as follows. Subject to the condition
\[
\prod_{j = 2}^K R_j = P,
\]
for some $P > 0$, $F_1$ is maximized at 
\[
R_j = P^{1/(K-1)}, \quad 2 \leq j \leq K,
\]
with maximum value  
\[
\exp( -M\bt P^{-1} - D(K-1)P^{1/(K-1)}).
\]
The maximum of the quantity above over $P \in \ohalf$ is attained at
\[
P = \left( \frac{M \bt}{D} \right)^{1 - 1/K}.
\]
Hence, the $R_j$'s which maximize $F_1$ are given by 
\begin{equation} \label{eq:optRjs}
R_j = \left( \frac{M \bt}{D} \right)^{1/K}, \quad 2 \leq j \leq K,
\end{equation}
and the maximum value of $F_1$ is
\begin{equation} \label{eq:F1max}
\exp(- KD \left( \frac{M \bt }{D} \right)^{1/K} ).
\end{equation}
Now we check that the $R_j$'s above give rise to $\beta_j$'s such that \eqref{eq:betarange} holds. Since $D < M\bt$ by hypothesis, each $R_j > 1$, and the sequence of $\beta_j$'s is increasing. Since $\beta_K = \bt$ by definition, we only need to check that $\beta_1 \geq (D/M) \vee b$. In view of \eqref{eq:beta1formula} and \eqref{eq:optRjs}, 
\[
\beta_1 = \bt \left( \frac{D}{M\bt} \right)^{1 - 1/K} = \frac{D}{M} \left( \frac{D}{M\bt} \right)^{-1/K} \geq \frac{D}{M} \vee b,
\]
here using \eqref{eq:inrange}. In conclusion, substituting the maximum value \eqref{eq:F1max} into \eqref{eq:sgbd-Rjs}, we obtain
\[
\begin{split}
\lambda_{\beta_{1:K}} & \geq \kappa \exp(- KD \left( \frac{M \bt }{D} \right)^{1/K} ) \exp(-(K-1)\left[ -D + \log( 2 + 2a^{-1} ) \right] ),
\end{split}
\]
as desired.
\end{proof}

\begin{proof}[Proof of Theorem \ref{thm:sgbd-optimized-d}]
We proceed as in the proof of Theorem \ref{thm:sgbd-optimized-c}, with a few modifications. We use \eqref{eq:singlechain-sgbd} and \eqref{eq:rlb-d} to lower bound \eqref{eq:sgbd-dit}. For $\beta_j$'s in the range \eqref{eq:betarange}, and $R_j = \beta_j/\beta_{j-1}$ for $2 \leq j \leq K$, we obtain the following estimate analogous to \eqref{eq:sgbd-Rjs}:
\[
\begin{split}
\lambda_{\beta_{1:K}} & \geq  \frac{1}{2(1 + a)(K-1)} \cdot \kappa \cdot \exp\left( -M \bt \prod_{j = 2}^K R_j^{-1} - D \sum_{j = 2}^K R_j \right) \\
& \hspace{1.9in} \times\exp(-\sum_{j = 2}^K\left[ -D + \log( 2 + (j-1)^{-1}\Ad{j}\Cd{j}^{-1} ) \right] ).
\end{split}
\]
Once again denote the first exponential factor by $F_1$. Denote the second exponential factor by $F_2$. The factor $F_1$ is the same as in the proof of Theorem \ref{thm:sgbd-optimized-c}. 
Observe that 
\[
\begin{split}
(j-1)^{-1}\Ad{j}\Cd{j}^{-1} & = \begin{cases}
a^{-1}, & \text{ if } j = 2, \\
2(1 + a^{-1}) \frac{j - 2}{j-1}, & \text{ if } j \geq 3
\end{cases}
\\ & \leq 2(1 + a^{-1}).
\end{split}
\]
Hence,  
\[
F_2 \geq \exp( -(K-1)\left[- D + \log(4 + 2a^{-1}) \right] ).
\]
Combining this with the optimal value of $F_1$ determined in the proof of Theorem \ref{thm:sgbd-optimized-c}, we conclude that, with the optimized temperature sequence,
\[
\begin{split}
\lambda_{\beta_{1:K}} & \geq  \frac{1}{2(1 + a)(K-1)} \cdot \kappa \cdot \exp(- KD \left( \frac{M \bt }{D} \right)^{1/K} ) \cdot \exp( -(K-1)\left[- D + \log(4 + 2a^{-1}) \right] ).
\end{split}
\]
This simplifies to the desired estimate \eqref{eq:sgbd-opt-dit}.
\end{proof}

\begin{proof}[Proof of Corollary \ref{cor:Kchoice-c} and Corollary \ref{cor:Kchoice-d}]
If we choose $K$ as in \eqref{eq:Kchoice}, then it is easy to see that \eqref{eq:Dbounds} implies \eqref{eq:inrange}, since $\Bt^{1/K} = e^{1/\rho} \leq e^{1/\rho_0}$. The bound \eqref{eq:sgbd-Kchoice-c} follows upon substituting the choice $K = \rho\log \Bt$ into \eqref{eq:sgbd-opt-c} and simplifying. Similar calculations yield \eqref{eq:sgbd-Kchoice-dit} from \eqref{eq:sgbd-opt-dit}.  

\end{proof}

\section{Estimates for the Gaussian mixture model and the mean-field Potts model} \label{sec:exampleproofs}

\subsection{Gaussian mixtures} 
\label{app:Gmix}

Here we prove Propositions \ref{prop:sg-LD-MRW} and \ref{prop:gmix-Dbd}.

\subsubsection{Proof of Proposition \ref{prop:sg-LD-MRW}}
As discussed in \S\ref{ssec:components}, one way to obtain a spectral gap bound of the form \eqref{eq:singlechain-sgbd} is to show that energy may be expressed as a perturbation of a strictly convex function for which the spectral gap is known. Here $\widetilde{H}$ will be viewed as a perturbation of the function
\begin{equation} \label{eq:Utpert}
U_t := \widetilde{H} * q_t, 
\end{equation}
for some sufficiently large $t$, where 
\[
q_t(z) := \frac{1}{(2\pi t)^{d/2}}e^{-\frac{|z|^2}{2t}}, \quad z \in \RR^d, \quad t > 0,
\]
is the usual Gaussian heat kernel. First we establish the following lemma.

\begin{lemma} \label{prop:gmix-pert}
\begin{enumerate}[label = (\roman*)]
\item Let $L$ be defined as in \eqref{eq:Lipconst} and suppose that
\begin{equation} \label{eq:tchoice}
t \geq \frac{8L^2\sigma_2^4}{\pi}.
\end{equation}
Then for all $x \in \RR^d$, 
\begin{equation} \label{eq:Hessbds}
\frac{1}{2} \sigma_2^{-2} I - s^{-2}\widehat{A} \preceq \grad^2 U_t(x) \preceq \frac{3}{2} \sigma_2^{-2} I - s^{-2}\widehat{A}.
\end{equation}

\item For all $t \in \ohalf$, 
\begin{equation} \label{eq:perturbwidth}
\| \widetilde{H} - U_t \|_{\infty} \leq \frac{1}{2}\sigma_2^{-2} d t + L\sqrt{td}.
\end{equation}
\end{enumerate}
\end{lemma}

\begin{proof}
The following argument is based on suggestions from OpenAI's GPT-6 Astra. To prove (i), we fix $t > 0$ and compute upper and lower bounds on the Hessian of $U_t$ as follows. By factoring out $p_2\gamma_2(x)$ from $\varrho(x)$, we may write 
\begin{equation} \label{eq:quad+lip}
\widetilde{H}(x) = R(x) + F(x),
\end{equation}
where 
\[
R(x) = \frac{1}{2\sigma_2^2}|x - \mu_2|^2 - \log p_2 - \frac{1}{2s^2}(x - \hat{\mu})^T \widehat{A}(x - \hat{\mu})
\]
and 
\[
F(x) = -\log( 1 + \frac{p_1}{p_2}\exp( -\frac{1}{2\sigma_1^2}|x - \mu_1|^2 + \frac{1}{2\sigma_2^2}|x - \mu_2|^2 ) ). 
\]
Thus, 
\begin{equation} \label{eq:Hessiansplit}
\grad^2 \widetilde{H}(x) = \grad^2 F(x) + \sigma_2^{-2} I - s^{-2} \widehat{A}.
\end{equation}
Consider the following claim.

\begin{claim}{1}
The function $F$ is $L$-Lipschitz with 
\[
L = \frac{|\mu_1 - \mu_2|}{\sigma_1\sigma_2} + \sqrt{ \left( \frac{1}{\sigma_1^2} - \frac{1}{\sigma_2^2} \right) \left(\frac{1}{e} + 2\left| \log(\frac{p_1}{p_2}) \right| \right) }.
\]
Consequently, for all $x \in \RR^d$ and $t > 0$,
\begin{equation} \label{eq:FHessbd}
- L \sqrt{ \frac{2}{\pi t} }I \preceq \grad^2 (F * q_t)(x) \preceq L \sqrt{ \frac{2}{\pi t} } I.
\end{equation}
\end{claim}

Part (i) follows from the claim, since \eqref{eq:Hessiansplit} and \eqref{eq:FHessbd} together imply
\[
\left( - L \sqrt{ \frac{2}{\pi t} } + \sigma_2^{-2} \right) I - s^{-2} \widehat{A} \preceq \grad^2 U_t(x) \preceq \left( L \sqrt{ \frac{2}{\pi t} } + \sigma_2^{-2} \right) I - s^{-2} \widehat{A}.
\]
Choosing $t$ to satisfy \eqref{eq:tchoice} yields \eqref{eq:Hessbds}. 

\textit{Proof of claim.} Let 
\[
P(x) = \frac{1}{2\sigma_1^2}|x - \mu_1|^2 - \frac{1}{2\sigma_2^2}|x - \mu_2|^2 - \log(p_1/p_2).
\]
We have 
\[
F(x) = -\log(1 + e^{-P(x)}), \quad\quad \grad F(x) = \frac{e^{-P(x)} \grad P(x) }{1 + e^{-P(x)}}.
\]
Now consider two cases.

\textit{Case 1. $\sigma_1 = \sigma_2$.} Then 
\[
P(x) = -\frac{1}{\sigma_1^2}(\mu_1 - \mu_2) \cdot x + \frac{1}{2\sigma_1^2}\left(|\mu_1|^2 - |\mu_2|^2 \right) - \log(p_1/p_2),
\]
and 
\[
|\grad F(x)| \leq \frac{e^{-P(x)} |\grad P(x)| }{1 + e^{-P(x)}} \leq |\grad P(x)|  = \sigma_1^{-2}|\mu_1 - \mu_2|.
\]

\textit{Case 2. $\sigma_1 < \sigma_2$.} Then 
\[
P(x) = \frac{a_0}{2} |x - m|^2 - \frac{b}{2} - \log(p_1/p_2),
\]
where 
\[
a_0 = \sigma_1^{-2} - \sigma_2^{-2}, \quad m = \frac{\sigma_1^{-2}\mu_1 - \sigma_2^{-2}\mu_2}{\sigma_1^{-2} - \sigma_2^{-2}}, \quad b = \frac{|\mu_1 - \mu_2|^2}{\sigma_2^2 - \sigma_1^2}.
\]
Observe that 
\[
|\grad P(x)|^2 = a_0^2|x - m|^2 = 2a_0 \left[ P(x) + \frac{b}{2}  + \log(p_1/p_2) \right].
\]
Hence, 
\[
|\grad F(x)|^2 \leq 2a_0 P(x) \left( \frac{e^{-P(x)}}{1 + e^{-P(x)}} \right)^2 + 2a_0(\frac{b}{2}  + |\log(p_1/p_2)|)\left( \frac{e^{-P(x)}}{1 + e^{-P(x)}} \right)^2.
\]
In view of the bounds 
\[
\left(\frac{e^{-P(x)}}{1 + e^{-P(x)}}\right)^2 \leq 1, \quad\quad P(x) \left( \frac{e^{-P(x)}}{1 + e^{-P(x)}} \right)^2 \leq 0 \vee P(x)e^{-2P(x)} \leq \frac{1}{2e},
\]
we obtain
\[
\begin{split}
|\grad F(x)|^2 & \leq a_0e^{-1} + a_0(b  + 2|\log(p_1/p_2)|) \\
& = a_0 b + a_0\left(e^{-1} + 2|\log(p_1/p_2)|\right) \\
& = \sigma_1^{-2}\sigma_2^{-2}|\mu_1 - \mu_2|^2 + (\sigma_1^{-2} - \sigma_2^{-2})\left(\frac{1}{e} + 2|\log(p_1/p_2)|\right). 
\end{split}
\]
Therefore,
\[
|\grad F(x)| \leq \frac{|\mu_1 - \mu_2|}{\sigma_1\sigma_2} + \sqrt{ \left( \frac{1}{\sigma_1^2} - \frac{1}{\sigma_2^2} \right) \left(\frac{1}{e} + 2\left| \log(\frac{p_1}{p_2}) \right| \right) }.
\]
The first part of the claim follows from the two cases.

To prove the second part of the claim, set $F_t = F * q_t$. For any $\xi \in \RR^d$ with $|\xi| = 1$, let $D_\xi = \xi \cdot \grad$ denote the directional derivative in the direction $\xi$, and note that $\xi \cdot \grad^2 F_t(x) \xi = D_\xi^2 F_t(x)$. By differentiating the convolution twice, first applying the directional derivative to $F$ and second to $q_t$, we have 
\[
D_\xi^2 F_t(x) = \int_{\RR^d} D_\xi F(y) (D_\xi q_t)(x - y) dy = \int_{\RR^d} D_\xi F(y) \left(-\frac{\xi \cdot (x - y)}{t}\right) q_t(x - y)dy.
\]
Using the Lipschitz property established in the first part of the claim, we obtain 
\[
|D_\xi^2 F_t(x)| \leq \frac{L}{t} \int_{\RR^d} | \xi \cdot (x - y) |q_t(x - y)dy. 
\]
The integral above is equal to $\EE|\xi \cdot Y|$, where $Y \sim \mathcal{N}(0, t I)$. Since $\xi$ is a unit vector, $\xi \cdot Y$ is a centered one-dimensional Gaussian with variance $t$. Thus $\EE|\xi \cdot Y| = \sqrt{2t/\pi}$. Hence, 
\[
|D_\xi^2 F_t(x)| \leq L \sqrt{ \frac{2}{\pi t} }.
\]
This proves the second part of the claim and statement (i) of the lemma.

(ii) To prove the second statement, recalling \eqref{eq:quad+lip}, we have for $t > 0$, 
\begin{equation} \label{eq:infinitysplit}
\| \widetilde{H} - U_t \|_\infty \leq \| R - R * q_t \|_\infty + \| F - F * q_t \|_\infty. 
\end{equation}
We now bound each term on the right-hand side. For each $x \in \RR^d$, 
\begin{equation} \label{eq:MmMt}
R(x) - R * q_t(x) = \int_{\RR^d} \left( R(x) - R(y) \right) q_t(x - y)dy.
\end{equation}
By Taylor approximation, noting that $\grad^2 R(x) = \sigma_2^{-2}I - s^{-2}\widehat{A} \preceq \sigma_2^{-2}I$,
\begin{equation} \label{eq:taylorM}
R(x) - R(y) = \grad R(x) \cdot (x - y) + R(x,y),
\end{equation}
where, recalling that $s > \sigma_2$,
\[
|R(x,y)| \leq \frac{1}{2}\sigma_2^{-2}|x - y|^2.
\]
Plugging \eqref{eq:taylorM} into \eqref{eq:MmMt} and observing that the linear term vanishes, we obtain 
\begin{equation} \label{eq:Fbd}
\begin{split}
\left| R(x) - R * q_t(x) \right| & \leq \int_{\RR^d} \left| R(x,y) \right| q_t(x - y)dy \\ 
& \leq \frac{1}{2}\sigma_2^{-2} \int_{\RR^d} |x -y|^2 q_t(x - y)dy = \frac{1}{2}\sigma_2^{-2} d t.
\end{split}
\end{equation}
Next, recalling the Lipschitz property of $F$ established in the claim from the proof of (i), we have 
\begin{equation} \label{eq:Mbd}
\begin{split}
\left| F(x) - F * q_t(x) \right| & \leq \int_{\RR^d} \left| F(x) - F(y) \right| q_t(x - y)dy \\
& \leq L \int_{\RR^d} \left| x - y \right| q_t(x - y)dy \leq L\sqrt{td},
\end{split}
\end{equation}
where the last bound follows by Cauchy--Schwartz and the identity $\int_{\RR^d} |x|^2 q_t(x)dx = t d$. Applying the uniform bounds \eqref{eq:Mbd} and \eqref{eq:Fbd} to the two terms on the right-hand side of \eqref{eq:infinitysplit} yields \eqref{eq:perturbwidth}, as desired.
\end{proof}

We now prove the proposition.

\begin{proof}[Proof of Proposition \ref{prop:sg-LD-MRW}]
First consider the Langevin case. We apply the method of \S\ref{sssec:langevin} to obtain a spectral gap bound, recalling that in this setting $V$ is replaced with $\widetilde{H}_\beta$. With $L$ defined as in \eqref{eq:Lipconst} and $t = 8L^2\sigma_2^4/\pi$, by Lemma \ref{prop:gmix-pert}, for each $\beta \in (0,1]$, we may write $\widetilde{H} = U_t + h$ and $\widetilde{H}_\beta = W_\beta + h$, where $U_t$ is defined as in \eqref{eq:Utpert}, 
\[
W_\beta(x) = U_t(x) + \frac{\beta^{-1}}{2s^2}(x - \hat{\mu})^T \widehat{A}(x - \hat{\mu}),
\]
and by the bound \eqref{eq:perturbwidth}, we obtain 
\begin{equation} \label{eq:pertbd}
\| h \|_\infty \leq \frac{1}{2}\sigma_2^{-2}dt + L\sqrt{dt} = \frac{4 d L^2 \sigma_2^2}{\pi} + \frac{\sqrt{8d}L^2 \sigma_2^2}{\sqrt{\pi}} = \left( \frac{4d}{\pi} + \frac{2\sqrt{2d}}{\sqrt{\pi}} \right) L^2 \sigma_2^2.
\end{equation}
In view of the Hessian bounds \eqref{eq:Hessbds}, recalling that $\beta \in (0,1]$, we have
\begin{equation} \label{eq:convexity-lb}
\grad^2 W_\beta(x) \succeq \frac{1}{2} \sigma_2^{-2}I + (\beta^{-1} - 1)s^{-2}\widehat{A} \succeq \frac{1}{2} \sigma_2^{-2}I.
\end{equation}
Note that $\sup_{x,y \in \RR^d} |h(x) - h(y)| \leq 2\| h \|_\infty$.
Hence, the first bound in \eqref{eq:sg-LD-MRW} follows from \eqref{eq:poinc-const} with 
$$
M = 8\left( \frac{4d}{\pi} + \frac{2\sqrt{2d}}{\sqrt{\pi}} \right) L^2 \sigma_2^2 = \MLD \quad \text{ and } \quad \kappa = \frac{1}{2}\sigma_2^{-2} = \kapLD.
$$

Next consider the case of the Metropolis random walk. Recall the spectral gap bound for MRW in a convex potential, proved in \cite{ALPW2024} and described in \S\ref{sssec:mrw}. Let $t$, $h$ and $W_\beta$ be as above in the Langevin case. In addition to \eqref{eq:convexity-lb}, the bounds \eqref{eq:Hessbds} give us
\begin{equation} \label{eq:convexity-ub}
\grad^2 W_\beta(x) \preceq \frac{3}{2} \sigma_2^{-2}I + (\beta^{-1} - 1)s^{-2}\widehat{A} \preceq \left(\frac{1}{2} + \beta^{-1} \right)\sigma_2^{-2} I,
\end{equation}
here recalling that $s \geq \sigma_2$ and noting that $\widehat{A} \preceq I$. Hence, choosing 
\[
m = \frac{1}{2}\sigma_2^{-2}, \quad\quad \Lambda = \left(\frac{1}{2} + \beta^{-1} \right)\sigma_2^{-2},
\]
and letting the variance of the proposal kernel of MRW be given by \eqref{eq:proposalvar}, we see that the spectral gap for the process in the convex potential $W_\beta$ is bounded below by the right-hand side of \eqref{eq:MRWnice}, yielding 
\[
\lambda_{\beta, W_\beta} \geq C \varsigma^2\exp(-2\varsigma^2)\frac{m}{\Lambda} \frac{1}{d} = C \varsigma^2\exp(-2\varsigma^2) \left(1 + 2\beta^{-1} \right)^{-1} \frac{1}{d} = \kapMRW(\beta).
\]
In view of the perturbation bound \eqref{eq:pertbd}, the second bound in \eqref{eq:sg-LD-MRW} follows from Proposition \ref{prop:MHpertspec}, with $\kappa = \kapMRW(\beta)$ as above and 
$$
M = 10\left( \frac{4d}{\pi} + \frac{2\sqrt{2d}}{\sqrt{\pi}} \right) L^2 \sigma_2^2 = \MMRW,
$$
as desired.
\end{proof}

\subsubsection{Proof of Proposition \ref{prop:gmix-Dbd}}

\begin{proof}
In view of Remark \ref{rem:tDD2}, $\widetilde{D}[0,1] \leq 4 D_2[0,1]$, so we will focus on bounding $D_2[0,1]$. It suffices to find a bound for $\clD_2(\beta)$ that is uniform over $\beta \in (0,1]$. Fixing $\beta \in (0,1]$, we may write 
\begin{equation} \label{eq:Deltak-expr}
\begin{split}
\clD_2(\beta) & = \left(\frac{ \int_{\RR^d} \beta^2 V(x)^2 h_\beta(x) dx }{ \int_{\RR^d} h_\beta(x) dx } \right)^{1/2},
\end{split}
\end{equation}
where 
\[
h_\beta(x) = \exp( -\beta \widetilde{H}(x) - \frac{1}{2s^2}(x - \hat{\mu})^T \widehat{A}(x - \hat{\mu}) ), \quad x \in \RR^d.
\]
The desired uniform bound is obtained in several steps.

\textit{Step 1. For $i \in \{1,2\}$, let 
\begin{equation} \label{eq:Msig-def}
M_{\sigma_i,s} = \left( \frac{1}{\sigma_i^2} - \frac{1}{s^2} \right)I + \frac{(\mu_2 - \mu_1)(\mu_2 - \mu_1)^T}{s^2 |\mu_2 - \mu_1|^2}.
\end{equation}
We will show that  
\begin{equation} \label{eq:Vbd}
V(x) \leq -\log p_i + \frac{1}{2}(x - \mu_i)^T M_{\sigma_i,s} (x - \mu_i),
\end{equation}
for all $i \in \{1,2\}$ and $x \in \RR^d$.}

Indeed, since $-\log$ is decreasing, for each $x \in \RR^d$ and $i \in \{1,2\}$, 
\[
-\log\varrho(x) 
\leq -\log( p_i\gamma_i(x) ) = - \log p_i + \frac{1}{2\sigma_i^2}|x - \mu_i|^2.
\]
Therefore, 
\begin{equation} \label{eq:tH-ub}
\begin{split}
\widetilde{H}(x) & \leq -\log p_i + \frac{1}{2\sigma_i^2}|x - \mu_i|^2 - \frac{1}{2s^2}(x - \hat{\mu})^T \widehat{A} (x - \hat{\mu}) \\
& = -\log p_i + \frac{1}{2\sigma_i^2}|x - \mu_i|^2 - \frac{1}{2s^2}(x - \mu_i)^T \widehat{A} (x - \mu_i) \\
& = -\log p_i + \frac{1}{2}(x - \mu_i)^T M_{\sigma_i,s} (x - \mu_i),
\end{split}
\end{equation}
with $M_{\sigma_i,s}$ as in \eqref{eq:Msig-def}. Here the second line of \eqref{eq:tH-ub} follows from the fact that $\mu_2 - \mu_1$ lies in the null space of $\widehat{A}$, so we can replace $\hat{\mu}$ with $\mu_i$. In addition, since $p_1 + p_2 = 1$, we have  
\[
-\log \varrho(x) \geq -\log(\max_{i \in \{1,2\} } \gamma_i(x) ) = \min_{i \in \{1,2\} } \frac{1}{2\sigma_i^2}|x - \mu_i|^2.
\]
Hence, by similar calculations to \eqref{eq:tH-ub}, 
\begin{equation} \label{eq:tH-lb}
\widetilde{H}(x) \geq \min_{i \in \{1,2\} } \frac{1}{2}(x - \mu_i)^T M_{\sigma_i,s} (x - \mu_i) \geq 0.
\end{equation}
The bound \eqref{eq:Vbd} is immediate from the upper bound \eqref{eq:tH-ub} and the lower bound \eqref{eq:tH-lb}.

\textit{Step 2. For each $i \in \{1,2\}$, let 
\begin{equation} \label{eq:Gsig-def}
G_{\sigma_i,s}(\beta) = \left( \frac{\beta}{\sigma_i^2} + \frac{1 - \beta}{s^2} \right) I - (1 - \beta) \frac{ (\mu_2 - \mu_1)(\mu_2 - \mu_1)^T }{ s^2|\mu_2 - \mu_1|^2 }.
\end{equation}
We will show that for all $x \in \RR^d$, 
\begin{equation} \label{eq:expfac-lb}
h_\beta(x) \geq 2^{\beta - 1} \sum_{i = 1}^2 p_i^\beta \exp( -\frac{1}{2}(x - \mu_i)^T G_{\sigma_i,s}(\beta)(x - \mu_i) ),
\end{equation}
and 
\begin{equation} \label{eq:expfac-ub}
h_\beta(x) \leq \sum_{i = 1}^2 p_i^\beta \exp( -\frac{1}{2}(x - \mu_i)^T G_{\sigma_i,s}(\beta)(x - \mu_i) ).
\end{equation}
}

Indeed, by definition of $h_\beta$ and $\widetilde{H}$,
\begin{equation} \label{eq:hb-alt}
h_\beta(x) = \varrho(x)^\beta \exp( -\frac{1 - \beta}{2s^2}(x - \hat{\mu})^T \widehat{A}(x - \hat{\mu}) ) = \varrho(x)^\beta \exp( -\frac{1 - \beta}{2s^2}(x - \mu_i)^T \widehat{A}(x - \mu_i) ),
\end{equation}
for each $i \in \{1,2\}$, where the second equality follows again from the fact that $\mu_2 - \mu_1$ lies in the null space of $\widehat{A}$. Furthermore, by Jensen's inequality, recalling that $\beta \leq 1$, 
\begin{equation} \label{eq:rhob-lb}
\varrho(x)^\beta \geq 2^{\beta - 1}\left( p_1^\beta \gamma_1(x)^\beta + p_2^\beta \gamma_2(x)^\beta \right),
\end{equation}
and by monotonicity of $\ell^{1/\beta}$-norms, 
\begin{equation} \label{eq:rhob-ub}
\varrho(x)^\beta \leq p_1^\beta \gamma_1(x)^\beta + p_2^\beta \gamma_2(x)^\beta.
\end{equation}
The bounds \eqref{eq:expfac-lb} and \eqref{eq:expfac-ub} follow upon substituting \eqref{eq:rhob-lb} and \eqref{eq:rhob-ub}, respectively, into \eqref{eq:hb-alt}.

\textit{Step 3. We now combine the bound \eqref{eq:Vbd} from Step 1 and the bounds \eqref{eq:expfac-lb} and \eqref{eq:expfac-ub} from Step 2 to obtain an upper bound for the quantity $\clD_2(\beta)$.} Substituting the bound \eqref{eq:Vbd} with $i = 2$ into \eqref{eq:Deltak-expr} and using the triangle inequality, we have 
\begin{equation} \label{eq:Deltak-ub1}
\clD_2(\beta) \leq -\beta \log p_2 + \frac{\beta}{2} \left(  \frac{ \int_{\RR^d} [ (x - \mu_2)^T M_{\sigma_2,s} (x - \mu_2) ]^2 h_\beta(x)dx }{ \int_{\RR^d} h_\beta(x)dx } \right)^{1/2}.
\end{equation}
We next estimate the numerator and the denominator in the fraction on the right-hand side. In view of the bound \eqref{eq:expfac-ub},
\begin{equation} \label{eq:Nkbd}
\begin{split}
N(\beta) & := \int_{\RR^d} [ (x - \mu_2)^T M_{\sigma_2,s} (x - \mu_2) ]^2 h_\beta(x)dx \\
& \leq \sum_{i = 1}^2 p_i^\beta \int_{\RR^d} [ (x - \mu_2)^T M_{\sigma_2,s} (x - \mu_2) ]^2\exp( -\frac{1}{2}(x - \mu_i)^T G_{\sigma_i,s}(\beta)(x - \mu_i) )dx.
\end{split}
\end{equation}
By the triangle inequality, 
\[
\left[ (x - \mu_2)^T M_{\sigma_2,s} (x - \mu_2) \right]^{1/2} \leq \left[ (x - \mu_1)^T M_{\sigma_2,s} (x - \mu_1) \right]^{1/2} + \left[ (\mu_1 - \mu_2)^T M_{\sigma_2,s} (\mu_1 - \mu_2) \right]^{1/2}.
\]
Recall the convexity bound $(a + b)^{4} \leq 8( a^{4} + b^{4} )$ for any $a, b > 0$. We have 
\[
\begin{split}
& \left[ (x - \mu_2)^T M_{\sigma_2,s} (x - \mu_2) \right]^2 \\
& \quad \leq 8 \left( \left[ (\mu_1 - \mu_2)^T M_{\sigma_2,s} (\mu_1 - \mu_2) \right]^{2} + \left[ (x - \mu_1)^T M_{\sigma_2,s} (x - \mu_1) \right]^{2} \right) \\
& \quad = 8 \cdot \frac{|\mu_2 - \mu_1|^{4}}{\sigma_2^{4}} + 8 \cdot \left[ (x - \mu_1)^T M_{\sigma_2,s} (x - \mu_1) \right]^{2}.
\end{split}
\]
Applying this bound to the first term of the sum in \eqref{eq:Nkbd} yields
\begin{equation} \label{eq:Nkbd2}
\begin{split}
& N(\beta) \leq p_1^\beta \cdot 8 \cdot \frac{|\mu_2 - \mu_1|^{4}}{\sigma_2^{4}} \int_{\RR^d} \exp( -\frac{1}{2}(x - \mu_1)^T G_{\sigma_1,s}(\beta)(x - \mu_1) )dx \\
& \quad + p_1^{\beta} \cdot 8 \cdot \int_{\RR^d} [ (x - \mu_1)^T M_{\sigma_2,s} (x - \mu_1) ]^2\exp( -\frac{1}{2}(x - \mu_1)^T G_{\sigma_1,s}(\beta)(x - \mu_1) )dx \\
& \quad + p_2^\beta \cdot \int_{\RR^d} [ (x - \mu_2)^T M_{\sigma_2,s} (x - \mu_2) ]^2\exp( -\frac{1}{2}(x - \mu_2)^T G_{\sigma_2,s}(\beta)(x - \mu_2) )dx.
\end{split}
\end{equation}
We now estimate each of the integrals appearing above. Computing the Gaussian integral gives 
\begin{equation} \label{eq:intterm1}
\int_{\RR^d} \exp( -\frac{1}{2}(x - \mu_1)^T G_{\sigma_1,s}(\beta)(x - \mu_1) )dx = \det(2\pi G_{\sigma_1,s}(\beta)^{-1})^{1/2}.
\end{equation}
Moreover, for each $i \in  \{1,2\}$, we may write 
\begin{equation} \label{eq:Nk-term}
\begin{split}
& \int_{\RR^d} \left[ (x - \mu_i)^T M_{\sigma_2,s} (x - \mu_i) \right]^2 e^{ -\frac{1}{2}(x - \mu_i)^T G_{\sigma_i,s}(\beta)(x - \mu_i) } dx \\
& \hspace{0.5in} = \det( 2\pi G_{\sigma_i,s}(\beta)^{-1} )^{1/2} \cdot \EE\left[ (Y^T M_{\sigma_2, s} Y)^2 \right],
\end{split}
\end{equation}
where $Y \sim \mathcal{N}(0, G_{\sigma_i,s}(\beta)^{-1})$. By classic identities for Gaussian moments (see \cite[Lemma 2.3]{Magnus1978gmoments} and \cite[p. 69]{KendallStuart1958ATS}), 
\begin{equation} \label{eq:mom2}
\EE\left[ (Y^T M_{\sigma_2, s} Y)^2 \right] = (\text{tr}( M_{\sigma_2, s} G_{\sigma_i, s}(\beta)^{-1} ))^2 + 2 \text{tr}( (M_{\sigma_2, s} G_{\sigma_i, s}(\beta)^{-1})^2 ).
\end{equation}
To compute the traces, by rotating coordinates we may assume without loss of generality that $(\mu_2 - \mu_1)/|\mu_2 - \mu_1|$ coincides with the first standard basis vector. Then 
\[
M_{\sigma_2, s} = \text{diag}\left( \frac{1}{\sigma_2^2}, \frac{1}{\sigma_2^2} - \frac{1}{s^2}, \cdots, \frac{1}{\sigma_2^2} - \frac{1}{s^2} \right),
\]
and 
\[
G_{\sigma_i, s}(\beta) = \text{diag}\left( \frac{\beta}{\sigma_i^2}, \frac{\beta}{\sigma_i^2} + \frac{1 - \beta}{s^2}, \cdots, \frac{\beta}{\sigma_i^2} + \frac{1 - \beta}{s^2} \right),
\]
from which we obtain 
\[
\text{tr}\left( M_{\sigma_2, s} G_{\sigma_i, s}(\beta)^{-1} \right) = \frac{\sigma_i^2}{\sigma_2^2}\,\beta^{-1} + (d-1)\left( \frac{1}{\sigma_2^2} - \frac{1}{s^2} \right)\left( \frac{\beta}{\sigma_i^2} + \frac{1-\beta}{s^2} \right)^{-1},
\]
\[
\text{tr}\left( (M_{\sigma_2, s} G_{\sigma_i, s}(\beta)^{-1})^2 \right) = \frac{\sigma_i^4}{\sigma_2^4}\,\beta^{-2} + (d-1)\left( \frac{1}{\sigma_2^2} - \frac{1}{s^2} \right)^2 \left( \frac{\beta}{\sigma_i^2} + \frac{1-\beta}{s^2} \right)^{-2}.
\]
These trace identities applied to \eqref{eq:mom2} yield
\[
\EE\left[ (Y^T M_{\sigma_2, s} Y)^2 \right] \leq \frac{4\sigma_i^4}{\sigma_2^4}\,\beta^{-2} + 2d(d-1)\left( \frac{1}{\sigma_2^2} - \frac{1}{s^2} \right)^2 \left( \frac{\beta}{\sigma_i^2} + \frac{1-\beta}{s^2} \right)^{-2}.
\]
Substituting the expressions \eqref{eq:intterm1} and \eqref{eq:Nk-term} into \eqref{eq:Nkbd2} and using the bounds above, we obtain
\begin{equation} \label{eq:Nkub2}
\begin{split}
N(\beta) & \leq p_1^\beta \cdot 8 \cdot \frac{|\mu_2 - \mu_1|^{4}}{\sigma_2^{4}} \det(2\pi G_{\sigma_1,s}(\beta)^{-1})^{1/2} \\
& \quad + p_1^{\beta} \cdot 8 \cdot \det( 2\pi G_{\sigma_1,s}(\beta)^{-1} )^{1/2} \cdot W_1(\beta) \\
& \quad + p_2^\beta \cdot \det( 2\pi G_{\sigma_2,s}(\beta)^{-1} )^{1/2} \cdot W_2(\beta),
\end{split}
\end{equation}
where 
\[
W_i(\beta) = 
\frac{4\sigma_i^4}{\sigma_2^4}\,\beta^{-2} + 2d(d-1)\left( \frac{1}{\sigma_2^2} - \frac{1}{s^2} \right)^2 \left( \frac{\beta}{\sigma_i^2} + \frac{1-\beta}{s^2} \right)^{-2}. 
\]
On the other hand, we obtain from \eqref{eq:expfac-lb} the following lower bound for the denominator in \eqref{eq:Deltak-ub1}:
\begin{equation} \label{eq:deltakb-lb}
\begin{split}
\delta(\beta) := \int_{\RR^d} h_\beta(x)dx & \geq 2^{\beta - 1} \sum_{i = 1}^2 p_i^\beta \int_{\RR^d} \exp( -\frac{1}{2}(x - \mu_i)^T G_{\sigma_i,s}(\beta)(x - \mu_i) )dx \\
& = 2^{\beta - 1} \sum_{i = 1}^2 p_i^\beta \det(2\pi G_{\sigma_i,s}(\beta)^{-1})^{1/2}.
\end{split}
\end{equation}
Letting $\omega_i = p_i^\beta \det(2\pi G_{\sigma_i,s}(\beta)^{-1})^{1/2}$, for $i \in \{1,2\}$, and applying the bounds \eqref{eq:Nkub2} and \eqref{eq:deltakb-lb} to \eqref{eq:Deltak-ub1}, we conclude that 
\begin{equation} \label{eq:Deltak-ub2}
\begin{split}
\clD_2(\beta) & \leq -\beta \log p_2 + \frac{\beta}{2} \left( \frac{ 8 \left[|\mu_2 - \mu_1|^{4} \sigma_2^{-4} + W_1(\beta) \right] \omega_1 + W_2(\beta)\omega_2 }{ 2^{\beta - 1}(\omega_1 + \omega_2) } \right)^{1/2} \\
& \leq -\beta \log p_2 + \frac{\beta}{2} \cdot 2^{(1-\beta)/2} \max\Big\{ 8\left[|\mu_2 - \mu_1|^{4} \sigma_2^{-4} + W_1(\beta) \right], W_2(\beta) \Big\}^{1/2} \\
& \leq -\beta \log p_2 + \frac{\beta}{2} \cdot 2^{(1-\beta)/2} \cdot 8^{1/2}\left[|\mu_2 - \mu_1|^{4} \sigma_2^{-4} + W_2(\beta) \right]^{1/2} \\
& \leq -\beta \log p_2 + 2^{ 1 - \beta/2 } \beta \left[ |\mu_2 - \mu_1|^{2} \sigma_2^{-2} + W_2(\beta)^{1/2} \right],
\end{split}
\end{equation}
here observing that $W_1(\beta) \leq W_2(\beta)$. Next, we observe that since $\beta \in (0,1]$, 
\[
\beta^2 W_2(\beta) = 4 + 2d(d-1)\left( \frac{1}{\sigma_2^2} - \frac{1}{s^2} \right)^2\left( \frac{1}{\sigma_2^2} + \frac{\beta^{-1} - 1}{s^2} \right)^{-2} \leq  4 + 2d(d-1)\left( 1 - \frac{\sigma_2^2}{s^2} \right)^2.
\]
Thus if we choose 
\[
s^2 = \left(1 - \frac{\alpha}{d} \right)^{-1}\sigma_2^2
\]
for some $\alpha > 0$, then 
\[
\beta W_2(\beta)^{1/2} \leq (4 + 2\alpha^2)^{1/2} \leq 2 + \sqrt{2} \alpha.
\]
Using these bounds and also $0 < \beta \leq 1$ in \eqref{eq:Deltak-ub2}, we conclude that 
\[
\clD_2(\beta) \leq -\log p_2 + 2|\mu_2 - \mu_1|^2\sigma_2^{-2} + 4 + 2\sqrt{2}\alpha.
\]
Since the bound is uniform, the right-hand side is an upper bound for $D_2[0,1]$. The result then follows from the aforementioned inequality $\widetilde{D}[0,1] \leq 4 D_2[0,1]$.
\end{proof}

\subsection{The mean-field Potts model}
\label{app:Potts}

Here we prove Propositions \ref{prop:sgGlaub} and \ref{prop:Potts-tDbd}.

\subsubsection{Proof of Proposition \ref{prop:sgGlaub}}

\begin{proof}
The following argument is based on suggestions from OpenAI's GPT-6 Astra. The argument proceeds by comparing the Dirichlet form associated with $P_\beta$ to that of heat-bath Glauber dynamics for sampling from a certain probability distribution $\mu^*$ (closely related to the measure $\tilde{\mu}$ via the Stirlings approximation \eqref{eq:logmult}). The motivation for considering the heat-bath chain for $\mu^*$ rather than the heat-bath chain for $\tilde{\mu}$  is that the formula for the transition kernel simplifies considerably in the former case. The coupling argument used to bound the spectral gap of the heat-bath Glauber dynamics is inspired by the coupling given in the mixing analysis of the noisy voter model in \cite{Ramadas2014noisyvoter}.

Define the measure $\mu^*$ on $S$ as follows. 
\[
\mu^*(x) = \frac{1}{|T_q(n)|}\binom{n}{\mathbf{N}(x)}^{-1}.
\]
We let $Q^*$ denote the Markov transition kernel for the heat-bath Glauber dynamics on $S$ for sampling from $\mu^*$. In other words, $Q^*$ defines the chain that on each step selects a site $i \in \{1,\dots,n\}$ uniformly at random and resamples the color according to $\mu^*$, conditional on the colors of the other sites $j \neq i$. Note that this chain is reversible with respect to $\mu^*$.

Suppose the current state of the chain is $x = (x_1,\dots,x_n) \in S$, and condition on the event that the site to resample is $i$. Let $p_x^i(\ell)$, $\ell \in \{1,\dots,q\}$, denote the distribution of the subsequent color of site $i$. We derive a formula for $p_x^i$ as follows. Let $N_\ell^i(x)$ denote the number of sites of color $\ell$, excluding site $i$, and let $\mathbf{N}^i(x) = (N_1^i(x),\dots,N_q^i(x))$. Also let $\mathbf{1}_\ell \in \{0,1\}^q$ be the vector with a $1$ in the $\ell$'th entry and all other entries equal to zero. If the site $i$ has color $\ell$, then $\mathbf{N}(x) = \mathbf{N}^i(x) + \mathbf{1}_\ell$. Hence, $p_x^i$ is given as follows: For all $\ell \in \{1,\dots,q\}$, 
\begin{equation} \label{eq:colorprob}
\begin{split}
p_x^i(\ell) & = \left\{ \sum_{m = 1}^q \frac{1}{|T_q(n)|}\binom{n}{\mathbf{N}^i(x) + \mathbf{1}_m}^{-1} \right\}^{-1} \frac{1}{|T_q(n)|}\binom{n}{\mathbf{N}^i(x) + \mathbf{1}_\ell}^{-1} \\
& = \frac{ N_\ell^i(x) + 1 }{ \sum_{m = 1}^q (N_m^i(x) + 1) } = \frac{N_\ell^i(x) + 1}{n - 1 + q}.
\end{split}
\end{equation} 

Denote the spectral gap of $Q^*$ by $\lambda^*$. We next find a bound for $\lambda^*$. We will construct a coupling and apply \cite[Theorem 13.1]{LPW2017}. For $x,y \in S$, let 
\[
d(x,y) = \sum_{i = 1}^n \mathbf{1}\{x_i \neq y_i\}.
\]
Fixing $x,y \in S$, consider the following coupling of  $X^x \sim Q^*(x,\cdot)$ and $X^y \sim Q^*(y,\cdot)$. Select a site $i \in \{1,\dots,n\}$ uniformly at random, and recolor the site $i$ as follows: With probability $q/(n-1+q)$, recolor the site $i$ in both chains with a uniformly chosen $\ell \in \{1,\dots,q\}$. With complementary probability $(n-1)/(n-1+q)$, select one of the remaining $j \neq i$ sites uniformly at random and copy the color at $j$ to $i$. It is easy to check that the resulting color distribution of the vertex $i$ is given by \eqref{eq:colorprob}. 

We will find a bound for $\EE[d(X^x,X^y)]$. Set $h = d(x,y)$. Letting $I \in \{1,\dots,n\}$ denote the random site selected to update, the probability $x_I \neq y_I$ is $h/n$. Hence, the number of disagreements among the sites not selected to update has expected value $h(1 - n^{-1})$. Furthermore, conditional on the event that this number is $h'$, the probability $X_I^x \neq X_I^y$ is $h'/(n-1+q)$. Hence, the expected number of disagreements among the entries of $X^x$ and $X^y$ is 
\[
\mathbb{E}[d(X^x,X^y)] = h\left(1 - \frac{1}{n}\right)\left( 1 + \frac{1}{n - 1 + q} \right) = d(x,y) \left( 1 - \frac{q}{n(n-1+q)} \right).
\]
By the theorem cited above, 
\begin{equation} \label{eq:lamstarlb}
\lambda^* \geq \frac{q}{n(n-1+q)} \geq \frac{1}{n^2}.
\end{equation}

Next, we will find a bound for the spectral gap $\lambda_\beta$ by comparing the chains $P_\beta$ and $Q^*$. Fix $x \in S$, and let $\bk = \mathbf{N}(x)$. Consider the ratio
\[
\rho_\beta(x) := \frac{\tilde{\pi}_\beta(x)}{\mu^*(x)} = \frac{|T_q(n)|}{\widetilde{Z}(\beta)} \cdot \binom{n}{\bk} \cdot e^{-n E(\bk/n)} e^{n\beta\Psi(\mathbf{N}(x)/n)}.
\]
By \eqref{eq:logmult} and \eqref{eq:errorbds}, 
\[
\begin{split}
0 \leq -\log( \binom{n}{\bk} \cdot e^{-n E(\bk/n)} ) & \leq \frac{1}{2}\log( \prod_{k_\ell \neq 0} \frac{k_\ell}{n} ) + (m_+(\mathbf{k})-1)\log\sqrt{2\pi n} - \delta_{n,q}(\mathbf{k}) \\
& = \frac{1}{2}\log( \prod_{k_\ell \neq 0} 2\pi k_\ell ) - \frac{1}{2}\log(2\pi n) - \delta_{n,q}(\mathbf{k}) \\
& \leq \frac{q - 1}{2}\log(2\pi n)  + \frac{q}{12},
\end{split}
\]
here noting that each $k_\ell \leq n$. Applying these bounds to the previous expression, we see that 
\begin{equation} \label{eq:ratio-dbbd}
\frac{|T_q(n)|}{\widetilde{Z}(\beta)} \cdot (2\pi)^{-\frac{q-1}{2}} e^{-\frac{q}{12}} n^{-\frac{q-1}{2}} e^{n\beta\Psi(\mathbf{N}(x)/n)} \leq \rho_\beta(x)  \leq \frac{|T_q(n)|}{\widetilde{Z}(\beta)} \cdot e^{n\beta\Psi(\mathbf{N}(x)/n)}.
\end{equation}
For any $x,y \in S$, observe that 
\begin{equation} \label{eq:changeinpsi}
\left| \Psi\left( \frac{\mathbf{N}(x)}{n} \right) - \Psi\left( \frac{\mathbf{N}(y)}{n} \right) \right| \leq \frac{1}{2} + \frac{1}{\bt}\log q.
\end{equation}
In view of \eqref{eq:ratio-dbbd} and \eqref{eq:changeinpsi}, 
\begin{equation} \label{eq:rhoratio}
\frac{\max \rho_\beta}{\min\rho_\beta} \leq  (2\pi)^{\frac{q-1}{2}} e^{\frac{q}{12}} n^{\frac{q-1}{2}} \exp( n \beta \left[ \frac{1}{2} + \frac{1}{\bt}\log q \right] ).
\end{equation}

We will now compare the Dirichlet forms associated with each chain. Recall the definition of $P_\beta$, the proposal kernel $Q$, and the acceptance probability $A_\beta$. Suppose $x,y \in S$ with $x \neq y$ and $P_\beta(x,y) > 0$ (equivalently, $x$ and $y$ differ at exactly one site). Then $Q(x,y) = 1/(nq)$. Hence, we have  
\[
\tilde{\pi}_\beta(x)P_\beta(x,y) = \tilde{\pi}_\beta(x)Q(x,y)A_\beta(x,y) = \frac{1}{nq} \left[ \tilde{\pi}_\beta(x) \wedge \tilde{\pi}_\beta(y) \right].
\]
On the other hand, it is clear from \eqref{eq:colorprob} that 
\[
Q^*(x,y) \leq \frac{1}{n}\left( \frac{n+1}{n-1+q} \right) \leq \frac{1}{n}.
\]
Therefore, also recalling that $Q^*$ is reversible with respect to $\mu^*$,
\begin{equation} \label{eq:kernelcomp}
\tilde{\pi}_\beta(x)P_\beta(x,y) \geq \frac{\min \rho_\beta}{q} \mu^*(x)Q^*(x,y).
\end{equation}
Recall that $\clE_\beta$ denotes the Dirichlet form associated with $P_\beta$. Denote the Dirichlet form associated with $Q^*$ by $\clE^*$. For any non-constant function $f$ on $S$, from \eqref{eq:kernelcomp}, we have
\begin{equation} \label{eq:dircomparison}
\begin{split}
\clE_\beta(f,f)  & = \frac{1}{2}\sum_{x,y \in S} \left( f(x) - f(y) \right)^2 P_\beta(x,y) \tilde{\pi}_\beta(x) \\
& \geq \frac{\min \rho_\beta}{2q} \sum_{x,y \in S} \left( f(x) - f(y) \right)^2 Q^*(x,y) \mu^*(x) = \frac{\min \rho_\beta}{q} \cdot \clE^*(f,f).
\end{split}
\end{equation}
Next we compare variances. We have 
\begin{equation} \label{eq:varcomparison}
\Var_{\tilde{\pi}_\beta}(f) = \inf_{m \in \RR} \sum_{x \in S} (f(x) - m)^2 \rho_\beta(x)\mu^*(x) \leq \max \rho_\beta \cdot \Var_{\mu^*}(f).
\end{equation}
Using \eqref{eq:rhoratio}, together with \eqref{eq:dircomparison} and \eqref{eq:varcomparison}, we obtain 
\[
\frac{\clE_\beta(f,f)}{\Var_{\tilde{\pi}_\beta}(f)} \geq  q^{-1}(2\pi)^{-\frac{q-1}{2}} e^{-\frac{q}{12}} n^{-\frac{q-1}{2}} \exp( - n \beta \left[ \frac{1}{2} + \frac{1}{\bt}\log q \right] ) \cdot \frac{\clE^*(f,f)}{\Var_{\mu^*}(f)}.
\]
In view of the variational characterization of the spectral gap \eqref{eq:specgapdef}, the result follows upon taking the infimum over $f$ and using the lower bound \eqref{eq:lamstarlb}.
\end{proof}

\subsubsection{Proof of Proposition \ref{prop:Potts-tDbd}}

\begin{proof}
The following argument is based on suggestions from OpenAI's GPT-6 Astra.
Fix $n \in \NN$ satisfying \eqref{eq:nlb0} and $q \in \{2,3,\dots\}$. Recalling that $\widetilde{D}[0,\bt] \leq 4 D_2[0,\bt]$, it suffices to find an upper bound on $D_2[0,\bt]$. Set 
\[
\psi_n(\bp) = -\Psi(\mathbf{p}) + \max_{\mathbf{k} \in T_q(n)} \Psi(\mathbf{k}/n), \quad \bp \in \mathcal{T}_q.
\]
Then 
\[
V(x) = n\psi_n(\mathbf{N}(x)/n).
\]
Noting \eqref{eq:Deltak}, \eqref{eq:magfunc2}, and \eqref{eq:psidef}, and also observing that $\psi_n$ and $\psi$ differ by a constant and $\psi_n \leq \psi$, we have
\begin{equation} \label{eq:Dmbdstart}
D_2[0,\bt]^2 \leq \sup_{\alpha \in (0,n\bt]} J_n(\alpha),
\end{equation}
where 
\begin{equation} \label{eq:Jna-def}
J_n(\alpha) = \frac{ \sum_{\bk \in T_q(n)} \alpha^2 \psi(\bk/n)^2 e^{-\alpha \psi(\bk/n)} \lambda_n(\bk) }{ \sum_{\bk \in T_q(n)} e^{-\alpha \psi(\bk/n)} \lambda_n(\bk) }.
\end{equation}
We will find an upper bound for $J_n(\alpha)$, uniform in $\alpha \in (0,n\bt]$ and $n$ satisfying \eqref{eq:nlb0}, via the following argument.

\textit{Step 1. First we will obtain upper bounds for the total masses of the measures $\lambda(\bp)l(d\bp)$ on $\mathcal{T}_q$ and $\lambda_n(\bk)$ on $T_q(n)$.} Recalling the normalization constant for Dirichlet distribution, we have 
\begin{equation} \label{eq:DirInt}
\int_{\mathcal{T}_q} \lambda(\mathbf{p})l(d\mathbf{p}) = \frac{\sqrt{q} \pi^{q/2}}{\Gamma(q/2)}.
\end{equation}
For the corresponding discrete bound, we will show that 
\begin{equation} \label{eq:DirSum}
\sum_{\mathbf{k} \in T_q(n)} \lambda_n(\mathbf{k}) \leq \frac{q^{3/2} 3^q}{2} n^{q - 1}.
\end{equation}
To prove this, for $r \in \{1,2,\dots,q\}$, let $T_q^{(r)}(n) = \{\mathbf{k} \in T_q(n) : m_+(\mathbf{k}) = r\}$. For each $\mathbf{k} \in T_q^{(r)}(n)$, recalling \eqref{eq:lambdandef} and the bounds \eqref{eq:errorbds},
\[
\lambda_n(\mathbf{k}) \leq (2\pi n)^{\frac{q-r}{2}} n^{r/2} \prod_{k_\ell \neq 0} k_\ell^{-1/2}. 
\]
Then 
\[
\sum_{\mathbf{k} \in T_q^{(r)}(n)} \lambda_n(\mathbf{k}) \leq \binom{q}{r} \cdot (2\pi n)^{\frac{q-r}{2}} n^{r/2} \sum_{k_1 + \cdots + k_r = n, k_i \geq 1} \prod_{i = 1}^r k_i^{-1/2}.
\]
Denote the sum appearing on the right-hand side by $S_r$. For each $(k_1,\dots,k_r)$ there is some $j \in \{1,\dots,r\}$ such that $k_j \geq n/r$. Bounding $k_j^{-1/2}$ by $\sqrt{r/n}$ and using symmetry, we have 
\[
S_r \leq  r\sqrt{ \frac{r}{n} } \cdot \sum_{k_1 + \cdots + k_{r-1} \leq n, k_i \geq 1} \prod_{i = 1}^{r-1} k_i^{-1/2} \leq r\sqrt{ \frac{r}{n} } \cdot \left( \sum_{\ell = 1}^n \ell^{-1/2} \right)^{r-1} \leq r^{3/2}2^{r-1} n^{\frac{r}{2}-1},
\]
here using the bound $\sum_{\ell = 1}^n \ell^{-1/2} \leq \int_0^n u^{-1/2} du = 2\sqrt{n}$. Combining the previous estimate and this one, we conclude that 
\[
\sum_{\mathbf{k} \in T_q^{(r)}(n)} \lambda_n(\mathbf{k}) \leq \binom{q}{r} \cdot (2\pi n)^{\frac{q-r}{2}} \cdot r^{3/2}2^{r-1} n^{r - 1}.
\]
Hence, 
\[
\begin{split}
\sum_{\mathbf{k} \in T_q(n)} \lambda_n(\mathbf{k}) & = \sum_{r = 1}^q \sum_{\mathbf{k} \in T_q^{(r)}(n)} \lambda_n(\mathbf{k}) \leq \sum_{r = 1}^q \binom{q}{r} \cdot (2\pi n)^{\frac{q-r}{2}} \cdot r^{3/2}2^{r-1} n^{r - 1} \\
& \leq q^{3/2} n^{q-1} \sum_{r = 1}^q \binom{q}{r} 2^{r-1} = q^{3/2} n^{q-1} 2^{-1}\left[ (2 + 1)^q - 1 \right] \leq \frac{q^{3/2} 3^q}{2} n^{q-1}.
\end{split}
\]
Here the second inequality follows since $n \geq 2\pi$ by \eqref{eq:nlb0} and  
$$
r^{3/2}(2\pi n)^{\frac{q-r}{2}}n^{r-1} = r^{3/2}(2\pi/n)^{\frac{q-r}{2}} n^{q-1} \leq q^{3/2}n^{q-1}.
$$
This proves \eqref{eq:DirSum}.

\textit{Step 2. Denote the denominator in the definition \eqref{eq:Imdef} of $\mathcal{J}(\alpha)$ by
\[
\mathcal{L}(\alpha) = \int_{\mathcal{T}_q} e^{-\alpha \psi(\mathbf{p}) } \lambda(\mathbf{p})l(d\mathbf{p}).
\]
We will find a lower bound for this quantity.} For $\eps \in \ohalf$, let
\[
\mathcal{T}_{q}^{\text{int}}(\eps) = \left\{\mathbf{p} = (p_1,p_2,\dots,p_q) \in \mathcal{T}_q : \min_{1 \leq i \leq q} p_i \geq \eps\right\}, \quad\quad \mathcal{T}_{q}^{\text{ext}}(\eps) = \mathcal{T}_q   \smallsetminus \mathcal{T}_{q}^{\text{int}}(\eps).
\]
By definition of $\eps_0$, if $\mathbf{p} \in \mathcal{T}_q^{\text{ext}}(4\eps_0)$, then $\psi(\mathbf{p}) \geq \eps_0$. Let 
\[
\Lambda = 1 + \frac{1}{\bt}[1 + \log(2/\eps_0)],
\]
and let 
\[
h = \frac{\eps_0}{4(q-1)\Lambda}.
\]
Fix some minimizer $\mathbf{p}^* = (p_1^*,\dots,p_q^*)$ of $\psi$ in $\mathcal{T}_q$, and consider the box 
\[
B = \{\mathbf{p} \in \mathcal{T}_q : |p_i - p_i^*| \leq h \text{ for } 1 \leq i \leq q - 1\}.
\]
Observe that for any $\mathbf{p} \in B$, since $p_q = 1 - \sum_{i = 1}^{q-1} p_i$,  
\begin{equation} \label{eq:diffinB}
\| \mathbf{p} - \mathbf{p}^* \|_1 \leq 2\sum_{i = 1}^{q - 1} |p_i - p_i^*| \leq 2(q-1)h = \frac{\eps_0}{2\Lambda} < \eps_0.
\end{equation}
By definition of $\eps_0$, $\mathbf{p}^* \in \mathcal{T}_q^{\text{int}}(4\eps_0)$, and hence 
\begin{equation} \label{eq:Bsinside}
B \subset \mathcal{T}^{\text{int}}_q(3\eps_0).
\end{equation}
Under the projection of $\mathcal{T}_q$ onto the first $q - 1$ coordinates, $l$ pushes forward to the measure $\sqrt{q}dp_1 \cdots dp_{q-1}$ on the region $\{(p_1,\cdots,p_{q-1}) \in [0,1]^{q-1} : p_1 + \cdots + p_{q-1} \leq 1\}$. Consequently, 
\begin{equation} \label{eq:Bmeas}
l(B) = \sqrt{q}(2h)^{q-1}.
\end{equation}
Furthermore, we compute, for $1 \leq i \leq q$ and $\mathbf{p} \in \mathcal{T}_q^{\text{int}}(\eps_0/2)$,
\[
\partial_{p_i} \psi(\mathbf{p}) = -p_i + \frac{1}{\bt}\left[ 1 + \log(p_i) \right] \quad \Rightarrow \quad \left| \partial_{p_i}\psi(\mathbf{p}) \right| \leq \Lambda.
\]
Consequently, for any $\mathbf{p}, \mathbf{p}' \in \mathcal{T}_q^{\text{int}}(\eps_0/2)$, 
\begin{equation} \label{eq:intdiff}
\left| \psi(\mathbf{p}) - \psi(\mathbf{p}') \right| \leq \Lambda \| \mathbf{p} - \mathbf{p}' \|_1.
\end{equation}
Since $\psi(\mathbf{p}^*) = 0$, the bounds \eqref{eq:intdiff} and \eqref{eq:diffinB} imply that for all $\mathbf{p} \in B$,
\begin{equation} 
\psi(\mathbf{p}) \leq \Lambda \| \mathbf{p} - \mathbf{p}^* \|_1 \leq \frac{\eps_0}{2}.
\end{equation}
Equality \eqref{eq:Bmeas} and the fact that $\lambda \geq 1$ imply that  
\begin{equation} \label{eq:boxbd}
\mathcal{L}(\alpha) \geq \int_{B} e^{-\alpha \psi(\mathbf{p})} \lambda(\mathbf{p})l(d\mathbf{p}) \geq \sqrt{q}(2h)^{q-1} e^{-\alpha \eps_0 / 2}.
\end{equation}

\textit{Step 3. Denote the denominator in  \eqref{eq:Jna-def} by 
\[
L_n(\alpha) = \sum_{\bk \in T_q(n)} e^{-\alpha \psi(\bk/n)} \lambda_n(\bk).
\]
We will derive a lower bound for $L_n(\alpha)$ in terms of the analogous integral quantity $\mathcal{L}(\alpha)$ defined above.} 
Let 
\[
T_q^{\text{int}}(n,\eps_0) = \left\{\mathbf{k} \in T_q(n) : \mathbf{k}/n \in \mathcal{T}_q^{\text{int}}(\eps_0)\right\}.
\]
For each $\bk \in T_q^{\text{int}}(n,\eps_0)$, define a cell 
\[
\tri{\bk} = \left\{\mathbf{p} \in \mathcal{T}_q : \frac{k_i}{n} \leq p_i < \frac{k_i+1}{n} \text{ for } 1 \leq i \leq q-1 \right\}.
\]
For any $\mathbf{p} \in \tri{\bk}$ and $1 \leq i \leq q-1$, \eqref{eq:nlb0} gives
\[
p_i \geq \frac{k_i}{n} \geq \eps_0 \quad \text{ and } \quad p_q \geq \frac{k_q}{n} - \frac{(q-1)}{n} \geq \eps_0 - \frac{\eps_0}{2} = \frac{\eps_0}{2}.
\]
%Also, by a similar calculation to \eqref{eq:diffinB}, 
%\[
%\left\| \mathbf{p} - \frac{\bk}{n} \right\|_1 \leq \frac{2(q-1)}{n}.
%\]
Therefore, $\tri{\bk} \subset \mathcal{T}_q^{\text{int}}(\eps_0/2)$. By the same calculation used to find the volume of $B$, we have 
\begin{equation} \label{eq:tkvol}
l(\tri{\bk}) = \sqrt{q}n^{-(q-1)}.
\end{equation}
Moreover, in view of \eqref{eq:intdiff}, for all $\alpha \in (0,n\bt]$, 
\begin{equation} \label{eq:expdiff}
|\alpha \psi(\bp) - \alpha \psi(\bk/n)| \leq n\bt \frac{2\Lambda(q-1)}{n} = 2\bt(q-1)\Lambda.
\end{equation}
Observe that with $\bk$ as above and $\bp \in \tri{\bk}$, $\frac{p_i}{k_i/n} \in [1,2)$ for $1 \leq i \leq q - 1$ and $\frac{p_q}{k_q/n} \in [1 - \frac{q-1}{k_q},1] \subset [2^{-1},1]$. Hence, 
\begin{equation} \label{eq:lam-discont}
2^{-q/2}\lambda(\bp) \leq \lambda(\bk/n) \leq 2^{q/2}\lambda(\bp).
\end{equation}

Let $\mathcal{G}(n,\eps_0)$ be the closure of $\bigcup_{\bk \in T_q^{\text{int}}(n,\eps_0)} \tri{\bk}$ in $\mathcal{T}_q$. We claim that 
\begin{equation} \label{eq:inGneps}
\mathcal{T}_q^{\text{int}}(2\eps_0) \subset \mathcal{G}(n,\eps_0).
\end{equation}
To see this, suppose $\mathbf{p} \in \mathcal{T}_q^{\text{int}}(2\eps_0)$, and for $1 \leq i \leq q-1$, let $k_i = \lfloor n p_i \rfloor$. Then $k_i/n \geq p_i - 1/n \geq 2\eps_0 - \eps_0/(2(q-1)) \geq \eps_0$. Setting $k_q = n - \sum_{j = 1}^{q-1} k_j$, we also have $k_q/n \geq p_q \geq 2\eps_0 \geq \eps_0$. Hence, $\bk := (k_1,\dots,k_q) \in T_q^{\text{int}}(n,\eps_0)$ and $\mathbf{p} \in \tri{\bk}$, proving \eqref{eq:inGneps}.

The inclusions \eqref{eq:Bsinside} and \eqref{eq:inGneps} imply $B \subset \mathcal{G}(n,\eps_0)$. Moreover, for any $\bk \in T_q^{\text{int}}(n,\eps_0)$, 
\[
\lambda_n(\mathbf{k}) = e^{\delta_{n,q}(\bk)}\lambda(\mathbf{k}/n).
\]
The equality above and the estimates \eqref{eq:expdiff}, \eqref{eq:lam-discont}, and \eqref{eq:errorbds} yield, for all $\bp \in \tri{\bk}$, 
\begin{equation} \label{eq:double-discont}
F^{-1} \lambda(\bp)e^{-\alpha\psi(\bp)} \leq \lambda_n(\bk)e^{-\alpha\psi(\bk/n)} \leq F \lambda(\bp)e^{-\alpha\psi(\bp)}, 
\end{equation}
where 
\[
F 
%= e^{\frac{q-1}{12}} \cdot 2^{\frac{q}{2}} \cdot e^{2\bt(q-1)\Lambda} 
= \exp( \frac{q}{12} + q\log 2 + 2\bt(q-1)\Lambda ).
\]
Since $\lambda \geq 1$ and $B \subset \mathcal{G}(n,\eps_0)$, we obtain the following bounds from \eqref{eq:Bmeas} and \eqref{eq:DirInt}: 
\begin{equation} \label{eq:intoverGlb}
\int_{\mathcal{G}(n,\eps_0)} e^{-\alpha \psi(\bp)}\lambda(\bp)l(d\bp) \geq \sqrt{q}(2h)^{q-1} e^{-\alpha\eps_0/2}, 
\end{equation}
and 
\[
\int_{\mathcal{T}_q \smallsetminus \mathcal{G}(n,\eps_0)} e^{-\alpha \psi(\bp)}\lambda(\bp)l(d\bp) \leq \sqrt{q}\frac{\pi^{q/2}}{\Gamma(q/2)} e^{-\alpha \eps_0}.
\]
Combining these, we see that 
\[
\mathcal{L}(\alpha) = \int_{\mathcal{T}_q} e^{-\alpha \psi(\bp)}\lambda(\bp)l(d\bp) \leq \left( 1 + \frac{\pi^{q/2}}{\Gamma(q/2)} (2h)^{-(q-1)} \right) \int_{\mathcal{G}(n,\eps_0)} e^{-\alpha \psi(\bp)}\lambda(\bp)l(d\bp).
\]
Integrating \eqref{eq:double-discont} over $\tri{\bk}$, recalling \eqref{eq:tkvol}, and summing over $\bk$ in $T_q^{\text{int}}(n,\eps_0)$ then yields 
\begin{equation} \label{eq:denomlb}
\begin{split}
L_n(\alpha) & \geq \sum_{\bk \in T_q^{\text{int}}(n,\eps_0)} e^{-\alpha \psi(\bk/n)} \lambda_n(\bk) \\
& \geq \frac{n^{q-1}}{\sqrt{q} F}\int_{\mathcal{G}(n,\eps_0)} e^{-\alpha\psi(\bp)} \lambda(\bp) l(d\mathbf{p}) \geq \frac{n^{q-1}}{C_1} \mathcal{L}(\alpha),
\end{split}
\end{equation}
where 
\[
C_1 = \sqrt{q} F\left( 1 + \frac{\pi^{q/2}}{\Gamma(q/2)}(2h)^{-(q-1)} \right).
\]

\textit{Step 4. Denote the numerator in \eqref{eq:Jna-def} by 
\[
U_n(\alpha) = \sum_{\bk \in T_q(n)} \alpha^2 \psi(\bk/n)^2 e^{-\alpha \psi(\bk/n)} \lambda_n(\bk).
\]
We will derive an upper bound for $U_n(\alpha)$ that is linear in the analogous integral quantity }
\[
\mathcal{U}(\alpha) := \int_{\mathcal{T}_q} \alpha^2 \psi(\mathbf{p})^2 e^{-\alpha \psi(\bp)} \lambda(\bp) l(d\bp).
\]
By convexity and the estimate \eqref{eq:expdiff}, for all $\bk \in T_q^{\text{int}}(n,\eps_0)$, $\bp \in \tri{\bk}$, and $\alpha \in (0,n\bt]$,
\begin{equation} \label{eq:powerbd}
(\alpha\psi(\bk/n))^2 \leq 2\left[\alpha^2\psi(\bp)^2 + b_1^2\right],
\end{equation}
where 
\[
b_1 = 2\bt(q-1)\Lambda.
\]
Hence, using \eqref{eq:tkvol}, \eqref{eq:powerbd}, and \eqref{eq:double-discont}, we have
\begin{equation} \label{eq:innerbd}
\begin{split}
& \sum_{\bk \in T_q^{\text{int}}(n,\eps_0)} (\alpha\psi(\bk/n))^2 e^{-\alpha\psi(\bk/n)} \lambda_n(\bk) \\
& = \sum_{\bk \in T_q^{\text{int}}(n,\eps_0)} \frac{n^{q-1}}{\sqrt{q}} \int_{\tri{\bk}} (\alpha\psi(\bk/n))^2 e^{-\alpha\psi(\bk/n)} \lambda_n(\bk) l(d\bp) \\
& \leq \frac{2n^{q-1} F}{\sqrt{q}} \int_{\mathcal{T}_q} \left[ \alpha^2\psi(\bp)^2 + b_1^2 \right] e^{-\alpha \psi(\bp)} \lambda(\bp)l(d\bp) \\
& = \frac{2n^{q-1} F}{\sqrt{q}} \Big\{ \mathcal{U}(\alpha) + b_1^2 \mathcal{L}(\alpha) \Big\}.
\end{split}
\end{equation}
Next, note that for all $\bp \in \mathcal{T}_q$,
\begin{equation} \label{eq:thetedef}
0 \leq \psi(\bp) \leq \theta := \frac{1}{2} + \frac{1}{\bt}\log q.
\end{equation}
Suppose $\bk \in T_q^{\text{ext}}(n,\eps_0) := T_q(n) \smallsetminus T_q^{\text{int}}(n,\eps_0)$. Then $\psi(\bk/n) \geq \eps_0$, and in view of \eqref{eq:DirSum},
\begin{equation} \label{eq:outerbd}
\begin{split}
\sum_{\bk \in T_q^{\text{ext}}(n,\eps_0)} (\alpha\psi(\bk/n))^2 e^{-\alpha\psi(\bk/n)} \lambda_n(\bk) & \leq \alpha^2 \theta^2 \frac{q^{3/2} 3^q}{2} n^{q-1} e^{-\alpha \eps_0}.
\end{split}
\end{equation}
Adding the two quantities bounded in \eqref{eq:innerbd} and \eqref{eq:outerbd}, we obtain
\begin{equation} \label{eq:numub}
\begin{split}
& U_n(\alpha) \leq  \Big\{ C_2 \mathcal{U}(\alpha) + C_3 \mathcal{L}(\alpha) + C_4 \alpha^2 e^{-\alpha \eps_0} \Big\} n^{q-1},
\end{split}
\end{equation}
where 
\[
C_2 = \frac{2 F}{\sqrt{q}}, \quad\quad C_3 = \frac{ 2 b_1^2 F }{\sqrt{q}}, \quad\quad C_4 =  \frac{\theta^2 q^{3/2}3^q}{2}.
\]

\textit{Step 5. We now combine the bounds \eqref{eq:denomlb} and \eqref{eq:numub} from Steps 3 and 4, respectively, to obtain an estimate for $J_n(\alpha)$.} We have 
\[
J_n(\alpha) = \frac{U_n(\alpha)}{L_n(\alpha)} \leq C_1 C_2 \frac{\mathcal{U}(\alpha)}{\mathcal{L}(\alpha)} + C_1 C_3 + C_1C_4 \frac{\alpha^2 e^{-\alpha\eps_0}}{\mathcal{L}(\alpha)}.
\]
By the lower bound \eqref{eq:intoverGlb}, 
\[
\frac{\alpha^2 e^{-\alpha\eps_0}}{\mathcal{L}(\alpha)} \leq \frac{\alpha^2 e^{-\alpha\eps_0/2}}{\sqrt{q}(2h)^{q-1}} \leq \frac{ 1 }{\sqrt{q}(2h)^{q-1}} \left( \frac{4}{e\eps_0} \right)^2 =: C_5,
\]
where the second bound follows by directly computing the supremum over $\alpha > 0$. Combining these bounds, we conclude that 
\begin{equation} \label{eq:Jmna-bd}
J_n(\alpha) \leq C_1 C_2 \frac{\mathcal{U}(\alpha)}{\mathcal{L}(\alpha)} + C_1 C_3 + C_1C_4C_5.
\end{equation}

\textit{Step 6. We now find explicit upper bounds for the logarithms of the products $C_1C_2, C_1 C_3$, and $C_1 C_4 C_5$. Combining these bounds with \eqref{eq:Jmna-bd} will yield \eqref{eq:PottstDbd}.} Set
\[
\tau = -\log\eps_0,\qquad
u=\log\left(1+\frac1\bt\right),\qquad
P=(2h)^{-1}=\frac{2(q-1)\Lambda}{\eps_0}.
\]
Thus $\tau,u\ge0$, and
\[
\bt\Lambda=\bt+1+\log2+\tau.
\]
Since 
$1+\log2+\tau\leq 2+\tau\leq 2e^\tau$,
we have
\[
\Lambda
=1+\frac{1+\log2+\tau}{\bt}
\leq2e^\tau\left(1+\frac1\bt\right) \qquad \Rightarrow \qquad \log\Lambda\leq \tau +u+\log2.
\]
Hence
\begin{equation} \label{eq:as1}
\log P
\leq \log q+2\tau +u+\log4.
\end{equation}

Next,
\[
\bt+1+\log2+\tau
\leq\bt+2+\tau
\leq2(1+\bt)e^\tau
\leq2e^{\bt+\tau}.
\]
It follows that
\[
b_1=2(q-1)(\bt+1+\log2+\tau)
\leq4q e^{\bt+\tau},
\]
so
\begin{equation} \label{eq:as2}
\log b_1\leq\log q+\tau+\bt+\log4.
\end{equation}

Finally, using $\log q\leq q$ and recalling $q \geq 2$, we have
\[
\theta=\frac12+\frac{\log q}{\bt}
\leq q\left(1+\frac1\bt\right),
\]
and therefore
\begin{equation} \label{eq:as3}
\log\theta\leq\log q+u.
\end{equation}

Set
\[
A= 1+ \frac{\pi^{q/2}}{\Gamma(q/2)} P^{q-1}.
\]
Since $C_1=\sqrt q\,A F$, the products can be written as
\begin{equation} \label{eq:as4}
    C_1C_2 =2AF^2, 
\end{equation}
\begin{equation} \label{eq:as5}
    C_1C_3 =2b_1^2 AF^2,
\end{equation}
\begin{equation} \label{eq:as6} 
    C_1C_4C_5 = AF\,\frac{q^{3/2}3^q}{2}\,
  P^{q-1}
  \left(\frac{4\theta}{e\eps_0}\right)^2.
\end{equation}

For $x\ge1$, the integral representation of the gamma function gives
\[
\Gamma(x)
=\int_0^\infty s^{x-1}e^{-s}\,ds
\ge\int_1^\infty e^{-s}\,ds
=e^{-1}.
\]
Applying this with $x=q/2$ and recalling $q \geq 2$ yields
\[
\frac{\pi^{q/2}}{\Gamma(q/2)}
\leq e\pi^{q/2}
\leq 4^q.
\]
The last inequality follows from
$e\leq2^q$ and $\pi^{q/2}\leq2^q$.

Since $P>1$,
\[
A = 1+\frac{\pi^{q/2}}{\Gamma(q/2)}P^{q-1}
\leq1+4^qP^{q-1}
\leq2\cdot4^qP^{q-1}.
\]
Therefore, for $m\in \{1,2\}$,
\begin{equation} \label{eq:as7}
\log( AF^m )
\leq m\log F+\log2+q\log4+(q-1)\log P.
\end{equation}
Also,
\begin{align*}
\log F
&=\frac{q}{12}+q\log2
  +2(q-1)(\bt+1+\log2+\tau)\\
&\leq q\left(2\bt+2\tau+\frac{25}{12}+3\log2\right).
\end{align*}
Combining this with \eqref{eq:as1} and \eqref{eq:as7} gives
\[
\log(AF^m)
\leq
q\left[
\log q+(2m+2)\tau+2m\bt+u+\frac{25m}{12}+(3m+4)\log2
\right]+\log2.
\]
For $q\ge2$,
\[
\frac{25m}{12}+(3m+4)\log2+\frac{\log2}{q}
 < \begin{cases}
8 & \text{ if } m = 1, \\
12 & \text{ if } m = 2.
\end{cases}
\]
Thus
\begin{equation} \label{eq:as8}
\log(AF) \leq q\left[\log q+4\tau+2\bt+u+8\right],
\end{equation}
and
\begin{equation} \label{eq:as8+}
\log(AF^2)  \leq q\left[\log q+6\tau+4\bt+u+12\right].
\end{equation}

We now present bounds on the logarithms of the respective products.

\textit{Bound for $\log(C_1C_2)$.} By \eqref{eq:as4} and \eqref{eq:as8+},
\[
\log(C_1C_2)
\leq q\left[\log q+6\tau+4\bt+u+12\right]+\log2.
\]
Since $\log2\leq q$, we obtain
\begin{equation} \label{eq:as9}
\log(C_1C_2)
\leq q\left[\log q+6\tau+4\bt+u+13\right].
\end{equation}

\textit{Bound for $\log(C_1C_3)$.} By \eqref{eq:as2}, \eqref{eq:as5}, and \eqref{eq:as8+},
\begin{align*}
\log(C_1C_3)
&=\log(AF^2) +\log2+2\log b_1\\
&\leq q\left[\log q+6\tau+4\bt+u+12\right]\\
&\qquad{}+2\log q+2\tau+2\bt+5\log2.
\end{align*}
Because $q\ge2$ and $\tau,\bt\ge0$,
\[
2\log q\leq q\log q,\qquad
2\tau\leq q\tau,\qquad
2\bt\leq q\bt,\qquad
5\log2\leq2q.
\]
Consequently,
\begin{equation} \label{eq:as10}
\log(C_1C_3)
\leq q\left[2\log q+7\tau+5\bt+u+14\right].
\end{equation}

\textit{Bound for $\log(C_1C_4C_5)$.} Taking logarithms in \eqref{eq:as6}, we have
\begin{align*}
\log(C_1C_4C_5)
&=\log(AF) +\frac32\log q+q\log3-\log2
  +(q-1)\log P
  +2\left[\log\theta+\log 4-1+\tau\right].
\end{align*}
Since $\log2-1<0$, estimate \eqref{eq:as3} gives
\[
2\left[\log\theta+\log 4-1+\tau\right]
\leq 2\left[\log q+u+\log 2 +\tau\right] = 2\log q+2u+2\log 2 +2\tau.
\]
It follows from \eqref{eq:as1} and \eqref{eq:as8}, after discarding the negative
term $-\log2$, that
\begin{align*}
\log(C_1C_4C_5)
&\leq q\left[
2\log q+6\tau +2\bt+2u+8+\log12
\right]
+\frac32\log q
+2\log q+2\tau+2u+2\log2.
\end{align*}
For $q\ge2$, we have $\frac32\log q\leq q$ and
$9+\log12<12$. Hence
\begin{align*}
\log(C_1C_4C_5)
&\leq q\left[
2\log q+6\tau+2\bt+2u+12
\right]
+2\log q+2\tau+2u+2\log2.
\end{align*}
Finally,
\[
2\log q\leq q\log q,\qquad
2\tau\leq q\tau,\qquad
2u\leq qu,\qquad
2\log2\leq q.
\]
Therefore,
\begin{equation} \label{eq:as11}
\log(C_1C_4C_5)
\leq q\left[3\log q+7\tau+2\bt+3u+13\right].
\end{equation}

Observe that $\mathcal{J}(\alpha)^2 = \mathcal{U}(\alpha)/\mathcal{L}(\alpha)$, and recall \eqref{eq:Dmbdstart}.
Applying the estimates \eqref{eq:as9}, \eqref{eq:as10}, and \eqref{eq:as11} to \eqref{eq:Jmna-bd} and using the bound $(a + b)^{1/2} \leq a^{1/2} + b^{1/2}$, for $a,b \geq 0$, yields 
\[
4D_2[0,\bt] \leq Q_1 \mathcal{J}^* + Q_2,
\]
where $Q_1,Q_2$ are defined as in \eqref{eq:Q1Q2def}. The bound \eqref{eq:PottstDbd} then follows from the inequality $\widetilde{D}[0,\bt] \leq 4D_2[0,\bt]$.

\textit{Step 7. Lastly, we show that the quantity $\mathcal{J}^*$ is finite.} By \cite[Theorem 2.3 and Lemma 4.7]{GRW2026limittheorems}, for some $m \in \NN$, the function $\psi$ has a finite set of global minima $\{\mathbf{p}_i^*, 1 \leq i \leq m\}$ all lying in the interior of $\mathcal{T}_q$. If $q \geq 3$ or $\bt \neq 2$, then at each of the minima the Hessian of $\psi$, restricted to $\mathcal{T}_q$, is nondegenerate. If $q = 2$ and $\bt = 2$, there is instead a single quartic global minimum (see \cite[Lemma 4.10]{GRW2026limittheorems}). In the first case, where $q \geq 3$ or $\bt \neq 2$, by Taylor estimates there exist constants $\delta, h_1, h_2 \in \ohalf$ and, for each $i \in \{1,\dots,m\}$, a neighborhood $N_i \subset \mathcal{T}_q$ of $\mathbf{p}_i^*$ such that
\begin{enumerate}[label = \arabic*.]
\item for all $\mathbf{p} = (p_1,\dots,p_q) \in N_i$, 
\begin{equation} \label{eq:psilocal}
h_1 |\mathbf{p} - \mathbf{p}_i^*|^2 \leq \psi(\mathbf{p}) \leq h_2 |\mathbf{p} - \mathbf{p}_i^*|^2,
\end{equation}
and 
\begin{equation} \label{eq:awayfrombd}
\min_{\ell \in \{1,\dots,q\}} p_\ell \geq \delta,
\end{equation}
\item the $N_i$'s are pairwise disjoint, and
\item for all $\mathbf{p} \in E := \mathcal{T}_q \smallsetminus \bigcup_{i = 1}^m N_i$, 
\begin{equation} \label{eq:deltabds}
\psi(\mathbf{p}) \geq \delta.
\end{equation}
\end{enumerate}
The bound \eqref{eq:awayfrombd} implies that for all $\mathbf{p} \in \bigcup_{i = 1}^m N_i$,
\begin{equation} \label{eq:innerlambdabd}
\lambda(\mathbf{p}) \leq \delta^{-q/2}.
\end{equation}
Consider two cases.

\textit{Case 1. $\alpha \in (0,1)$.} Then 
\[
\mathcal{J}(\alpha)^2 \leq \frac{ \int_{\mathcal{T}_q} \alpha^2\theta^2 e^{-\alpha\psi(\mathbf{p})} \lambda(\mathbf{p})l(d\mathbf{p}) }{ \int_{\mathcal{T}_q} e^{-\alpha\psi(\mathbf{p})} \lambda(\mathbf{p})l(d\mathbf{p}) } \leq \theta^2,
\]
where $\theta$ is defined as in \eqref{eq:thetedef}.

\textit{Case 2. $\alpha \in [1,\infty)$.} In the following argument, $c_1, c_2, c_3,$ etc.\,denote positive constants that do not depend on $\alpha$. We have 
\begin{equation} \label{eq:firstImbd}
\mathcal{J}(\alpha)^2 \leq \frac{ \int_E \alpha^2\psi(\mathbf{p})^2 e^{-\alpha\psi(\mathbf{p})} \lambda(\mathbf{p})l(d\mathbf{p}) + \sum_{i = 1}^m \int_{N_i} \alpha^2\psi(\mathbf{p})^2 e^{-\alpha\psi(\mathbf{p})} \lambda(\mathbf{p})l(d\mathbf{p}) }{  \sum_{i = 1}^m \int_{N_i} e^{-\alpha\psi(\mathbf{p})} \lambda(\mathbf{p})l(d\mathbf{p}) }.
\end{equation}
We bound each of the integrals in the expression above as follows. Using \eqref{eq:deltabds}, $c_1 := \sup_{r > 0} r^2 e^{-r/2} < \infty$, and \eqref{eq:DirInt}, we have
\begin{equation} \label{eq:outsidebds}
\begin{split}
\int_E \alpha^2\psi(\mathbf{p})^2 e^{-\alpha\psi(\mathbf{p})} \lambda(\mathbf{p})l(d\mathbf{p}) & \leq c_1 e^{-\alpha\delta/2} \int_{\mathcal{T}_q} \lambda(\mathbf{p})l(d\mathbf{p}) \\
& = c_1 e^{-\alpha\delta/2} \frac{\sqrt{q} \pi^{q/2}}{\Gamma(q/2)} = c_2 e^{-\alpha \delta/2}. 
\end{split}
\end{equation}
For each $i \in \{1,\dots,m\}$, using \eqref{eq:psilocal} and \eqref{eq:innerlambdabd}, we have
\[
\int_{N_i} \alpha^2 \psi(\mathbf{p})^2 e^{-\alpha \psi(\bp)} \lambda(\mathbf{p})l(d\mathbf{p}) \leq \delta^{-q/2} \int_{N_i} \left[ \alpha h_2 |\bp - \bp_i^*|^2\right]^2 e^{-\alpha h_1|\bp - \bp_i^*|^2 } l(d\mathbf{p}).
\]
By extending the domain of integration $N_i$ to the whole plane $\{\mathbf{p} \in \RR^q : p_1 + \cdots + p_q = 1\}$ and rotating and translating the coordinates, the integral on the right-hand side is bounded above by 
\[
\int_{\RR^{q-1}} \alpha^2 h_2^2 |\mathbf{x}|^{4} e^{-\alpha h_1|\mathbf{x}|^2} d\mathbf{x} \leq c_3 \alpha^{-\frac{q-1}{2}}.
\]
This shows 
\begin{equation} \label{eq:nbub}
\int_{N_i} \alpha^2 \psi(\mathbf{p})^2 e^{-\alpha \psi(\bp)} \lambda(\mathbf{p})l(d\mathbf{p}) \leq c_4\alpha^{-\frac{q-1}{2}}.
\end{equation}
Next, using the right-hand bound in \eqref{eq:psilocal} and the fact that $\lambda \geq 1$, we have 
\[
\int_{N_i} e^{-\alpha\psi(\bp)} \lambda(\mathbf{p})l(d\mathbf{p}) \geq \int_{N_i} e^{-\alpha h_2|\bp - \bp_i^*|^2 } l(d\mathbf{p}).
\]
Again rotating and translating the coordinates and replacing the domain of integration with a sufficiently small ball $B^{q-1}(0,c_5) \subset \RR^{q-1}$ centered at the origin, the integral on the right-hand side is bounded below by
\[
\begin{split}
& \int_{B^{q-1}(0,c_5)} e^{-\alpha h_2|\mathbf{x}|^2} d\mathbf{x} = \alpha^{-\frac{q-1}{2}} \int_{B^{q-1}(0,\sqrt{\alpha}c_5)} e^{-h_2|\mathbf{x}|^2} d\mathbf{x} \\
& \hspace{1in} \geq \alpha^{-\frac{q-1}{2}} \int_{B^{q-1}(0,c_5)} e^{-h_2|\mathbf{x}|^2} d\mathbf{x} = c_6 \alpha^{-\frac{q-1}{2}},
\end{split}
\]
here using the fact that $\alpha \geq 1$ to obtain the inequality. We conclude that  
\begin{equation} \label{eq:nbdsbds} 
\int_{N_i} e^{-\alpha\psi(\bp)} \lambda(\mathbf{p})l(d\mathbf{p}) \geq c_6\alpha^{-\frac{q-1}{2}}.
\end{equation}
Applying the bounds \eqref{eq:outsidebds}, \eqref{eq:nbub} and \eqref{eq:nbdsbds} to \eqref{eq:firstImbd}, we obtain 
\[
\mathcal{J}(\alpha)^2 \leq \frac{ c_2 e^{-\alpha \delta/2} + m c_4 \alpha^{-\frac{q-1}{2}} }{ m c_6 \alpha^{-\frac{q-1}{2}} } = \frac{ c_2\alpha^{\frac{q-1}{2}}e^{-\alpha \delta/2} + m c_4 }{ m c_6 } \leq c_7 < \infty.
\]

Combining the two cases, we see that $\mathcal{J}^* = \sup_{\alpha \in \ohalf} \mathcal{J}(\alpha) < \infty$ whenever $q \geq 3$ or $\bt \neq 2$. In the quartic case that occurs when $q = 2$ and $\bt = 2$, essentially the same proof applies except that in the local estimates \eqref{eq:psilocal}, the exponent 2 is replaced by $4$.
\end{proof}

\bibliographystyle{plain}
\bibliography{pt_ref}

\end{document}